\documentclass[a4paper,12pt,reqno,oneside]{amsart} 

\usepackage{setspace} 
\usepackage{typearea} 
\usepackage{amscd,amsmath,amssymb,verbatim,mathtools} 

\usepackage[dvipsnames]{xcolor}
\usepackage{xr-hyper}
\usepackage{cite}
\usepackage{array}
\usepackage{float}
\usepackage{enumitem}
\usepackage[colorlinks,backref,final,bookmarksnumbered,bookmarks]{hyperref}
\usepackage[backrefs]{amsrefs}
\hypersetup{linkcolor=bluex,citecolor=Green,filecolor=cyan,urlcolor=magenta}
\usepackage{graphicx}
\definecolor{bluex}{Hsb}{220, 1, 1}

\newcommand{\borderref}[2]{{\hypersetup{linkcolor=black}\hyperref[#1]{#1 #2}}}

\usepackage{ifthen}
\newcommand{\arxiv}[2][]{\ifthenelse{\equal{#1}{}}
{\href{http://arxiv.org/abs/#2}{\tt arXiv:#2}}
{\href{http://arxiv.org/abs/math/#2}{\tt arXiv:math.#1/#2}}}

\theoremstyle{plain}
\newtheorem{theorem}{Theorem}[section]
\newtheorem{mainthm}{Theorem}

\newtheorem{lemma}[theorem]{Lemma}
\newtheorem{proposition}[theorem]{Proposition}
\newtheorem{corollary}[theorem]{Corollary}
\newtheorem*{corollary*}{Corollary}

\newtheoremstyle{addendum}
  {}
  {}
  {\itshape}
  {}
  {\bfseries}
  {.}
  {.5em}
  {\thmname{Addendum #2 to #1}{\thmnote{ #3}}}
\theoremstyle{addendum}

\theoremstyle{definition}
\newtheorem{remark}[theorem]{Remark}
\newtheorem*{remark*}{Remark}
\newtheorem{example}[theorem]{Example}

\def\x{\times}
\def\but{\setminus}

\def\phi{\varphi}
\def\emptyset{\varnothing}
\renewcommand{\:}{\colon}

\def\B{\mathcal{B}}

\def\R{\mathbb{R}}

\def\Z{\mathbb{Z}}

\def\1{1\hspace{-1pt}}
\def\xr#1{\xrightarrow{#1}} 

\def\<{\hspace{-2.5pt}<\hspace{-2.5pt}}

\def\resext{\!\big\uparrow\!}

\DeclareMathOperator{\lk}{lk}
\DeclareMathOperator{\id}{id}

\DeclareMathOperator{\vol}{vol}

\DeclareMathOperator{\sgn}{sgn}

\DeclareMathOperator{\Int}{Int}
\DeclareMathOperator{\Fr}{Fr}

\usepackage[T2A,T1]{fontenc}
\makeatletter
\def\easycyrsymbol#1{\mathord{\mathchoice
  {\mbox{\fontsize\tf@size\z@\usefont{T2A}{\rmdefault}{m}{n}#1}}
  {\mbox{\fontsize\tf@size\z@\usefont{T2A}{\rmdefault}{m}{n}#1}}
  {\mbox{\fontsize\sf@size\z@\usefont{T2A}{\rmdefault}{m}{n}#1}}
  {\mbox{\fontsize\ssf@size\z@\usefont{T2A}{\rmdefault}{m}{n}#1}}
}}
\makeatother

\begin{document}
\title[On Akhmetiev's analytic invariant of 3-component links]{On Akhmetiev's analytic invariant\\ of 3-component links}
\author{Sergey A. Melikhov}
\address{Steklov Mathematical Institute of Russian Academy of Sciences, Moscow, Russia}
\email{melikhov@mi-ras.ru}

\begin{abstract} 
P. M. Akhmetiev's analytic invariant $M_L$ of $3$-component links is remarkable in that in some way, actually in two different ways, it appears to be the next simplest link invariant after the linking number.
Namely, $M_L$ and the linking number satisfy the following properties (1), (2); and it could well be that every ``simpler'' invariant than $M_L$, apart from the linking number, satisfies neither (1) nor (2).

1) It is a cableable finite type invariant. (An invariant $v$ is called {\it cableable} if for every
$m$-component link $L=(K_1,\dots,K_m)$, when each $K_i$ is replaced with its $(p_i,q_i)$-cable 
for some coprime $p_i$ and $q_i$, $v(L)$ gets multiplied by $(p_1\cdots p_m)^k$ for some $k$.)

2) It admits a geometric description in terms of intersections of Seifert surfaces that works uniformly 
for all $m$-component links. (There are such geometric descriptions for Cochran's derived invariants and 
for Massey products in the link exterior, but these are not defined on all $m$-component links.)

In this paper we first note that $M_L$ is actually well-defined, whereas some of its relatives introduced 
by P. M. Akhmetiev in the same series of papers turn out to be not well-defined.
A key result of the paper is a geometric description of $M_L$ in terms of Seifert surfaces, which leads to (2).
As its consequence, we derive an axiomatic characterization of $M_L$ in terms of cableability and local moves.
This characterization is in turn used in a companion paper to show that $M_L$ can be expressed as an explicit 
polynomial in the coefficients of the Conway polynomials of the link and its sublinks. 
That leads to (1).
\end{abstract}
\maketitle

\section{Introduction}\label{intro}

In the present paper by a ``link''/``knot'' we mean a smooth oriented link/knot in $S^3$.
All cohomology groups have real coefficients.

\subsection{Definition}\label{beginning}
Let $L=(K_1,\dots,K_m)$ be a link in $S^3$.
Let $U=(U_1,\dots,U_m)$ be its closed tubular neighborhood.
Let $\omega_i$ be a closed $2$-form on $U_i$ vanishing on a neighborhood of $\partial U_i$ and representing
$1\in H^2(U_i,\partial U_i)$.%
\footnote{For instance, we may set $\omega_i=h^*\pi^*(f\,dx\wedge dy)$, where $h\:U_i\to S^1\x D^2$ is 
a diffeomorphism (which may involve Dehn twists), $\pi\:S^1\x D^2\to D^2$ is the projection, and $f$ is 
a smooth function on the unit disk $D^2$ vanishing on a neighborhood of $\partial D^2$ and such that 
$\int_{D^2}f\,dx\wedge dy=1$.
Let us note that the possible twisting of $h$ is measured by the linking number between closed orbits of 
the pseudovector field corresponding to $\omega_i$ (see Remark \ref{id2} concerning this correspondence).}
On the other hand, let $\eta_j$ be a closed $1$-form on $U_j$ representing $1\in H^1(U_j)$.%
\footnote{For instance, $\eta_j$ may have support in a tubular neighborhood $V_j$ of a meridional disk
$D_j$ of $U_j$, and in this case we may set $\eta_j=h^*\pi^*(f\,dx)$, where $h\:V_j\to D_j\x I$ is 
a diffeomorphism, $\pi\:D_j\x I\to I$ is the projection and $f$ is a smooth function on the unit interval 
$I$ vanishing on $\partial I$ and such that $\int_I f\,dx=1$.}
Let $l_{ij}=\lk(K_i,K_j)$.

\begin{lemma} \label{meridional form}
There exists a $1$-form $\alpha_i$ on $S^3$ such that $d\alpha_i=\omega_i$
and $\alpha_i|_{U_j}=l_{ij}\eta_j$ for each $j\ne i$.
\end{lemma}

A more geometric construction of $\alpha_i$ will be discussed later on (see Lemma \ref{seifert}, Remark \ref{seifert2} 
and Proposition \ref{meridional surfaces}).

\begin{proof} Since $H^2(S^3)=0$, there exists a $1$-form $\beta_i$ on $S^3$ such that $d\beta_i=\omega_i$.
Then $\int_{S^3}\beta_i\wedge\omega_j=l_{ij}$, and it follows that $\beta_i|_{U_j}$ represents $l_{ij}\in H^1(U_j)$ whenever $j\ne i$.
Hence $\beta_i|_{U_j}-l_{ij}\eta_j|_{U_j}=df_{ij}$ for some smooth function $f_{ij}$ on $U_j$.
Let $f_i$ be a smooth function on $S^3$ extending $f_{ij}$ for all $j\ne i$.
Clearly, $\alpha_i:=\beta_i-df_i$ is as desired.
\end{proof}

Now let us specialize to the case $m=3$, and set
\[\Omega=l_{13}l_{23}\,\alpha_1\wedge\alpha_2+l_{21}l_{31}\,\alpha_2\wedge\alpha_3+l_{32}l_{12}\,\alpha_3\wedge\alpha_1.\]
It follows from Lemma \ref{meridional form} that $\Omega|_U=0$.
In more detail, for a cyclic shift $(i,j,k)$ of $(1,2,3)$ we have $\alpha_j\wedge\alpha_k|_{U_i}=l_{ji}\eta_i\wedge l_{ki}\eta_i=0$
and $l_{ik}l_{jk}\,\alpha_i\wedge\alpha_j+l_{kj}l_{ij}\,\alpha_k\wedge\alpha_i|_{U_i}=\lambda(\alpha_i\wedge\eta_i+\eta_i\wedge\alpha_i)=0$,
where $\lambda=l_{12}l_{23}l_{31}$.

On the other hand, since each $d\alpha_i=\omega_i$ has support in $U$, we also have $d\Omega|_{\overline{S^3\but U}}=0$.
Thus $d\Omega=0$.
Let $\beta$ be a $1$-form on $S^3$ such that $d\beta=\Omega$.
Finally let $I=\int_{S^3}\alpha_1\wedge\alpha_2\wedge\alpha_3$ and
\[M_L=\lambda I^2-\int_{S^3}\beta\wedge d\beta.\]

\begin{theorem}\label{invariance}
$M_L$ is well-defined and is an invariant of ambient isotopy of links.
\end{theorem}

The proof is relatively simple, see \S\ref{invariance-sec}.
There is a partial proof in \cite{A21'}*{\S4.2}, not without issues (see Remark \ref{last-definition}(b)), that $M_L$ (or rather its translation to the language of vector calculus) is well-defined.
It should also be noted that \cite{A21}*{Corollary 4} derives $M_L$ (or rather its translation to the language of vector calculus) 
as a special case of the $M$-integral of \cite{A21} (=$M_1$ in the notation of Table \ref{iceberg} in the Appendix), which however is not well-defined 
and in some cases not defined at all (see Remark \ref{M-integral}(a,c)).
In fact, $M_L$ is only the tip of the iceberg of integrals constructed by P. M. Akhmetiev in the series of papers 
\cite{A05}, \cite{A13}, \cite{A21}, but it is rather unique among them in that it indeed turns out to be 
well-defined as a link invariant and moreover has a relatively surveyable definition.
For a brief summary of this iceberg see Table \ref{iceberg} in the Appendix.

Some properties of $M_L$ are immediate:

\begin{remark} \label{basic}
(a) If at least two of the $l_{ij}$ are $0$, then $M_L=0$. 
(Since $\lambda=0$ and $\Omega=0$.)

(b) When the orientation of $S^3$ is reversed, $M_L$ reverses its sign.
(Indeed, $I^2$, $\Omega$ and $\beta$ remain unchanged, whereas $\lambda$ and $\int_{S^3}\beta\wedge d\beta$ reverse their signs.)

(c) $M_L$ does not depend on the ordering of the components.
(Indeed, $I$ and $\Omega$ are multiplied by the sign of the permutation, but $M_L$ is unchanged.)

(d) $M_L$ does not depend on the orientations of the components.
(Indeed, when one of the orientations is reversed, $I$ and $\Omega$ reverse their signs, but $M_L$ is unchanged.)
\end{remark}

The geometric meaning of the definition of $M_L$ is not as simple as it might seem at a first glance and will be 
unraveled gradually, culminating at the very end of the paper (excluding the Appendix).

\subsection{Theorems A and B}

It is shown in the companion paper \cite{pII} that $M_L$ equals a certain explicit polynomial in the coefficients of
the Conway polynomials of the link and its sublinks.
This result relies on much of the present paper and also on the core computation of \cite{pII}.
It is established by showing that both invariants satisfy the following list of axioms.

\begin{mainthm} \label{axioms0} 
An invariant $N_L$ of $3$-component links coincides with $M_L$ if and only if it satisfies the following properties,
where $\{i,j,k\}=\{1,2,3\}$:
\begin{enumerate}[start=0]
\item $N_L$ does not depend on the ordering of the components;
\item $N_L$ vanishes on the links $L_n=(K_1,K_2,K_{3n})$ obtained from the Hopf link $H=(K_1,K_2)$ by adding a pushoff $K_{3n}$ of $-K_2$
with $\lk(K_{3n},K_2)=n$;
\item if $\lk(K_1,K_2)=0$, then $N_{(K_1,K_2,K_3)}=-\lk(K_1,K_3)^2\lk(K_2,K_3)^2\beta(K_1,K_2)$, where $\beta$ is 
the Sato--Levine invariant (in other words, $\beta=-\bar\mu_{1122}$);%
\footnote{It is likely that this property is a consequence of the other ones, at least the crossing change formula
for $\beta$ for self-intersections of the components certainly follows from (4) and (0).
We leave it to the interested reader to figure this out.}
\item $N_L$ is $4$-cableable, that is, whenever a link $L'$ is obtained from a link $L=(K_1,K_2,K_3)$ by replacing 
each knot $K_i$ with its $(p_i,q_i)$-cable for some coprime $p_i$ and $q_i$, we have $N_{L'}=(p_1p_2p_3)^4N_L$;
\item $N_L$ satisfies the crossing change formula
\[N_{(K_{\1+},K_2,K_3)}-N_{(K_{\1-},K_2,K_3)}=(l_{\1'2}l_{23}l_{3\1''}-l_{\1''2}l_{23}l_{3\1'})^2\]
where the knots $K_{\1+}$ and $K_{\1-}$ differ by a positive self-intersection, $K_{\1'}$ and $K_{\1''}$ are the smoothed lobes 
of the singular knot in between and $l_{ij}=\lk(K_i,K_j)$;
\item if $L^{12}$ is obtained from $L$ by making two simultaneous $\Delta$-moves, each involving all three components, and $L^i$ 
is obtained from $L$ by making only the $i^\text{th}$ of these two $\Delta$-moves, then
\[N_{L^{12}}-N_{L^1}-N_{L^2}+N_L=2\epsilon_1\epsilon_2\lambda,\] where 
$\epsilon_i$ is the sign of the $i^\text{th}$ $\Delta$-move and $\lambda$ is the product of the pairwise linking numbers of $L$.
\end{enumerate}
\end{mainthm}

Properties (2), (3) and (4) were more or less known to hold for $M_L$ (in varying degrees).

Property (2) is proved in \cite{A05} (with misprints) along with \cite{AR1}, \cite{AR2} for the original version of the $M$-integral 
($M_1''$ in Table~\ref{iceberg}) and the proof can be seen to apply to $M_L$ when \cite{A13}*{Lemma 1 (1)} and 
\cite{A21}*{proof of Corollary 4} are taken into account.
Our proof of property (2) is quite simple (see Theorem \ref{sato-levine} below).

Property (4) is proved in \cite{A14}*{Lemma 3.4} and \cite{A21}*{Lemma 13} for the integrals $M_1'$ and $M_1$ of Table \ref{iceberg} respectively.%
\footnote{The crossing change formula in these references is easily seen to be the same as that of Theorem \ref{axioms0}(4) by using that $l_{ij}=l_{i'j}+l_{i''j}$.}
The proof is relatively simple and takes advantage of the flexibility of these integrals which $M_L$ does not have.
This illustrates why, despite the availability of $M_L$, one might still want to have a well-defined correction of $M_1$ and $M_1'$ at 
her disposal (see Remark \ref{generalized-integral} for a candidate for such a correction).
Our proof of property (4) is a bit more tricky (see Theorem \ref{x-change} below).

Property (3) is asserted to hold in \cite{A21}*{Theorem 14 (2)} for the integral $M_1$ of Table~\ref{iceberg}.
But leaving aside the issues with $M_1$, the proof of this property in \cite{A21} in reality proves far less than 
is claimed (see Remark \ref{gaps}(b)).
We prove property (3) in a strengthened form: $M_L$ is $4$-satellitable (see Theorem \ref{satellitability} below).

Property (5) is proved in \S\ref{delta-moves} (see Theorem \ref{delta-move2}).

It is not hard to show that if 
an invariant $N_L$ of $3$-component links satisfies properties (0), (2), (3), (4) and (5) and equals $M_L$ on all the links
$L_n$ from property (1), then $N_L=M_L$ (see Theorem \ref{axioms2}).
To deduce Theorem \ref{axioms0} from this one only needs to show that $M_L$ satisfies property (1).
This seemingly innocent last step turned out to be more difficult than all of the previous steps combined!
The only way that I was able to verify it was by establishing a complete geometric characterization of $M_L$.

\begin{mainthm} \label{cor-main}
Let $L=(K_1,K_2,K_3)$ be a link and for each $i=1,2,3$ let $\Sigma_i$ be a Seifert surface of 
the knot $K_i$ which for each $j\ne i$ intersects $\Sigma_j$ transversely and meets $K_j$ transversely 
in $|l_{ij}|$ points, where $l_{ij}=\lk(K_i,K_j)$.
Assume that each $K_i$ contains a $0$-sphere separating $K_i\cap\Sigma_j$ from $K_i\cap\Sigma_k$,
where $(i,j,k)$ is a cyclic shift of $(1,2,3)$, and let $b_i$ be the point of this $0$-sphere
such that the cyclic order of $(b_i,K_i\cap\Sigma_j,K_i\cap\Sigma_k)$ agrees with the orientation of $K_i$.
Then 
\[M_L=l_{12}l_{23}l_{31}\big(\mu-\tfrac12(l_{12}l_{13}+l_{23}l_{21}+l_{31}l_{32})\big)^2-\tfrac13l_{12}l_{23}l_{31}
(l_{31}^2l_{21}^2+l_{32}^2l_{12}^2+l_{13}^2l_{23}^2)-\tfrac14\lk(G,G'),\]
where $\mu$ is the algebraic number of triple points between $\Sigma_1$, $\Sigma_2$ and $\Sigma_3$, and
$G$ and $G'$ are the $1$-cycles given by
\begin{alignat*}{5}
G&=l_{13}l_{23}\,\Sigma_1\cap\Sigma_2&&+l_{21}l_{31}\,\Sigma_2\cap\Sigma_3&&+l_{32}l_{12}\,\Sigma_3\cap\Sigma_1+J,\\
G'&=l_{13}l_{23}\,\Sigma_1'\cap\Sigma_2'&&+l_{21}l_{31}\,\Sigma_2'\cap\Sigma_3'&&+l_{32}l_{12}\,\Sigma_3'\cap\Sigma_1'+J'.
\end{alignat*}
Here $\Sigma_i'=\Sigma_i^++\Sigma_i^-$, where $\Sigma_i^+$ (resp.\ $\Sigma_i^-$) is a close pushoff of $\Sigma_i$ 
along its positive (resp.\ negative) normal vector; $J$ is a formal sum of subarcs of the arcs $K_i\but\{b_i\}$; and 
$J'$ is a formal sum of subarcs of the arcs $\partial\Sigma_i^\pm\but\{b_i^\pm\}$, where each $b_i^\pm$ is the copy
of $b_i$ on $\partial\Sigma_i^\pm$.
\end{mainthm}

Theorem \ref{cor-main} is a special case of Theorem \ref{main-analytic} below, which is a more general
geometric characterization of $M_L$ with no restrictions on the mutual position of $K_i\cap\Sigma_j$ and $K_i\cap\Sigma_k$.

\subsection{Quarter-integer-valued self-linking number}

The following two remarks shed some light on the meaning of the term $\tfrac14\lk(G,G')$ in the statement of Theorem \ref{cor-main}.

\begin{remark} \label{quarter} 
The term $\tfrac14\lk(G,G')$ in the statement of Theorem \ref{cor-main} is closely related (as we will see in the next remark)
to the following $\frac14\Z$-valued self-linking number.

Let $\Sigma$ be a (possibly non-orientable) self-transverse immersed surface in $S^3$ that does not intersect its boundary.
Thus its self-intersection curve $\Delta$ is a closed $1$-manifold.
Let us note that $\Delta$ has no natural orientation even when $\Sigma$ is oriented, as the two sheets of $\Sigma$ 
intersecting at $\Delta$ near some point of $\Delta$ are not ordered.
Let $\Sigma'$ be the boundary of an (immersed) tubular neighborhood of $\Sigma$, and let $\Delta'$ be 
its self-intersection curve.
Let us note that locally $\Delta'$ consists of $4$ parallel pushoffs of $\Delta$ (but globally this is not necessarily so).
Let us choose some orientation of $\Delta$, and let us orient $\Delta'$ so that locally it consists of $4$ parallel pushoffs 
of $\Delta$ in the oriented sense.
It is easy to see that $\frac14\lk(\Delta,\Delta')$ does not depend on the choice of the orientation of $\Delta$.

If $\Sigma$ is oriented, then it is co-oriented and so has positive and negative normal pushoffs $\Sigma^+$ and $\Sigma^-$.
Then we may write $\Sigma'=\Sigma^+\cup\Sigma^-$, which yields $\Delta'=\Delta^{++}\cup\Delta^{+-}\cup\Delta^{-+}\cup\Delta^{--}$, 
where $\Delta^{\delta\epsilon}$ is the intersection curve of $\Sigma^\delta$ and $\Sigma^\epsilon$.
Moreover, when each $\Delta^{\delta\epsilon}$ is oriented coherently with $\Delta$, it is easy to see that
$\lk(\Delta,\Delta^{\delta\epsilon})$ does not depend on $\delta$ and $\epsilon$.
Thus \[\tfrac14\lk(\Delta,\Delta')=\lk(\Delta,\Delta^{++})\in\Z\]
in this case.
This is the usual $\Z$-valued self-linking number of $\Delta$.

In the general case a neighborhood of each component of $\Delta$ can be of three types:
\begin{enumerate}
\item two embedded cylinders intersecting along their core curves;
\item two embedded M\"obius bands intersecting along their core curves;
\item an immersed M\"obius band self-intersecting along its core curve.
\end{enumerate}

When type (3) does not occur, we have a decomposition $\Delta'=\Delta^{\pm\pm}\cup\Delta^{\pm\mp}$, with
$\lk(\Delta,\Delta^{\pm\pm})=\lk(\Delta,\Delta^{\pm\mp})$ leading to 
\[\tfrac14\lk(\Delta,\Delta')=\tfrac12\lk(\Delta,\Delta^{\pm\pm})\in\tfrac12\Z\]
in this case.
This can be seen to be the same as Siebenmann's half-integer self-linking number for embedded unions 
of annuli and M\"obius bands \cite{GM}*{Appendix, \S1}.

But when $\Delta$ has an odd number of components of type (3), it is easy to see that
\[\tfrac14\lk(\Delta,\Delta')\notin\tfrac12\Z.\]
\end{remark}

\begin{remark} The relation between the term $\tfrac14\lk(G,G')$ in the statement of Theorem~\ref{cor-main}
and the $\frac14\Z$-valued self-linking number of Remark \ref{quarter} is easiest to describe in the case where 
each $l_{ij}=1$.
In this case each $K_i$ meets each of $\Sigma_j$ and $\Sigma_k$ in precisely one point of positive sign, where $(i,j,k)$ is 
a cyclic shift of $(1,2,3)$.
Let us cancel these two points by connecting $\Sigma_j$ with $-\Sigma_k$ by a tube going along $K_i\but b_i$.
When this is done for each $i$, we get an immersed surface $\Sigma$ bounded by $L$.
By construction $\Sigma$ does not intersect its own boundary, so the construction of Remark \ref{quarter} applies to it.
Thus we get $\Delta$ and $\Delta'$, and it is easy to see that \[\tfrac14\lk(G,G')=\tfrac14\lk(\Delta,\Delta').\]
Although each $\Sigma_i$ is orientable, $\Sigma$ is non-orientable; moreover, $\Delta$ contains precisely one component
of type (3) in the notation of Remark \ref{quarter} (see Example \ref{moebius}).
\end{remark}

\subsection{Quasi-Hopf links}

Let $L_n=(K_1,K_2,K_3)$ be obtained from the Hopf link $(K_2,K_3)$ by adding a component $K_1$ such that $-K_1$
is a pushoff of $K_2$ along a framing with self-linking number $-n$ (see Figure \ref{3-comp-figure}, where
the upper part illustrates the case $n>0$ and the lower part the case $n<0$).
Thus the pairwise linking numbers $l_{ij}=\lk(K_i,K_j)$ are $l_{12}=n$, $l_{23}=1$ and $l_{31}=-1$.

\begin{corollary} \label{computation1} $M_{L_n}=0$.
\end{corollary}

\begin{proof}
We may assume that $n\ne 0$ as $M_{L_0}=0$ by property (2) of Theorem \ref{axioms0}.

\begin{figure}[h]
\includegraphics[width=\linewidth]{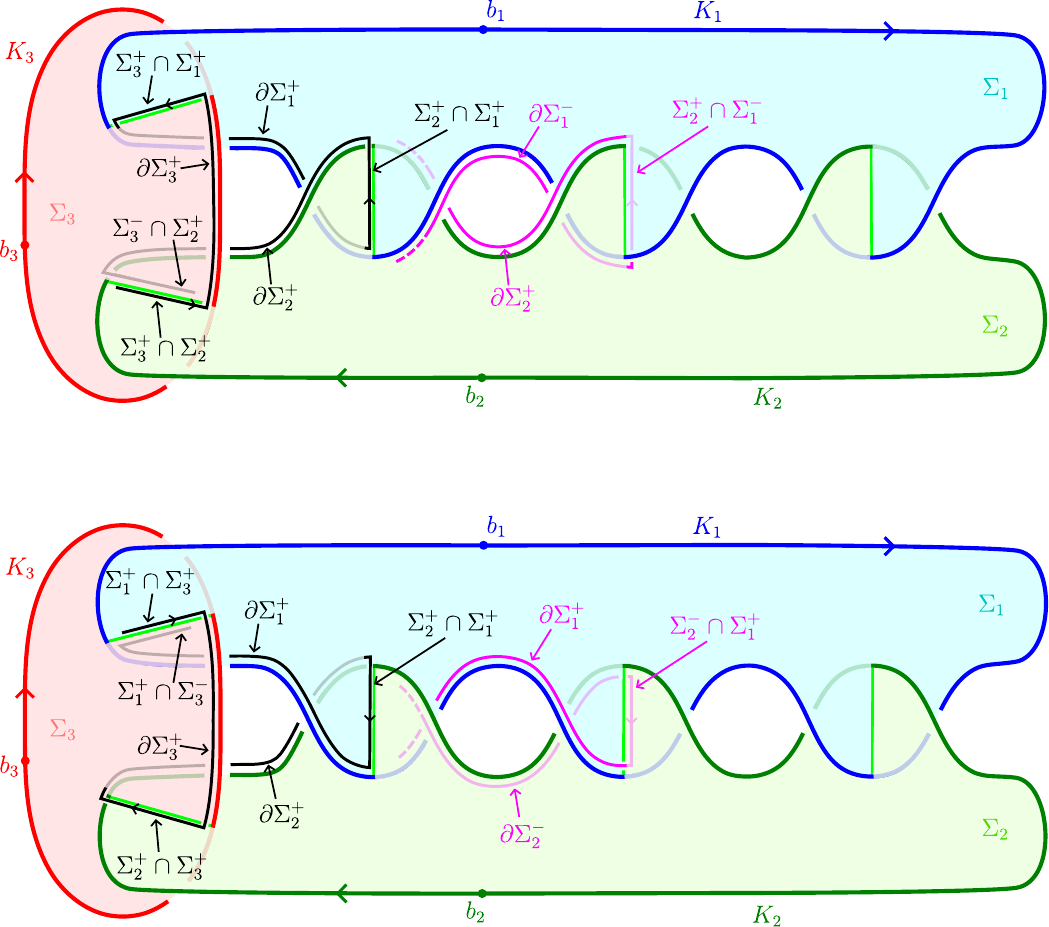}
\caption{}
\label{3-comp-figure}
\end{figure}

In the notation of Theorem \ref{cor-main} we have
$G=\Sigma_2\cap\Sigma_1+n\Sigma_3\cap\Sigma_2+n\Sigma_3\cap\Sigma_1+J$
and $G'=\Sigma_2'\cap\Sigma_1'+n\Sigma_3'\cap\Sigma_2'+n\Sigma_3'\cap\Sigma_1'+J'$
(using that $\Sigma_i\cap\Sigma_j=-\Sigma_j\cap\Sigma_i$).
Thus $G$ is a sum of $|n|$ cycles $G_1+\dots+G_{|n|}$, where
\[G_i=\begin{cases}A_i+\Sigma_3\cap\Sigma_2+\Sigma_3\cap\Sigma_1-J_{i1}-J_{i2}-J_{i3}&\text{ if }n>0\\
A_i+\Sigma_2\cap\Sigma_3+\Sigma_1\cap\Sigma_3+J_{i1}+J_{i2}+J_{i3}&\text{ if }n<0,
\end{cases}\]
where $A_i$ is the $i$th arc in $\Sigma_2\cap\Sigma_1$ (counting from left to right in
Figure \ref{3-comp-figure}) and each $J_{ij}$ is a subarc of $K_j\but\{b_j\}$.
Similarly $G'$ is a sum of $|n|$ cycles $G'_1+\dots+G'_{|n|}$, where
\[G'_i=\begin{cases}A_i'+\Sigma_3'\cap\Sigma_2'+\Sigma_3'\cap\Sigma_1'-J_{i1}'-J_{i2}'-J_{i3}'&\text{ if }n>0\\
A_i'+\Sigma_2'\cap\Sigma_3'+\Sigma_1'\cap\Sigma_3'+J_{i1}'+J_{i2}'+J_{i3}'&\text{ if }n<0.
\end{cases}\]
Roughly one fourth of $G_1'$ and a still smaller part of $G_2'$ are shown in Figure \ref{3-comp-figure} (compare Example \ref{moebius}).

We have $\frac14\lk(G,G')=\sum_{i,j=1}^{|n|}\frac14\lk(G_i,G'_j)$.
It is not hard to see that 
\[\tfrac14\lk(G_i,G'_j)=\begin{cases}
-\frac14\delta_{ij}+2\min(i,j)-1&\text{ if }n>0\\
\phantom{-}\frac14\delta_{ij}-2\min(i,j)+1&\text{ if }n<0,
\end{cases}\]
where $\delta_{ij}$ is the Kronecker symbol.
Thus $\frac14\lk(G,G')=\sgn(n)\big(\sigma_{|n|}-\frac14|n|\big)$,
where $\sigma_n=\sum_{i,j=1}^n\big(2\min(i,j)-1\big)$ for $n>0$.

\begin{lemma} \label{sum-min} (a) $\sum_{i,j=1}^n\min(i,j)=\sum_{k=1}^n k^2=\frac{n(n+1)(2n+1)}6=\frac13n^3+\frac12n^2+\frac16n$.
\smallskip

(b) $\sum_{i,j=1}^n\big(2\min(i,j)-1\big)=\frac23n^3+\frac13n$.
\end{lemma}

Here (b) follows from (a).
The second identity in (a) is well-known and the third is easy, so we prove only the first one.

\begin{proof} Let us count in two ways the number of squares that are contained in the $n\x n$ square grid
$\{0,\dots,n\}\x[0,n]\cup[0,n]\x\{0,\dots,n\}$.
The number of squares whose upper right corner is at $(i,j)$ is $\min(i,j)$.
Hence the total number of squares is $\sum_{i,j=1}^n\min(i,j)$.

On the other hand, the number of $k\x k$ squares is the same as the number of their
upper right corners, which is the number of nodes in the $(n-k)\x(n-k)$ square grid.
Hence the total number of squares is $\sum_{k=1}^n(n-k+1)^2=\sum_{k=1}^n k^2$.
\end{proof}

Let us return to the proof of Corollary \ref{computation1}.

By Lemma \ref{sum-min}(b), $\frac14\lk(G,G')=\sgn(n)\big(\frac23|n|^3+\frac13|n|-\frac14|n|\big)=\frac23n^3+\frac1{12}n$.

By Theorem \ref{cor-main}, $M_{L_n}=-n\big(-\tfrac12(n-n-1)\big)^2-\tfrac13(-n)(n^2+n^2+1)-\tfrac14\lk(G,G')$.
Thus $M_{L_n}=-\frac14n+\frac23n^3+\frac13n-\big(\frac23n^3+\frac1{12}n\big)=0$.
\end{proof}

\begin{figure}[h]
\includegraphics[width=0.8\linewidth]{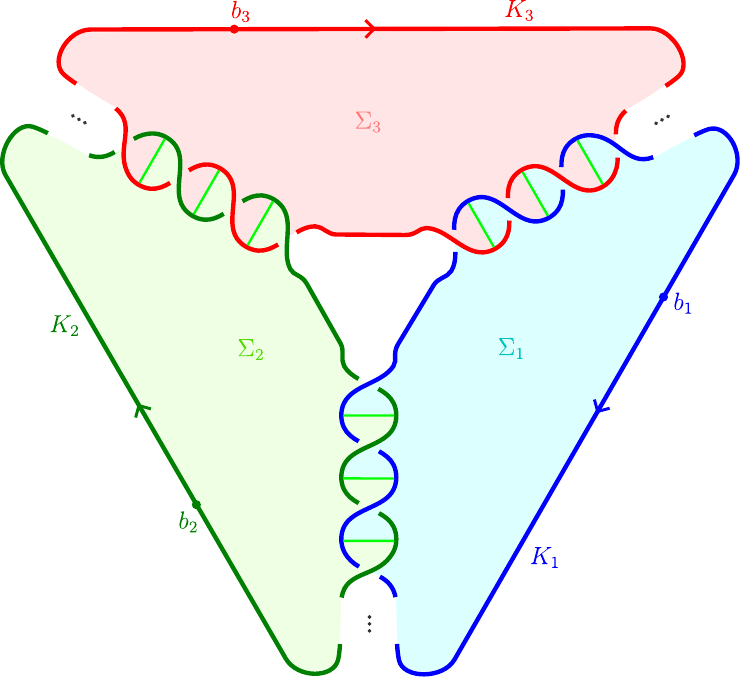}
\caption{}
\label{hopf3}
\end{figure}

\subsection{More general quasi-Hopf links}

Let $H(a,b,c)$ be the link with pairwise linking numbers $l_{12}=a$, $l_{23}=b$ and $l_{31}=c$ that is shown in Figure \ref{hopf3}.
Let us note that $H(n,1,-1)$ coincides with the link $L_n$ from Corollary~\ref{computation1}.

\begin{corollary} $M_{H(a,b,c)}=-\frac1{12}abc(ab+bc+ca)(ab+bc+ca+1)$.
\end{corollary}

This follows from \cite{pII}*{Theorem C and Corollary 1.19(a)} (where
\cite{pII}*{Theorem C} is in turn proved using Theorem \ref{axioms0}), but we also include a direct verification.

\begin{proof} Let us write $H(a,b,c)=(K_1,K_2,K_3)$; thus $a=l_{12}$, $b=l_{23}$ and $c=l_{31}$, where $l_{ij}=\lk(K_i,K_j)$.
Let $\lambda=l_{12}l_{23}l_{31}$.
In the notation of Theorem \ref{cor-main}, $G$ is the sum $\sum_{p=1}^{|l_{12}|}\sum_{q=1}^{|l_{23}|}\sum_{r=1}^{|l_{31}|}G_{pqr}$
of $|\lambda|$ cycles \[G_{pqr}=A_{12;\,p}+A_{23;\,q}+A_{31;\,r}+J_{1;\,pq}+J_{2;\,qr}+J_{3;\,rp},\] 
where $A_{ij;\,p}$ is the $p$th arc in $\sgn(l_{ik}l_{jk})\Sigma_i\cap\Sigma_j$ (counting from the center in Figure \ref{hopf3}),
with $(i,j,k)$ being a cyclic shift of $(1,2,3)$, and $J_{i;\,pq}$ is a subarc of $\sgn(\lambda)K_i\but\{b_i\}$.
Similarly $G'$ is a sum $\sum_{p=1}^{|l_{12}|}\sum_{q=1}^{|l_{23}|}\sum_{r=1}^{|l_{31}|}G_{pqr}'$
of $|\lambda|$ cycles \[G_{pqr}'=A_{12;\,p}'+A_{23;\,q}'+A_{31;\,r}'+J_{1;\,pq}'+J_{2;\,qr}'+J_{3;\,rp}'.\]

We have $\frac14\lk(G,G')=\sum_{p,p'=1}^{|l_{12}|}\sum_{q,q'=1}^{|l_{23}|}\sum_{r,r'=1}^{|l_{31}|}\frac14\lk(G_{pqr},G'_{p'q'r'})$.
Similarly to Corollary \ref{computation1} it is not hard to see that 
\begin{align*}\tfrac14\lk(G_{pqr},G'_{p'q'r'})=&\sgn(l_{12})\big(-\tfrac14\delta_{pp'}+2\min(p,p')-1\big)\\
+&\sgn(l_{23})\big(-\tfrac14\delta_{qq'}+2\min(q,q')-1\big)\\
+&\sgn(l_{31})\big(-\tfrac14\delta_{rr'}+2\min(r,r')-1\big),
\end{align*}
where $\delta_{ij}$ is the Kronecker symbol.
Then by Lemma \ref{sum-min}(a) 
\begin{align*}\tfrac14\lk(G,G')=&l_{23}^2l_{31}^2\sgn(l_{12})\big(-\tfrac14|l_{12}|+\tfrac23|l_{12}|^3+\tfrac13|l_{12}|\big)\\
+&l_{31}^2l_{12}^2\sgn(l_{23})\big(-\tfrac14|l_{23}|+\tfrac23|l_{23}|^3+\tfrac13|l_{23}|\big)\\
+&l_{12}^2l_{23}^2\sgn(l_{31})\big(-\tfrac14|l_{31}|+\tfrac23|l_{31}|^3+\tfrac13|l_{31}|\big).
\end{align*}
Hence $\tfrac14\lk(G,G')=\frac23a^2b^2c^2(a+b+c)+\frac1{12}abc(ab+bc+ac)$.
Finally, by Theorem \ref{cor-main} 
\begin{multline*}
M_{H(a,b,c)}=\tfrac14abc(ab+bc+ac)^2-\tfrac13abc(a^2b^2+b^2c^2+c^2a^2)-\tfrac14\lk(G,G')\\
=(\tfrac14-\tfrac13)abc(ab+bc+ac)^2-\tfrac1{12}abc(ab+bc+ac).
\end{multline*}

\end{proof}

\subsection{Theorem C}

\begin{mainthm} \label{main-analytic}
Let $L=(K_1,K_2,K_3)$ be a link and for each $i=1,2,3$ let $\Sigma_i$ be a Seifert surface of 
the knot $K_i$ which for each $j\ne i$ intersects $\Sigma_j$ transversely and meets $K_j$ transversely 
in $|l_{ij}|$ points, where $l_{ij}=\lk(K_i,K_j)$.
Also let $b_i$ be a basepoint of $K_i$ disjoint from the $\Sigma_j$ for $j\ne i$.
Then 
\[M_L=\lambda(\mu+\tfrac12\nu)^2-\tfrac13\lambda\kappa-\tfrac14\lk(G,G'),\]
where 
\begin{itemize}
\item $\lambda=l_{12}l_{23}l_{31}$;
\item $\mu$ is the algebraic number of triple points between $\Sigma_1$, $\Sigma_2$ and $\Sigma_3$;
\item $\nu=l_{12}l_{13}(1-2\nu_1)+l_{23}l_{21}(1-2\nu_2)+l_{31}l_{32}(1-2\nu_3)$,
where $\nu_i$ is the probability%
\footnote{Hereafter by the {\it probability} of a random element of a set $S$ to belong to a subset $T\subset S$
we mean the ratio of the cardinality of $T$ to the cardinality of $S$.
(The probability $\wp$ of a random element of $\emptyset$ to belong to $\emptyset$ is not defined, but   $0\cdot\wp$ is defined as $0$ by convention.)}
that for a random ordered pair of a point $p_j\in K_i\cap\Sigma_j$
and a point $p_k\in K_i\cap\Sigma_k$, where $(i,j,k)$ is a cyclic shift of $(1,2,3)$, the cyclic order 
of the triple $(b_i,p_j,p_k)$ along $K_i$ agrees with the orientation of $K_i$;
\item $\kappa=(l_{31}l_{21})^2(1-3\kappa_1)+(l_{32}l_{12})^2(1-3\kappa_2)+(l_{13}l_{23})^2(1-3\kappa_3)$,
where $\kappa_i$ is the probability that for a random ordered triple of a point $p_j\in K_i\cap\Sigma_j$
and two points $p_k,p_k'\in K_i\cap\Sigma_k$, where $i$, $j$ and $k$ are pairwise distinct, $p_j$
is sandwiched between $p_k$ and $p_k'$ on the arc $K_i\but\{b_i\}$;
\item $G$ and $G'$ are the $1$-cycles given by
\begin{alignat*}{5}
G&=l_{13}l_{23}\,(\Sigma_1\cap\Sigma_2)&&+l_{21}l_{31}\,(\Sigma_2\cap\Sigma_3)&&+l_{32}l_{12}\,(\Sigma_3\cap\Sigma_1)+J,\\
G'&=l_{13}l_{23}\,(\Sigma_1'\cap\Sigma_2')&&+l_{21}l_{31}\,(\Sigma_2'\cap\Sigma_3')&&+l_{32}l_{12}\,(\Sigma_3'\cap\Sigma_1')+J';
\end{alignat*}
here $\Sigma_i'=\Sigma_i^++\Sigma_i^-$, where $\Sigma_i^+$ (resp.\ $\Sigma_i^-$) is a close pushoff of $\Sigma_i$ 
along its positive (resp.\ negative) normal vector; $J$ is a formal sum of subarcs of the arcs $K_i\but\{b_i\}$; and 
$J'$ is a formal sum of subarcs of the arcs $\partial\Sigma_i^\pm\but\{b_i^\pm\}$, where each $b_i^\pm$ is the copy
of $b_i$ on $\partial\Sigma_i^\pm$.
\end{itemize}
\end{mainthm}

\begin{proof}
By combining Propositions \ref{triple}, \ref{lkLambdaGamma} and \ref{self-linking3} along with Remarks \ref{non-transverse}(c) 
and \ref{local-global}, we arrive at a geometric interpretation of $M_L$ in terms of immersed surfaces intersecting along
the meridional disks $D_i$ (see Proposition \ref{meridional surfaces}).
For practical purposes it is more convenient to state this result in terms of mutually transverse Seifert surfaces ---
which can be obtained from the former ones by just pushing them slightly off the disks $D_i$.
This is what is done in Theorem \ref{main-analytic}.
\end{proof}

\section{Properties of the invariant}

\subsection{Invariance}\label{invariance-sec}

\begin{lemma} \cite{Ar1}*{\S2.2}, \cite{ArKh}*{Theorem III.1.15} \label{beta-independence} 
Let $\omega$ and $\omega'$ be (possibly equal) closed $2$-forms on $S^3$.
Let $\left<\omega,\omega'\right>=\int_{S^3}\beta\wedge\omega'$, where $\beta$ is a $1$-form with $d\beta=\omega$.
Then $\left<\omega,\omega'\right>$ does not depend on the choice of $\beta$.
\end{lemma}

In particular, this implies that $M_L$ does not depend on the choice of $\beta$.

\begin{proof} 
If $\beta'$ is another $1$-form with $d\beta'=\omega$, then $\beta-\beta'$ is closed and hence 
there exists a smooth function $f$ on $S^3$ such that $df=\beta-\beta'$.
Then $\int_{S^3}\beta\wedge\omega'-\int_{S^3}\beta'\wedge\omega'=\int_{S^3}df\wedge\omega'=\int_{S^3}d(f\omega')=0$
since $\partial S^3=\emptyset$.
\end{proof}

\begin{proposition} \label{alpha-independence}
$M_L$ does not depend on the choice of the $1$-forms $\alpha_i$.
\end{proposition}

A version of this computation for magnetic fields is outlined in \cite{A21'}*{\S4.2} but 
it omits a number of steps and contains two errors (see Remark \ref{last-definition}(b)).

\begin{proof} By symmetry it suffices to consider the case of $\alpha_1$.
Let $\alpha'_1$ be another $1$-form on $S^3$ satisfying $d\alpha'_1=\omega_1$
and $\alpha'_1|_{U_j}=l_{1j}\eta_j$ for $j=2,3$.
Then $d(\alpha'_1-\alpha_1)=0$, so $\alpha'_1-\alpha_1=df$ for some function $f$ on $S^3$.
Since $\alpha_1'-\alpha_1$ vanishes on $U_2$ and $U_3$, we have constants $c_2:=f|_{U_2}$ and $c_3:=f|_{U_3}$.

Let $I'$, $\Omega'$ and $\beta'$ be defined similarly to $I$, $\Omega$ and $\beta$ respectively but with $\alpha_1'$ 
in place of $\alpha_1$.
Thus $I'=I+\int_{S^3}df\wedge\alpha_2\wedge\alpha_3$.
Let us note that $d(f\alpha_2\wedge\alpha_3)=df\wedge\alpha_2\wedge\alpha_3+f\omega_2\wedge\alpha_3-f\alpha_2\wedge\omega_3$.
Hence \[\int\limits_{S^3}df\wedge\alpha_2\wedge\alpha_3=\int\limits_{S^3}f\alpha_2\wedge\omega_3-\int\limits_{S^3}f\omega_2\wedge\alpha_3
=c_3\int\limits_{U_3}\omega_3\wedge\alpha_2-c_2\int\limits_{U_2}\omega_2\wedge\alpha_3=(c_3-c_2)l_{23}.\tag{$*$}\]
Thus $I'=I+(c_3-c_2)l_{23}$.

Next, we have $\Omega'=\Omega+l_{13}l_{23}df\wedge\alpha_2+l_{32}l_{12}\alpha_3\wedge df$.
Let \[\gamma=l_{13}l_{23}(f-c_2)\alpha_2-l_{32}l_{12}(f-c_3)\alpha_3.\]
Since $d\alpha_i=\omega_i$ has support in $U_i$ and $f-c_i$ vanishes on $U_i$, we have
$d\gamma=l_{13}l_{23}df\wedge\alpha_2+l_{32}l_{12}\alpha_3\wedge df$.
Thus $\beta'=\beta+\gamma$.
Hence $\beta'\wedge d\beta'=\beta\wedge d\beta+\gamma\wedge d\gamma+\beta\wedge d\gamma+\gamma\wedge d\beta$.
Let us note that $d(\gamma\wedge\beta)=d\gamma\wedge\beta-\gamma\wedge d\beta$.
Hence $\beta\wedge d\gamma=d\gamma\wedge\beta=\gamma\wedge d\beta+d(\gamma\wedge\beta)$.
Therefore \[\int_{S^3}\beta'\wedge d\beta'=\int_{S^3}\beta\wedge d\beta+\int_{S^3}\gamma\wedge d\gamma+2\int_{S^3}\gamma\wedge d\beta.\]

Now $\gamma\wedge d\beta=\gamma\wedge\Omega=l_{13}l_{23}(f-c_2)l_{32}l_{12}\,\alpha_2\wedge\alpha_3\wedge\alpha_1-
l_{32}l_{12}(f-c_3)l_{13}l_{23}\,\alpha_3\wedge\alpha_1\wedge\alpha_2$.
Thus $\gamma\wedge d\beta=\lambda l_{23}(c_3-c_2)\alpha_1\wedge\alpha_2\wedge\alpha_3$.
So $\int_{S^3}\gamma\wedge d\beta=\lambda l_{23}(c_3-c_2)I$.

Next, $\gamma\wedge d\gamma=l_{13}l_{23}(f-c_2)l_{32}l_{12}\,\alpha_2\wedge\alpha_3\wedge df-
l_{32}l_{12}(f-c_3)l_{13}l_{23}\,\alpha_3\wedge df\wedge\alpha_2$.
Hence $\gamma\wedge d\gamma=\lambda l_{23}(c_3-c_2)df\wedge\alpha_2\wedge\alpha_3$.
Using again ($*$), we get $\int_{S^3}\gamma\wedge d\gamma=\lambda l^2_{23}(c_3-c_2)^2$.

Finally we get
\begin{multline*}
\int_{S^3}\beta'\wedge d\beta'-\int_{S^3}\beta\wedge d\beta=\lambda l^2_{23}(c_3-c_2)^2+2\lambda l_{23}(c_3-c_2)I
=\lambda\big(I+(c_3-c_2)l_{23}\big)^2-\lambda I^2\\=\lambda (I')^2-\lambda I^2.
\end{multline*}
\end{proof}

\begin{lemma} \label{eta-independence} $M_L$ does not depend on the choice of the $1$-forms $\eta_i$.
\end{lemma}

\begin{proof} By symmetry it suffices to consider the case of $\eta_1$.
Let $\eta'_1$ be another representative of $1\in H^1(U_1)$.
Then $\eta'_1-\eta_1=df$ for some smooth function $f$ on $U_1$.
Let us extend $f$ to a smooth function on $S^3$ vanishing outside of a slightly larger
solid torus $U_1^+$.
By Lemma \ref{meridional form} $l_{13}\alpha_2-l_{12}\alpha_3$ vanishes on $U_1$, and
in view of this by Proposition \ref{alpha-independence} we may assume that it vanishes even on $U_1^+$.
Let $\alpha'_i=\alpha_i+l_{1i}df$ for $i=2,3$.
Then $d\alpha'_i=\omega_i$ and $\alpha'_i|_{U_1}=l_{1i}\eta'_1$.
Let us note that \[\alpha_2'\wedge\alpha_3'-\alpha_2\wedge\alpha_3=
(\alpha_2'-\alpha_2)\wedge\alpha_3'+\alpha_2\wedge(\alpha_3'-\alpha_3)=
l_{12}df\wedge\alpha_3'+l_{13}\alpha_2\wedge df=
df\wedge(l_{12}\alpha_3-l_{13}\alpha_2)\] since $df\wedge df=0$.
Now $df\wedge(l_{12}\alpha_3-l_{13}\alpha_2)=0$
since $l_{12}\alpha_3-l_{13}\alpha_2$ vanishes on $U_1^+$ and
$df$ vanishes outside $U_1^+$.
Let $I'$ and $\Omega'$ be defined similarly to $I$ and $\Omega$ respectively
but with $\alpha_i'$ in place of $\alpha_i$ for $i=2,3$.
Then $I'=I$ due to $\alpha_2'\wedge\alpha_3'=\alpha_2\wedge\alpha_3$ and also
$\Omega'-\Omega=l_{13}l_{23}l_{12}\alpha_1\wedge df+
l_{32}l_{12}l_{13}df\wedge\alpha_1=0$.
\end{proof}

\begin{lemma} \label{omega-independence} $M_L$ does not depend on the choice of the $2$-forms $\omega_i$.
\end{lemma}

\begin{proof} By symmetry it suffices to consider the case of $\omega_1$.
Let $\omega'_1$ be another representative of $1\in H^2(U_1,\partial U_1)$.
Then $\omega'_1-\omega_1=d\gamma$ for some $1$-form $\gamma$ with compact support in $\Int U_1$.
Let $\alpha'_1=\alpha_1+\gamma$ and let $I'$ and $\Omega'$ be defined similarly to $I$ and $\Omega$ respectively
but with $\alpha_1'$ in place of $\alpha_1$.
Then $\Omega'-\Omega=l_{13}l_{23}\gamma\wedge\alpha_2+l_{32}l_{12}\alpha_3\wedge\gamma=
l_{23}\gamma\wedge(l_{13}\alpha_2-l_{12}\alpha_3)=0$ since $\gamma$ has support in $U_1$ but 
$l_{13}\alpha_2-l_{12}\alpha_3$ vanishes on $U_1$.
Also $I'-I=\int_{S^3}\gamma\wedge\alpha_2\wedge\alpha_3=0$ since $\gamma$ has support in $U_1$ 
but $\alpha_2\wedge\alpha_3$ vanishes on $U_1$.
\end{proof}

\begin{proof}[Proof of Theorem \ref{invariance}]
 By Proposition \ref{alpha-independence} and Lemmas \ref{beta-independence}, \ref{eta-independence} and
\ref{omega-independence} $M$ is well-defined as a function of $L$ and the tubular neighborhood $U$.
By pulling back all the forms we see that $M$ depends only on the class of $(U,L)$ up to 
orientation-preserving diffeomorphism of $S^3$.
Finally, since every link $L$ has a unique tubular neighborhood up to an ambient isotopy, $M$ 
is a link invariant.
\end{proof}

\subsection{$1$-forms and surfaces} \label{modeling}

Now let us approach the above constructions in a more geometric language.

\begin{lemma} \label{seifert} Let $\Sigma$ be a Seifert surface for a knot $K$ or more generally an immersed surface bounded by $K$, 
let $U$ be a closed neighborhood of $K$ and let $N$ be a closed neighborhood of $\Sigma$ containing $U$.
Then for every closed $2$-form $\omega$ with support in $U$ there exists a $1$-form $\alpha$ with support in $N$ such that $d\alpha=\omega$.
\end{lemma}

\begin{proof} Since the inclusion induced map $H_1(K)\to H_1(\Sigma)$ is trivial, so is the inclusion induced map
$H^2_c(\Int U)\to H^2_c(\Int N)$, or equivalently the support extending map 
$H^2(S^3,\,\overline{S^3\but U})\to H^2(S^3,\,\overline{S^3\but N})$.
\end{proof}

\begin{remark} \label{seifert2}
Let us note a more explicit construction of $\alpha$ for a certain specific $\omega$.
Let $\Sigma$ be a connected compact $2$-manifold with boundary and let $\beta$ be a closed $1$-form on $\Sigma\x I$
vanishing on a neighborhood of $\Sigma\x\partial I$ and representing $1\in H^1_c(\Sigma\x\Int I)$.%
\footnote{Specifically, we may set $\beta=\pi^*(f\,dx)$, where $\pi\:\Sigma\x I\to I$ is the projection and $f$ is 
a smooth function on the unit interval $I$ vanishing on $\partial I$ and such that $\int_I f\,dx=1$.}
Let $C$ be a closed tubular neighborhood of $\partial\Sigma$ in $\Sigma$ and let $f$ be a smooth function on $\Sigma\x I$
vanishing on a neighborhood of $\partial\Sigma\x I$ and equal to $1$ on a neighborhood of $\overline{\Sigma\but C}\x I$.%
\footnote{Specifically, we may set $f|_{C\x I}$ to be the composition $\phi\pi hp$ of the projection $p\:C\x I\to C$,
a diffeomorphism $h\:C\cong\partial\Sigma\x [0,1]$, the projection $\pi\:\partial\Sigma\x [0,1]\to [0,1]$ and a smooth function 
$\phi$ on $[0,1]$ vanishing on a neighborhood of $0$ and equal to $1$ on a neighborhood of $1$.}
Then $df$ is a closed $1$-form on $\Sigma\x I$ vanishing on a neighborhood of $(\partial\Sigma\cup\overline{\Sigma\but C})\x I$
and representing $1\in H^1_c(\Int C\x I)$.
Let $\alpha=f\beta$. 
Since $\beta$ is closed, $d\alpha=df\wedge\beta$.
Clearly, $df\wedge\beta$ represents $1\in H^2_c(\Int C\x\Int I)$.
\end{remark}

\begin{remark} \label{stokes}
It is well-known that the Stokes Theorem, in the form $\int_M d\alpha=\int_{\partial M}\alpha$, 
is only true with the ``outward normal first'' convention for relating the orientations of $M$ and $\partial M$,
which says that a positive tangent frame for $M$ is given by $(v,v_1,\dots,v_{m-1})$, where $(v_1,\dots,v_{m-1})$ 
is a positive tangent frame for $\partial M$ and $v$ is an outward looking normal vector of $\partial M$.
One way to see this is by analyzing the construction of Remark \ref{seifert2} and its obvious $n$-dimensional 
generalization, which describes a homomorphism $H^{m-1}_c(\Sigma\x\Int I^{m-1})\to H^m_c(\Int C\x\Int I^{m-1})$, 
$\alpha\mapsto d(f\alpha)$, where $\Sigma$ is a manifold of nonzero dimension and $C$ is a closed neighborhood 
of $\partial\Sigma$.
\end{remark} 

Given a smooth link $L=(K_1,\dots,K_m)$ in $S^3$, let us pick a Seifert surface $S_i$ for each $K_i$.
Each $K_i$ is oriented and hence so is each $S_i$ (see Remark \ref{stokes}).
We may assume that $K_i$ is transverse to $S_j$ for each $j\ne i$.
Then $K_i\cap S_j$ is a finite set, and each of its points has a sign (it is positive if and only if
the orientations of $K_i$ and of $S_j$ at this point combine to yield a positive orientation of $S^3$).
The algebraic sum of these signs is $l_{ij}:=\lk(K_i,K_j)$.

\begin{lemma} \label{samesign}
The Seifert surfaces can be chosen so that for each $i$ and each $j\ne i$ all points in $K_i\cap S_j$ 
are of the same sign.
\end{lemma}

This is well-known but we include a proof for the convenience of the reader.

\begin{proof} If not all points in $K_i\cap S_j$ are of the same sign, then a pair of points of $K_i\cap S_j$ 
of opposite signs must be the endpoints of an arc of $K_j$ which contains no other points of $K_i\cap S_j$.
By attaching a small tube to $S_j$ along this arc we can remove this pair of points from $K_i\cap S_j$.
Proceeding in this way, we will end up with an amended $S_j$ for which all points of $K_i\cap S_j$
are of the same sign.
\end{proof}

By sliding the intersection points of the Seifert surfaces with each $K_i$ along this $K_i$ we may push all 
the sheets of all $S_j$, $j\ne i$, that intersect $K_i$ onto a single meridional disk $D_i$ of a tubular 
neighborhood $U_i$ of $K_i$ that intersects $L$ transversely in a single point.
Thus we obtain

\begin{proposition} \label{meridional surfaces}
Given a link $L=(K_1,\dots,K_m)$, a tubular neighborhood $U=(U_1,\dots,U_m)$ of $L$ and meridional disks $D_i$ of $U_i$, 
each $K_i$ bounds an immersed surface $\Sigma_i$ that meets $U_i$ in an embedded annulus and each $U_j$, $j\ne i$, 
in $|l_{ij}|$ disks each embedded onto $D_j$.
Moreover, the $\Sigma_i$ have no self-intersections except at the $D_j$ and intersect each other and the pairwise intersections 
$\Sigma_j\cap\Sigma_k$ transversely except at the $D_i$. 
\end{proposition}

Let us note that if the $1$-forms $\alpha_i$ are appropriately modeled on such immersed surfaces $\Sigma_i$ (see Remark \ref{seifert2}), 
they will satisfy the conditions of Lemma \ref{meridional form}.

\subsection{Satellitability}

\begin{theorem} \label{satellitability} $M_L$ is $4$-satellitable, that is, for every link $L=(K_1,K_2,K_3)$, if each $K_i$
is replaced by a knot $K_i'\subset T_i$ in a tubular neighborhood $T=(T_1,T_2,T_3)$ of $L$, then $M_L$ gets multiplied by 
$(p_1p_2p_3)^4$, where $[K_i']=p_i[K_i]\in H_1(T_i)$.
\end{theorem}

\begin{proof} Given a link $L=(K_1,K_2,K_3)$, let $U=(U_1,U_2,U_3)$, $D_i$ and $\Sigma_i$ be as 
in Proposition \ref{meridional surfaces}.
Let $L'=(K'_1,K'_2,K'_3)$ be a $(p_1,p_2,p_3)$-satellite of $L$ contained in $\Int U$ and such that 
each $[K'_i]=p_i\in H_1(U_i)$.
Let $U'=(U'_1,U'_2,U'_3)$ be a tubular neighborhood of $L'$ contained in $\Int U$ and for $i=1,2,3$
let $D'_i$ be a meridional disk of $U'_i$ meeting $K'_i$ transversely in a single point.

On the other hand, let $(Q,Q')$ be a Hopf link in $S^3$ and let $N$, $N'$ be tubular neighborhoods
of $Q$, $Q'$ respectively such that $N'=\overline{S^3\but N}$.
Also let $D$ be a meridional disk of $N$ meeting $Q$ transversely in a single point.
For $i=1,2,3$ let $h_i\:U_i\to N'$ be a diffeomorphism sending $\Sigma_i\cap\partial U_i$ onto $\partial D$.
Proposition \ref{meridional surfaces} applied to the link $\big(Q,\,h_i(K'_i)\big)$, its tubular 
neighborhood $\big(N,\,h_i(U'_i)\big)$ and disks $D$, $h_i(D'_i)$ yields immersed surfaces $F_i$ and $F'_i$ 
bounded by $Q$ and $h_i(K'_i)$ respectively.
Thus $F_i$ meets $h_i(U'_i)$ in $|p_i|$ disks each embedded onto $h_i(D'_i)$, and $F'_i$ meets $N$ in $|p_i|$ disks 
each embedded onto $D$.
Also $F_i$ meets $N$ in an embedded annulus, so we may assume that it meets $\partial N=\partial N'$ in
$h_i(\partial D_i)$.

Now $h_i^{-1}(F'_i\cap N')$ is an immersed surface with $|p_i|$ holes which is bounded by $K'_i$ in $U_i$.
The boundary of each hole is $\Sigma_i\cap\partial U_i$, so we may fill in each hole with a copy of 
$\overline{\Sigma_i\but U}$ and obtain an immersed surface with 
$|p_i|(|l_{ij}|+|l_{ik}|)$ holes, bounded by $K'_i$ in $\overline{S^3\but (U_j\cup U_k)}$, 
where $i$, $j$ and $k$ are pairwise distinct.
The boundaries of the new holes are $\partial D_j$ and $\partial D_k$, so we may fill in these holes
with copies of $h_j^{-1}(F_j\cap N')$ and $h_k^{-1}(F_k\cap N')$ and obtain an immersed surface
$\Sigma'_i$ (without holes) bounded by $K'_i$ in $S^3$.
Clearly, the immersed surfaces $\Sigma'_i$ satisfy the conditions of Proposition \ref{meridional surfaces} for 
the link $L'$, the tubular neighborhood $U'$ and the meridional disks $D'_i$.

Now let $\alpha_i$ and $\alpha'_i$ be $1$-forms appropriately modeled on the immersed surfaces 
$\Sigma_i$ and $\Sigma'_i$ respectively.
Then we may assume that each $\alpha'_i=p_i\alpha_i$ on $\overline{S^3\but U}$ and $\alpha'_i|_{U_j}=p_il_{ij}\tilde\eta_j$ 
for $j\ne i$, where the $1$-form $\tilde\eta_j$ on $U_j$ does not depend on $i$.
Then $\alpha'_j\wedge\alpha'_k$ vanishes on $U_i$ whenever $i$, $j$ and $k$ are pairwise distinct.
Hence $\alpha'_1\wedge\alpha'_2\wedge\alpha'_3$ vanishes on $U$ and
equals $p_1p_2p_3\,\alpha_1\wedge\alpha_2\wedge\alpha_3$ on $\overline{S^3\but U}$.
Writing $\lambda'$, $I'$, $l'_{ij}$, $\Omega'$ and $\beta'$ respectively for $\lambda$, $I$, $l_{ij}$, $\Omega$ and $\beta$
evaluated with $L'$ and $\alpha_i'$ in place of $L$ and $\alpha_i$, we get that $\lambda'(I')^2=p_1^2p_2^2p_3^2\lambda(p_1p_2p_3 I)^2$.

Finally, for a cyclic permutation $(i,j,k)$ of $(1,2,3)$ we have 
\[\Omega'|_{U_i}=l'_{ik}l'_{jk}\,\alpha'_i\wedge\alpha'_j+l'_{kj}l'_{ij}\,\alpha'_k\wedge\alpha'_i|_{U_i}
=p_ip_j^2p_k^2\lambda(\alpha'_i\wedge\tilde\eta_i+\tilde\eta_i\wedge\alpha_i)=0.\]
Thus $\Omega'$ vanishes on $U$, and it is easy to see that $\Omega'=(p_1p_2p_3)^2\Omega$ on $\overline{S^3\but U}$.
Hence $\beta'\wedge d\beta'=(p_1p_2p_3)^4\beta\wedge d\beta$.
\end{proof}

\subsection{Self-linking and the Sato--Levine invariant}

\begin{lemma} \label{self-linking}
Suppose that immersed oriented surfaces $\Sigma_1$ and $\Sigma_2$ (possibly with boundary) in $S^3$ 
intersect transversely along a closed embedded (but possibly disconnected) curve $C$.
Let $\alpha_1$ and $\alpha_2$ be $1$-forms on $S^3$ modeled on $\Sigma_1$ and $\Sigma_2$.
If $\beta$ is a $1$-form on $S^3$ such that $d\beta=\alpha_1\wedge\alpha_2$, then $\int_{S^3}\beta\wedge d\beta=\lk(C,C^+)$,
where $C^+$ is a close pushoff of $C$ along the sum of the positive normal vectors of $\Sigma_1$ and $\Sigma_2$.
\end{lemma}

This seems to be more or less well-known, but it will be convenient to have an explicit proof as 
it will serve as a basis for more complex arguments (see Lemma \ref{self-linking2} and Proposition \ref{self-linking3} below).

\begin{proof} Let $\Sigma_i^+$ be a close pushoff of $\Sigma_i$ along its positive normal vector 
and let $\alpha_i^+$ be the corresponding $1$-form.
Thus $\Sigma_1^+$ and $\Sigma_2^+$ intersect transversely along $C^+$.
Let $Z_i$ be a narrow ribbon bounded by $\partial\Sigma_i^+\cup-\partial\Sigma_i$ and let $\zeta_i$ be the corresponding $1$-form.
Let $M_i$ be the immersed $3$-manifold bounded by $\Sigma_i\cup-\Sigma_i^+\cup Z_i$.
Let us note that since $C$ is closed, $\Sigma_1\cap\partial\Sigma_2=\partial\Sigma_1\cap\Sigma_2=\emptyset$,
and it follows that $M_1\cap Z_2=Z_1\cap M_2=\emptyset$.
Let $f_i\:S^3\to\R$ be a smooth characteristic function of $M_i$, approximating the discontinuous step function 
that counts the number of point-inverses in $M_i$.
Thus we may assume that $df_i=\alpha_i-\alpha_i^++\zeta_i$.

Let $\gamma=f_1\alpha_2-f_2\alpha_1^+$.
Then $d\gamma=df_1\wedge\alpha_2+f_1d\alpha_2-df_2\wedge\alpha_1^+-f_2d\alpha_1^+$.
Since $M_1\cap\partial\Sigma_2=M_2\cap\partial\Sigma_1^+=\emptyset$, we have $f_1d\alpha_2=f_2d\alpha_1^+=0$.
Hence $d\gamma=df_1\wedge\alpha_2-df_2\wedge\alpha_1^+=(\alpha_1-\alpha_1^++\zeta_1)\wedge\alpha_2+\alpha_1^+\wedge(\alpha_2-\alpha_2^++\zeta_2)$.
Since $Z_1\cap\Sigma_2=\Sigma_1^+\cap Z_2=\emptyset$, we have $\zeta_1\wedge\alpha_2=\alpha_1^+\wedge\zeta_2=0$.
Hence $d\gamma=\alpha_1\wedge\alpha_2-\alpha_1^+\wedge\alpha_2^+$.
Thus $d(\beta-\gamma)=\alpha_1^+\wedge\alpha_2^+$.
Since $d\beta=\alpha_1\wedge\alpha_2$, we have $\int_{S^3}(\beta-\gamma)\wedge d\beta=\lk(C^+,C)$.

Since $C$ is embedded, it contains no double points of $\Sigma_1$.
Hence $\Sigma_1$ is embedded near $C$.
So $C$ is disjoint from $\Sigma_1^+$.
Therefore $\alpha_1^+\wedge\alpha_1\wedge\alpha_2=0$. 
Hence $\gamma\wedge d\beta=(f_1\alpha_2-f_2\alpha_1^+)\wedge\alpha_1\wedge\alpha_2=0$.
Thus $\int_{S^3}\beta\wedge d\beta=\int_{S^3}(\beta-\gamma)\wedge d\beta=\lk(C^+,C)=\lk(C,C^+)$.
\end{proof}

\begin{theorem}[Akhmetiev] \label{sato-levine}
If $l_{12}=0$, then $M_L=-l_{23}^2l_{31}^2\beta_{12}$, where $\beta_{12}$ is the Sato--Levine invariant of $(K_1,K_2)$.
\end{theorem}

\begin{proof} Since $l_{12}=0$, Proposition \ref{meridional surfaces} yields immersed surfaces $\Sigma_1$ and $\Sigma_2$ 
bounded by $K_1$ and $K_2$ respectively and intersecting transversely along a closed embedded curve $C$.
Let $\alpha_1$ and $\alpha_2$ be the corresponding $1$-forms and let $\beta'$ be a $1$-form on $S^3$ such that 
$d\beta'=\alpha_1\wedge\alpha_2$.
Then by Lemma \ref{self-linking} $\int_{S^3}\beta'\wedge d\beta'=\lk(C,C^+)=\beta_{12}$.
Since $l_{12}=0$, we have $\Omega=l_{13}l_{23}\,\alpha_1\wedge\alpha_2=l_{13}l_{23}d\beta'$ and $\lambda=0$, so
$M_L=-\int_{S^3}\beta\wedge d\beta$, where $\beta=l_{13}l_{23}\beta'$.
\end{proof}

\subsection{Crossing change formula}

\begin{lemma}\label{self-linking2}
Suppose that immersed oriented surfaces $S_1$ and $S_2$ (possibly with boundary) in $S^3$ 
intersect transversely along a closed embedded (but possibly disconnected) curve.
Let $\Sigma_1$ and $\Sigma_2$ be immersed surfaces in $S^3$ such that each component of $\Sigma_i$ is a 
copy of some component of $S_i$ (but different components of $\Sigma_i$ can be different copies of 
the same component of $S_i$).
Then the assertion of Lemma \ref{self-linking} holds for $\Sigma_1$, $\Sigma_2$ and their transverse intersection $C$
(which is an immersed curve consisting of multiple copies of pairwise disjoint embedded curves).
\end{lemma}

\begin{proof} The only point in the proof of Lemma \ref{self-linking} where it does not apply literally under 
the present more general hypothesis is the assertion that $C$ contains no double points of $\Sigma_1$.
However, each component of $C$ contains no double points of each component of $\Sigma_1$.
Hence each component of $C$ is disjoint from each component of $\Sigma_1^+$.
Thus $C$ is disjoint from $\Sigma_1^+$, and the proof of Lemma \ref{self-linking} goes through.
\end{proof}

\begin{theorem} \label{x-change} $M_L$ satisfies the crossing change formula
\[M_{(K_{\1+},K_2,K_3)}-M_{(K_{\1-},K_2,K_3)}=(l_{\1'2}l_{23}l_{3\1''}-l_{\1''2}l_{23}l_{3\1'})^2\]
where the knots $K_{\1+}$ and $K_{\1-}$ differ by a positive self-intersection, $K_{\1'}$ and $K_{\1''}$ are the smoothed lobes 
of the singular knot in between and $l_{ij}=\lk(K_i,K_j)$.
\end{theorem}

\begin{proof} We may assume that $K_{\1+}$ and $K_{\1-}$ are related by a single positive crossing change on a plane diagram.
Let $J$ be the vertical segment connecting the overpass and the underpass in $K_{\1-}$ that are switched in $K_{\1+}$.
Then $\partial J$ splits $K_{\1-}$ into two arcs $J'$, $J''$, which we orient according to the orientation of $K_{\1-}$.
Let $J$ be oriented so that $J''\cup J$ is oriented coherently. 
Then $\lk(J'\cup -J,\,K_i)=l_{\1'i}$ and $\lk(J''\cup J,\,K_i)=l_{\1''i}$ for $i\ne 1$.
Proposition \ref{meridional surfaces} yields immersed surfaces $\Sigma_1$, $\Sigma_2$, $\Sigma_3$ that meet 
a tubular neighborhood of $(K_{\1-},K_2,K_3)$ in fixed meridional disks $D_1$, $D_2$, $D_3$.
We may assume that $D_1$ meets $J'$ and is disjoint from $J$.
We may also assume that $\Sigma_1$ meets $J$ transversely except at $\partial J$.

Given an $i\ne 1$, we may assume that $\Sigma_i$ meets $J$ transversely.
If not all points in $\Sigma_i\cap J$ are of the same sign, then a pair of points of $\Sigma_i\cap J$ 
of opposite signs must be the endpoints of a subarc of $J$ which contains no other points of $\Sigma_i\cap J$.
By attaching a small tube to $\Sigma_i$ along this subarc we can remove this pair of points from $\Sigma_i\cap J$.
Proceeding in this way, we will end up with an amended $\Sigma_i$ (to be still denoted $\Sigma_i$) for which 
all points of $\Sigma_i\cap J$ are of the same sign.
This sign is then that of $l_{\1''i}$, and there must be $|l_{\1''i}|$ of these points.

\begin{figure}[h]
\includegraphics[width=0.85\linewidth]{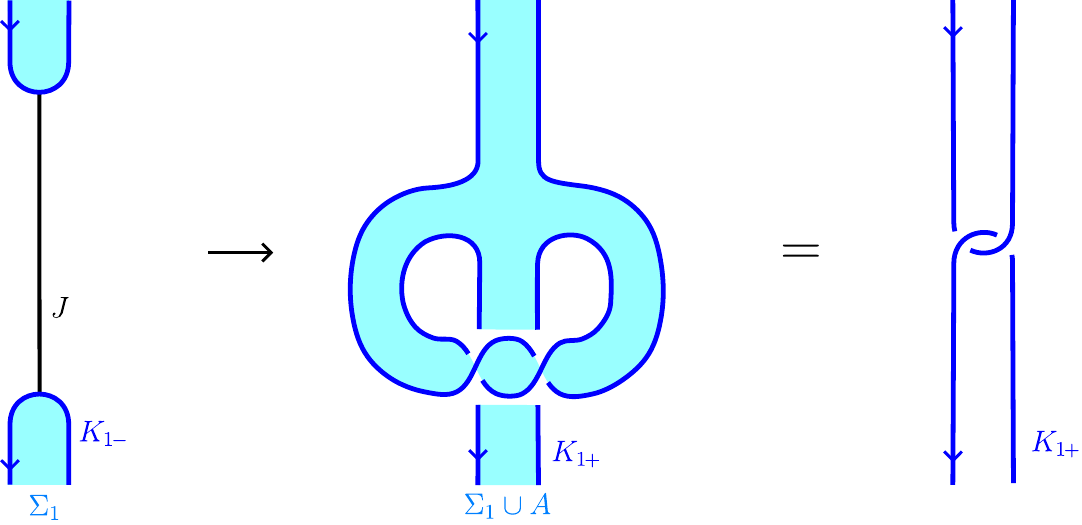}
\caption{}
\label{x-change1}
\end{figure}

Let $B$ be a ball neighborhood of $J$ which is disjoint from $(\Sigma_1\cap\Sigma_2)\cup(\Sigma_2\cap\Sigma_3)\cup(\Sigma_3\cap\Sigma_1)$
and $D_1\cup D_2\cup D_3$ and meets each $\Sigma_i$ in a union meridional disks $D_{ij}$ of the arc $J$, apart from meeting $\Sigma_1$ also 
near $\partial J$.
In order to find a surface bounded by $K_{\1+}$, let us attach to $\Sigma_1$ a small twisted embedded annulus $A$ 
which is contained in $B$, as shown in Figure \ref{x-change1}. 
Further let us replace each $D_{ij}$ with a handle $H_{ij}$ (i.e.\ an embedded punctured torus) contained in $B$,
as shown in Figure \ref{x-change2} (on the left and in the center), so that these handles are pairwise disjoint 
and nested (in one global nesting disregarding the distribution of $\partial H_{ij}$ across different surfaces 
$\Sigma_i$), and each handle meets $A$ in a closed connected curve.
Thus we obtain new immersed surfaces $\Sigma_1'$, $\Sigma_2'$ and $\Sigma_3'$ bounded by $K_{\1+}$, $K_2$ and $K_3$ respectively,
such that $\Sigma_2'\cap\Sigma'_3=\Sigma_2\cap\Sigma_3$ and $\Sigma'_1\cap\Sigma'_i=(\Sigma_1\cap\Sigma_i)\cup (A\cap H_i)$ for $i\ne 1$, 
where $H_i$ is the union of the $|l_{\1''i}|$ handles $H_{ij}$.
(The self-intersection of $\Sigma_1'$ may also contain some additional components with respect to the self-intersection of $\Sigma_1$.)
All the components of $A\cap H_i$ are parallel (up to a sign) closed curves on the twisted annulus $A$ and 
are framed with self-linking number $-1$ by their normal vector within $A$ (see Figure \ref{x-change2}, 
on the right).

\begin{figure}[h]
\includegraphics[width=\linewidth]{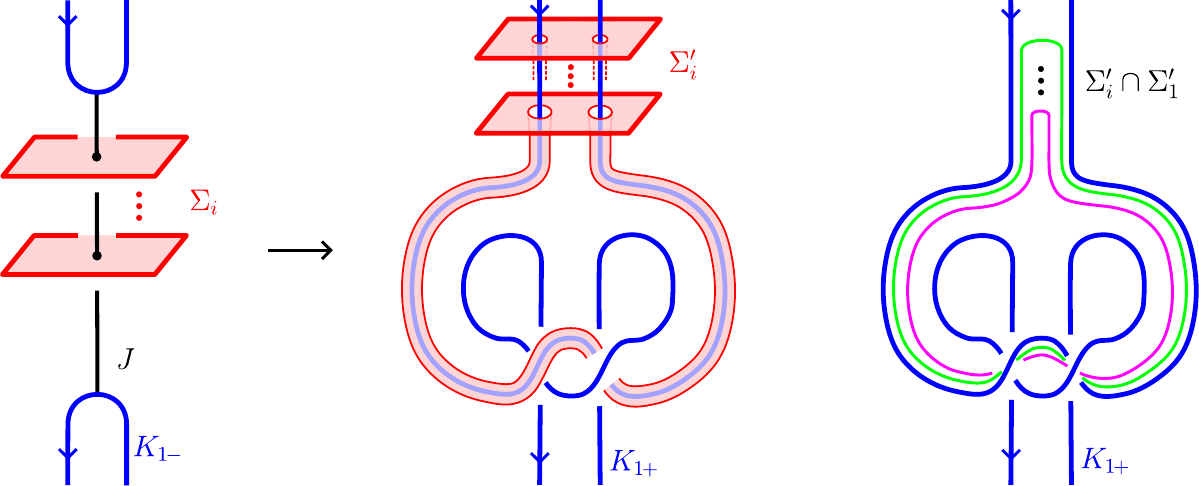}
\caption{}
\label{x-change2}
\end{figure}

Let $\alpha_1$ and $\alpha_1'$ be $1$-forms modeled on $\Sigma_1$ and $\Sigma'_1$ respectively.
Let $\beta$, $\Omega$ and $I$ be defined as above (based on the $\alpha_1$) and let $\beta'$, $\Omega'$ and $I'$ be defined 
similarly but using the $\alpha_1'$ in place of the $\alpha_1$.
Clearly, $I'=I$ as $\alpha_1\wedge\alpha_2\wedge\alpha_3$ can be nonzero only near triple points between $\Sigma_1$, $\Sigma_2$ and $\Sigma_3$
but there are no new triple points (neither transverse triple points nor non-transverse triple points at $\partial D_1$).
Since $B$ is disjoint from $(\Sigma_1\cap\Sigma_2)\cup(\Sigma_2\cap\Sigma_3)\cup(\Sigma_3\cap\Sigma_1)$ and from 
$\partial D_1\cup\partial D_2\cup\partial D_3$, we may assume that $\Omega$ has support in $S^3\but B$.
On the other hand, since $B$ contains $A\cap H_i=(\Sigma'_1\cap\Sigma'_i)\but(\Sigma_1\cap\Sigma_i)$ for $i=2,3$ 
as well as $(\Sigma'_2\cap\Sigma'_3)\but(\Sigma_2\cap\Sigma_3)=\emptyset$, we may assume that it also contains 
the support of $\Omega'-\Omega$.
Since $B$ and $S^3\but B$ are balls, we may further assume that the support of $\beta$ lies in $S^3\but B$ and
the support of $\beta'-\beta$ lies in $B$.
Then $\beta'\wedge d\beta'=\beta\wedge d\beta+(\beta'-\beta)\wedge d(\beta'-\beta)$.
Thus $M_{(K_{\1+},K_2,K_3)}-M_{(K_{\1-},K_2,K_3)}=-\int_{S^3}(\beta'-\beta)\wedge d(\beta'-\beta)$.

We have $\Omega'-\Omega=l_{13}l_{23}\zeta_1\wedge\zeta_2+l_{12}l_{23}\zeta_3\wedge\zeta_1
=l_{23}\zeta_1\wedge(l_{13}\zeta_2-l_{12}\zeta_3)$,
where $\zeta_1$ is a $1$-form modeled on $A$ and $\zeta_i$ for $i\ne 1$ is a $1$-form modeled on $H_i$.
Applying Lemma \ref{self-linking2} to the immersed surfaces $l_{23}A$ and $l_{13}H_2-l_{12}H_3$, we obtain that
$\int_{S^3}(\beta'-\beta)\wedge d(\beta'-\beta)=\lk(C,C^{++})$, where $C=l_{23}A\cap(l_{13}H_2-l_{12}H_3)$.
Now $H_2$ (resp.\ $H_3$) consists of $|l_{\1''2}|$ (resp.\ $|l_{\1''3}|$) parallel copies,
with orientation reversed if $l_{\1''2}<0$ (resp.\ if $l_{\1''3}<0$), of a model handle $h$ that 
replaced a positively oriented meridional disk of $J$.
It follows that $C$ consists of $|l_{23}l_{13}l_{\1''2}|$ parallel copies of $c:=A\cap h$, with orientation reversed if
$l_{23}l_{13}l_{\1''2}<0$ and of $|l_{23}l_{12}l_{\1''3}|$ parallel copies of $-c$, with orientation reversed if
$l_{23}l_{12}l_{\1''3}<0$.
If $c_1$ and $c_2$ are any two of all these copies, they can be either disjoint or coincident, but regardless of that,
$\lk(c_1,c_2^{++})$ equals $-1$ if $c_1$ and $c_2$ are oriented coherently and $+1$ if they have opposite orientations.
Thus if there are $p$ positively oriented copies of $c$ (i.e.\ oriented coherently with $c$) and $n$ negatively oriented ones, 
we have $-\lk(C,C^{++})=(pp+nn)-(pn+np)=(p-n)^2$.
But $p-n$ is the algebraic number of the copies, that is, $l_{23}l_{13}l_{\1''2}-l_{23}l_{12}l_{\1''3}$.
Since $l_{13}=l_{\1'3}+l_{\1''3}$ and $l_{12}=l_{\1'2}+l_{\1''2}$, we have
$p-n=l_{\1''2}l_{23}(l_{3\1'}+l_{3\1''})-(l_{\1'2}+l_{\1''2})l_{23}l_{3\1''}=l_{\1''2}l_{23}l_{3\1'}-l_{\1'2}l_{23}l_{3\1''}$.
Thus $M_{(K_{\1+},K_2,K_3)}-M_{(K_{\1-},K_2,K_3)}=-\lk(C,C^{++})=(l_{\1''2}l_{23}l_{3\1'}-l_{\1'2}l_{23}l_{3\1''})^2$.
\end{proof}

\subsection{Triple points and $\Delta$-moves} \label{delta-moves}

Let $L=(K_1,K_2,K_3)$ be a link and let $U$, $D_i$ and $\Sigma_i$ be as in Proposition \ref{meridional surfaces}.
Since every $\Sigma_i$ is oriented, it is also co-oriented (so that its co-orientation along with its 
orientation yield the positive orientation of $S^3$).
Then every transverse intersection curve $\Sigma_i\cap\Sigma_j$, $j\ne i$, is co-oriented, and hence also oriented 
(thus $\Sigma_j\cap\Sigma_i=-\Sigma_i\cap\Sigma_j$).
Also every transverse triple point in $\Sigma_1\cap\Sigma_2\cap\Sigma_3$ is co-oriented, and therefore 
has a sign (it is positive if and only if its co-orientation agrees with the positive orientation of $S^3$).

\begin{proposition} \label{triple0}
Let $\hat U_i$ be a closed solid torus neighborhood of $U_i$ that is disjoint from $(\Sigma_j\cap\Sigma_k)\but D_i$ 
for pairwise distinct $i$, $j$ and $k$.
Let us also write $\hat U=\hat U_1\cup\hat U_2\cup\hat U_3$.
Let us choose immersed tubular neighborhoods $N_i$ of $\overline{\Sigma_i\but U_i}$ in $\overline{S^3\but U_i}$ 
for $i=1,2,3$ so that for pairwise distinct $i$, $j$ and $k$ each component of $N_j\cap N_k$ either lies in $\hat U_i$ 
or is disjoint from it.
Let $\alpha_i$ be $1$-forms on $S^3$ modeled on the $\Sigma_i$, with support in $N_i\cup U_i$.
Thus the support of $\alpha_j\wedge\alpha_k$ is disjoint from $\partial\hat U_i$ for pairwise distinct $i$, $j$ and $k$.

Then $\int_{S^3}\alpha_1\wedge\alpha_2\wedge\alpha_3=\mu+\int_{\hat U}\alpha_1\wedge\alpha_2\wedge\alpha_3$,
where $\mu$ is the algebraic number of transverse triple points between $\Sigma_1$, $\Sigma_2$ and $\Sigma_3$.
\end{proposition}

\begin{proof} Clearly, $\alpha_1\wedge\alpha_2\wedge\alpha_3$ vanishes where at least one of the $\alpha_i$
vanishes, that is, outside $(U_1\cup N_1)\cap (U_2\cup N_2)\cap (U_3\cup N_3)$.
Therefore it vanishes outside $\hat U\cup\bigcup_j Q_j$, where each $Q_j$ is a connected component of 
$N_1\cap N_2\cap N_3$ containing a transverse triple point $t_j$.

Let us show that $\int_{Q_j}\alpha_1\wedge\alpha_2\wedge\alpha_3$ equals the sign of the triple point $t_j$.
Let $Q=[-1,1]^3$ and let $R_i\subset Q$ be the preimage of $(-1,1)$ under the projection $Q\to [-1,1]$
onto the $i$th factor.
Let $\phi\:Q\to Q_j$ be a homeomorphism sending each $R_i$ onto $\Int N_i$.
Thus $\phi^{-1}(\Sigma_i)$ lies in $R_i$ and represents $1\in H_2(R_i,\Fr R_i)$ for each $i$.
Then $\phi^*\alpha_i$ represents $1\in H^1_c(R_i)$ and hence 
$\phi^*\alpha_1\wedge\phi^*\alpha_2\wedge\phi^*\alpha_3$ represents $1\in H^3_c(\Int Q)$.
Thus $\pm\int_{\phi(Q)}\alpha_1\wedge\alpha_2\wedge\alpha_3=\int_Q 
\phi^*\alpha_1\wedge\phi^*\alpha_2\wedge\phi^*\alpha_3=1$, where $\phi(Q)$ is endowed with the orientation of 
$S^3$ and so the sign is positive if and only if $\phi$ is orientation-preserving, which is the case if and only if 
$t_j$ is a positive triple point.
\end{proof}

The {\it Borromean rings} $\B$ can be defined as the $3$-component link in $\R^3\subset S^3$ constituted by the following boundaries of
rectangles (smoothed if needed):
\[\B=\partial\big([-1,1]\x[-2,2]\x\{0\}\big)\cup\partial\big(\{0\}\x[-1,1]\x[-2,2]\big)\cup\partial\big([-2,2]\x\{0\}\x[-1,1]\big),\]
with the components oriented so that the triple intersection point of the three rectangles is positive (that is, if its co-orientation, 
which is given by the co-orientations of the rectangles, agrees with the orientation of $\R^3$).
Let us note that when the orientations of two components are reversed, the obtained link is equivalent to the original one
by a $180^\circ$ rotation. 
Also a cyclic renumbering of the components can be effected by a $120^\circ$ rotation.
By a diagonal $180^\circ$ rotation one can also transform $\B$ onto
\[\B'=\partial\big([-2,2]\x[-1,1]\x\{0\}\big)\cup\partial\big(\{0\}\x[-2,2]\x[-1,1]\big)\cup\partial\big([-1,1]\x\{0\}\x[-2,2]\big).\]
Moreover, it is not hard to see that $\B$ can be transformed by an ambient isotopy onto
\begin{multline*}\B''=\partial\big([-3,-1]\x\{0\}\x[-3,3]\big)\cup\partial\big([1,3]\x[-3,3]\x\{0\}\big)\\
\cup[-2,2]\x\{-2,2\}\x\{-2,2\}\cup\{-2\}\x[-2,2]\x\{-2,2\}\cup\{2\}\x\{-2,2\}\x[-2,2]\end{multline*}
and that a diagonal $180^\circ$ rotation sends $\B''$ onto itself but with two components interchanged and the orientation of
the third component reversed.
It follows that the following operations on $\B$: (i) an odd permutation of the components, (ii) reversing the orientations of 
an odd number of components and (iii) reversing the orientation of $\R^3$ all lead to the same link $-\B$, which is called 
the {\it negative Borromean rings}.
Let us note that a similar assertion holds for the Hopf link and the negative Hopf link, except that exchanging the components
of the Hopf link is realizable by an ambient isotopy.

A {\it positive $\Delta$-move} on a link $L$ (also called a positive $C_2$-move) is given by a band connected sum of 
its components with the (not necessarily respective) components of a copy of $\B$ lying in a $3$-ball disjoint from $L$ 
so that the bands are disjoint from the interiors of the rectangles in the above definition of $\B$.
A {\it negative $\Delta$-move} is the reverse of a positive $\Delta$-move, which can also be effected by a band connected
sum of the same type with $-\B$.
Let us note that positive and negative crossing changes (also known as positive and negative $C_1$-moves) can be defined 
in the same vein based on the Hopf link and the negative Hopf link.
We refer to \cite{M24-1}*{\S5 and references there} for further details on $C_n$-moves.

\begin{theorem} \label{delta-move2} Let $L=(K_1,K_2,K_3)$ be a link and let $B_1$ and $B_2$ be disjoint $3$-balls
such that each $B_n$ meets each $K_i$ in an arc, with $B_n\cap L$ being a trivial tangle.
Let $L^n$ be obtained from $L$ by making a $\Delta$-move of sign $\epsilon_n$ with support in $B_n$ such that this $\Delta$-move
involves all three components, and let $L^{12}$ be obtained from $L$ by making both of the $\Delta$-moves at the same time.
Then $M_{L^{12}}-M_{L^1}-M_{L^2}+M_L=2\epsilon_1\epsilon_2\lambda(L)$, where $\lambda(L)$ is the product of the pairwise 
linking numbers of $L$.
\end{theorem}

\begin{proof} We have $L^n=L\#_{b^n}\B^n$, where $\B^n$ is a copy of the Borromean rings and $b^n$ is a collection of bands, all lying in $B_n$. 
Also $L^{12}=L\#_{b^1}\B^1\#_{b^2}\B^2$ in this notation.
Each band $b^n_i$ in the band collection $b^n$ connects $K_i$ to the $i$th component $\B^n_i$ of $\B^n$,
resulting in the $i$th component $K_i^n$ of $L^n$.
The Borromean rings $\B^n$ come endowed with disks $D^n_i\subset B_n$ such that $\partial D^n_i=\B^n_i$
and $D^n_i\cap\B^n_{i+1}=\emptyset$, but $D^n_i$ meets $D^n_{i-1}$ along an arc (addition modulo $3$).
This arc can be transformed into a knot by attaching a small tube to $D^n_i$ going along an arc of $\B^n_{i-1}$.
Thus we obtain Seifert surfaces $S^n_i\subset B_n$ for $\B^n_i$ such that $S^n_i\cap \B^n_j=\emptyset$ for $i\ne j$.
Each $S^n_i$ meets $S^n_j$ transversely along a knot $Q^n_k$, where $i$, $j$ and $k$ 
are pairwise distinct.
Thus $S^n_1\cap S^n_2\cap S^n_3=D^n_1\cap D^n_2\cap D^n_3$ is a triple point of sign $\epsilon_n$.

Let $U$, $D_i$ and $\Sigma_i$ be as in Proposition \ref{meridional surfaces}.
We may assume that each $\Sigma_i$ is disjoint from $B_1$ and $B_2$ and meets each band $b^n_j$ (possibly $i=j$) transversely 
in a union of arcs.
When viewed as a component of the intersection between $\Sigma_i$ and $\hat S^n_j:=S^n_j\cup b^n_j$, every such arc, starting 
from the ones that are the closest to $B_1$ and $B_2$, can be transformed into a knot $Q^{nm}_{ij}$ by attaching a small tube to 
$\Sigma_i$ going along the boundary of $b^n_j$ and then along $\B^n_j$ (compare Figure \ref{x-change2} which illustrates a different, 
but somewhat similar construction).
Let $\Sigma^n_i$ be obtained from $\Sigma_i$ by attaching all these tubes going into $B_n$ (which can be made nested, 
and hence pairwise disjoint) and also the surface $\hat S^n_i$.
Thus $\Sigma^n_i$ is an immersed surface bounded by the $i$th component $K^n_i$ of $L^n$.
Also let $\Sigma^{12}_i$ be obtained from $\Sigma_i$ by attaching the said tubes going into both $B_1$ and $B_2$ and also 
both surfaces $\hat S^1_i$ and $\hat S^2_i$.
Thus $\Sigma^{12}_i$ is bounded by the $i$th component $K^{12}_i$ of $L^{12}$.

Let $\alpha_i$ be $1$-forms modeled on the $\Sigma_i$ as in Proposition \ref{triple0} and let $\Omega$ be the
$2$-form as in the definition of $M_L$ in \S\ref{beginning}.
Let $\alpha_i^1$, $\alpha_i^2$ and $\alpha_i^{12}$ be defined similarly to $\alpha_i$ but with $\Sigma_i$
replaced by $\Sigma_i^1$, $\Sigma_i^2$ and $\Sigma_i^{12}$ respectively.
Let $\Omega^1$, $\Omega^2$ and $\Omega^{12}$ be defined similarly to $\Omega$ but with $\alpha_i$ replaced by 
$\alpha_i^1$, $\alpha_i^2$ and $\alpha_i^{12}$ respectively.
Then $\Omega^n=\Omega+\Lambda^n$ for $n=1,2$ and $\Omega^{12}=\Omega+\Lambda^1+\Lambda^2$, where $\Lambda^n$ 
is a closed $2$-form supported near the knots $Q^{nm}_{ij}$ and $Q^n_k$.
The $Q^n_k$ entirely lie in the $3$-ball $B_n$, and the $Q^{nm}_{ij}$ almost entirely lie in it.
It follows that either of $Q^1_k$, $Q^{1m}_{ij}$ has zero linking number with either of
$Q^2_k$, $Q^{2m}_{ij}$, and all of them have zero linking numbers with arbitrary $1$-cycles in $\Sigma_1\cap\Sigma_2\cup\Sigma_2\cap\Sigma_3\cup\Sigma_3\cap\Sigma_1$.
Therefore if $\beta$ and $\gamma^n$ are $1$-forms with $d\beta=\Omega$ and $d\gamma^n=\Lambda^n$,
then $(\beta+\gamma^n)\wedge(\Omega+\Lambda^n)=\beta\wedge\Omega+\gamma^n\wedge\Lambda^n$
and $(\beta+\gamma^1+\gamma^2)\wedge(\Omega+\Lambda^1+\Lambda^2)=
\beta\wedge\Omega+\gamma^1\wedge\Lambda^1+\gamma^2\wedge\Lambda^2$.
Hence $\int_{S^3}(\beta+\gamma^1+\gamma^2)\wedge(\Omega+\Lambda^1+\Lambda^2)-
\int_{S^3}(\beta+\gamma^1)\wedge(\Omega+\Lambda^1)-\int_{S^3}(\beta+\gamma^2)\wedge(\Omega+\Lambda^2)+
\int_{S^3}\beta\wedge\Omega=0$.

Finally let $I_*=\int_{S^3}\alpha_1^*\wedge\alpha_2^*\wedge\alpha_3^*$.
Since $B_n$ contains only one new triple point between $\Sigma^n_i$ (or between $\Sigma^{12}_i$),
which is a transverse triple point of sign $\epsilon_n$, it follows from Proposition \ref{triple0}
that $I_n=I+\epsilon_n$ and $I_{12}=I+\epsilon_1+\epsilon_2$.
Therefore $I_{12}^2-I_1^2-I_2^2+I^2=(I+\epsilon_1+\epsilon_2)^2-(I+\epsilon_1)^2-(I+\epsilon_2)^2+I^2
=2\epsilon_1\epsilon_2$.
\end{proof}

\subsection{Preparation for the axiomatic characterization}

Let $L_n$ be $3$-component links obtained from the Hopf link $H=(K_1,K_2)$ by adding a pushoff $K_3$ of $-K_2$
with $\lk(K_3,K_2)=n$.

\begin{theorem} \label{axioms2} Let $N_L$ be a $4$-cableable invariant of $3$-component links satisfying
\begin{enumerate}
\item if $l_{12}=0$, then $N_L=-l_{23}^2l_{31}^2\beta_{12}$ in the notation of Theorem \ref{sato-levine};
\item $N_{(K_{\1+},K_2,K_3)}-N_{(K_{\1-},K_2,K_3)}=(l_{\1'2}l_{23}l_{3\1''}-l_{\1''2}l_{23}l_{3\1'})^2$
in the notation of Theorem \ref{x-change};
\item $N_{L^{12}}-N_{L^1}-N_{L^2}+N_L=2\epsilon_1\epsilon_2\lambda(L)$ in the notation of Theorem \ref{delta-move2};
\item $N_L$ does not depend on the ordering of the components.
\end{enumerate}
If $N_{L_n}=M_{L_n}$, then $N_L=M_L$ for every link $L$.
\end{theorem}

\begin{proof}
By (1) and (4) it suffices to show that $N_L=M_L$ when all the pairwise linking numbers of $L$ are nonzero.
Let $L_{n0}$ be an $(n,1,-1)$-cable of $L_{-n}$.
Then $N$ and $M$ agree on $L_{n0}$ by the $4$-cableability.
Let us note that all the pairwise linking numbers of $L_{n0}$ are $n$.

Let $L_{nm}$ be obtained from $L_{n0}$ by applying $|m|$ $\Delta$-moves of sign $\sgn m$
in nearby balls, with parallel bands, each $\Delta$-move involving all three components.
Let us note that $\bar\mu_{123}(L_{nm})=\bar\mu_{123}(L_{n0})+m$ by \cite{Kr},
and in particular $\bar\mu_{123}(L_{nn})=\bar\mu_{123}(L_{n0})\in\Z/n$.
Hence $L_{nn}$ is link homotopic to $L_{n0}$ by Milnor's classification of $3$-component links
up to link homotopy \cite{Mi1}*{\S6}.
Therefore $N$ and $M$ agree on $L_{nn}$ by (2).

Now by (3) $N_{L_{n,\,m+1}}-2N_{L_{nm}}+N_{L_{n,\,m-1}}=2n^3$ and
$M_{L_{n,\,m+1}}-2M_{L_{nm}}+M_{L_{n,\,m-1}}=2n^3$.
Let us temporarily fix an $n$ and let $d_m=N_{L_{nm}}-M_{L_{nm}}$.
Then $d_{m+1}-2d_m+d_{m-1}=0$ and $d_0=d_n=0$.
The resulting equations on $d_1,\dots,d_{n-1}$ can be rewritten as $A_{n-1}x=0$, where 
$x=(d_1,\dots,d_{n-1})^T$ and $A_n$ is the $n\x n$ matrix
\[A_n=\begin{pmatrix}
-2 & 1 &   &   &   &\makebox(0,0){ \text{\Huge0}\ \ \ }  \\
1 & -2 & 1 &   &   &  \\
  & 1 & -2 & 1\\
  &   & \mathclap{\raisebox{4pt}{\rotatebox{-7}{$\ddots$}}} & \phantom{-}\mathclap{\raisebox{4pt}{\rotatebox{-7}{$\ddots$}}}\phantom{2} & \mathclap{\raisebox{4pt}{\rotatebox{-7}{$\ddots$}}} \\
\makebox(0,0){\ \text{\Huge0}}   &   &   & 1  & -2 & 1\\
 &   &   &    & 1 & -2
\end{pmatrix}\]
Writing $a_n=\det A_n$, we have $a_n=-2a_{n-1}-a_{n-2}$ with $a_1=-2$ and $a_2=3$.
To solve the recurrence, we note that the characteristic equation $x^2+2x+1=0$ has repeated root $x=-1$,
so the solution must be of the form $a_n=(kn+b)(-1)^n$.
From the initial conditions we find that $a_n=(n+1)(-1)^n$.
Thus $\det A_n\ne 0$ for all $n$.
So the only solution of the equation $A_{n-1}x=0$ is $x=0$.

Thus $N$ and $M$ agree on the links $L_{nm}$ for $m=0,\dots,n-1$.
But every $3$-component link with pairwise linking numbers $(n,n,n)$ is link homotopic to one of these links
by Milnor's classification \cite{Mi1}*{\S6}.
So by (2) $N$ and $M$ agree on all $3$-component links whose pairwise linking numbers are equal.

Finally let $L=(K_1,K_2,K_3)$ be any link with nonzero pairwise linking numbers $l_{ij}$.
Let $L'$ be its $(l_{23},l_{31},l_{12})$-cable.
Then all the pairwise linking numbers of $L'$ are $l_{12}l_{23}l_{31}$.
Thus $N$ and $M$ agree on $L'$.
But then by the $4$-cableability they also agree on $L$.
\end{proof}

\section{Geometric interpretation of the invariant}

\subsection{Two lemmas on forms}

\begin{lemma} \label{integration}
Let $M$ be a connected smooth manifold and let $\alpha$ be a closed $1$-form on $M\x I$ representing $1\in H^1(M\x I,\,M\x\partial I)$.
Let $f$ be a smooth function on $M\x I$ such that $df=\alpha$ and $f(M\x\{0\})=0$.
Then 

(a) $f\alpha$ represents $\frac12\in H^1(M\x I,\,M\x\partial I)$;

(b) $f^2\alpha$ represents $\frac13\in H^1(M\x I,\,M\x\partial I)$.
\end{lemma}

\begin{proof}[Proof. (a)] First we note that $f\alpha=fdf$ is closed since $d(fdf)=df\wedge df=0$.

To prove the remaining assertion let us first consider the case $M=pt$.
Since $1=\int_0^1 df=f\big|_0^1=f(1)$, we have $\int_0^1 fdf=\frac12f^2\big|_0^1=\frac12\big(f(1)\big)^2=\frac12$.

In the general case let us pick some point $x\in M$ and let $e\:I\to M\x I$ be given by $e(t)=(x,t)$.
The induced map $e^*\:H^1(M\x I,\,M\x\partial I)\to H^1(I,\partial I)$ is an isomorphism, and $\beta:=e^*\alpha$ 
represents $1\in H^1(I,\partial I)$.
The function $g:=fe$ satisfies $g(0)=0$, and in the language of differential forms we have $g=e^*f$ (as $0$-forms).
Since exterior differential commutes with pullback, we have $\beta=dg$.
Then by the case $M=pt$, $g\beta$ represents $\frac12\in H^1(I,\partial I)$.
Since exterior product commutes with pullback, we have $g\beta=e^*(f\alpha)$.
Thus $f\alpha$ represents $\frac12\in H^1(M\x I,\,M\x\partial I)$.
\end{proof}

\begin{proof}[(b)] This is similar to the proof of (a), using that 
$\int_0^1 f^2df=\frac13f^3\big|_0^1=\frac13\big(f(1)\big)^3=\frac13$ in the case $M=pt$.
\end{proof}

\begin{lemma} \label{integration1}
Let $M$ be a connected smooth manifold and let $\Delta$ be the $2$-simplex with vertices $V_i$ and edges $E_i$ (each $E_i$
being opposite to $V_i$). Let $E_3$ be oriented from $V_2$ to $V_1$.
Let $\alpha_i$, $i=1,2$, be closed $1$-forms on $M\x\Delta$ representing
$1\in H^1\big(M\x\Delta,\,M\x(E_i\cup V_i)\big)$ respectively and such that 
$\alpha_1|_{M\x E_3}=\alpha_2|_{M\x E_3}$.
Then 

(a) $\alpha_1\wedge\alpha_2$ represents $\frac12\in H^2(M\x\Delta,\,M\x\partial\Delta)$;

(b) if $\beta$ is a $1$-form with $d\beta=\alpha_1\wedge\alpha_2$ and with support in 
$M\x(\Int\Delta\cup\Int E_3)$, then $\beta\wedge(\alpha_2-\alpha_1)$ represents 
$\frac16\in H^2(M\x\Delta,\,M\x\partial\Delta)$.
\end{lemma}

\begin{proof}[Proof. (a)] Let us note that the homomorphism 
$H^1\big(M\x\Delta,\,M\x(E_i\cup V_i)\big)\to H^1(M\x\Delta)$ is zero as it factors through 
the zero group $H^1(M\x\Delta,\,M\x E_i)$.
Let $f_1$ and $f_2$ be smooth functions on $M\x\Delta$ such that $df_i=\alpha_i$.
Since $df_1$ and $df_2$ agree on $M\x E_3$, where $E_3$ is oriented from $V_2$ to $V_1$, 
each $f_i$ must increase from $M\x V_2$ to $M\x V_1$.
Then let $f_1$ equal $0$ on $M\x E_1$ and hence $1$ on $M\x V_1$; and let 
$f_2$ equal $0$ on $M\x E_2$ and hence $-1$ on $M\x V_2$.
Since $\alpha_i$ vanishes on $M\x E_i$, we get that $f_1\alpha_2$ and $f_2\alpha_1$ 
both vanish on $M\x (E_1\cup E_2)$. 

We have $\alpha_1\wedge\alpha_2=df_1\wedge df_2=d(f_1df_2)$.
Then $\int_{pt\x\Delta}\alpha_1\wedge\alpha_2=\int_{pt\x\partial\Delta}f_1df_2
=\int_{pt\x(E_1\cup E_2)}f_1df_2+
\int_{pt\x E_3}f_1df_2=\int_{pt\x E_3}f_1df_1$ using that
$f_1df_2$ vanishes on $M\x(E_1\cup E_2)$ and $df_2|_{M\x E_3}=df_1|_{M\x E_3}$.
But it follows from Lemma \ref{integration}(a) that the latter integral equals $\frac12$.

(Alternatively, we may start from $\alpha_2\wedge\alpha_1=df_2\wedge df_1=d(f_2df_1)$
and similarly get $\int_{pt\x\Delta}\alpha_2\wedge\alpha_1=\int_{pt\x E_3}f_2df_2$.
Now it follows from Lemma \ref{integration}(a) that $\int_{pt\x E_3}(f_2+1)df_2=\frac12$.
Since $\int_{pt\x E_3}df_2=1$, we obtain $\int_{pt\x\Delta}\alpha_2\wedge\alpha_1=\frac12-1=-\frac12$.)
\end{proof} 

\begin{proof}[(b)] Let $\beta=f_1df_2$ in the notation of the proof of (a).
Then $\beta\wedge\alpha_2=f_1df_2\wedge df_2=0$.
On the other hand, $\beta\wedge(-\alpha_1)=-f_1df_2\wedge df_1=f_1df_1\wedge df_2$.
Let us note that $d(f_1^2df_2)=2f_1df_1\wedge df_2$.
Hence $f_1df_1\wedge df_2=\frac12d(f_1^2df_2)$.
Now similarly to the proof of (a),
$\int_{pt\x\Delta} d(f_1^2df_2)=\int_{pt\x\partial\Delta}f_1^2df_2=\int_{pt\x E_3}f_1^2df_1=\frac13$
using Lemma \ref{integration}(b).

(Alternatively, starting from $\beta=-f_2df_1$ we similarly get $\beta\wedge(-\alpha_1)=0$
and $\beta\wedge\alpha_2=-f_2df_1\wedge df_2=\frac12d(f_2^2df_1)$, where
$\int_{pt\x\Delta} d(f_2^2df_1)=\int_{pt\x\partial\Delta}f_2^2df_1=\int_{pt\x E_3}f_2^2df_2=
\int_{pt\x E_3}\big((f_2+1)^2-2(f_2+1)+1\big)df_2=\frac13-1+1=\frac13$.)

If $\beta'$ is another $1$-form with $d\beta'=\alpha_1\wedge\alpha_2$ and
with support in $X:=M\x(\Int\Delta\cup\Int E_3)$, then $\beta'-\beta$ is a closed $1$-form with support in $X$.
Since $H^*_c(X)=0$, $\beta'-\beta=df$ for some function $f$ with support in $X$.
Then $f(\alpha_2-\alpha_1)$ has support in $M\x\Int\Delta$ since $\alpha_1=\alpha_2$ on $M\x E_3$.
Also $d(f\alpha_2-f\alpha_1)=df\wedge(\alpha_2-\alpha_1)$, so $\beta\wedge(\alpha_2-\alpha_1)$ 
and $\beta'\wedge(\alpha_2-\alpha_1)$ represent the same element of 
$H^2(M\x\Delta,\,M\x\partial\Delta)$.
\end{proof}

\begin{remark} \label{integration2} 
Let us outline two alternative approaches to proving Lemma \ref{integration1}(a).

(a) Let $\Lambda_i=\Delta\but(E_i\cup V_i)$.
We may assume that each $\alpha_i$ is modeled on a codimension one submanifold
$\Sigma_i\subset M\x\Lambda_i$ representing $1\in H_{m+1}(M\x\Lambda_i,\,M\x\partial\Lambda_i)$, 
where $m$ is the dimension of $M$.
The condition $\alpha_1|_{M\x E_3}=\alpha_2|_{M\x E_3}$ corresponds to assuming that 
$\Sigma_1$ and $\Sigma_2$ both meet $M\x E_3$ in the same submanifold $N$, and moreover are tangent to 
each other at all points of $N$.
Now we may push $\Sigma_1$ and $\Sigma_2$ past each other, keeping their boundaries fixed, so that 
the resulting submanifolds $\Sigma_1'$ and $\Sigma_2'$ are still tangent along $N$ but exchange 
within a neighborhood $U$ of $N$ (that is, $\Sigma'_i\cap U=\Sigma_{3-i}\cap U$) and also intersect 
transversely along a pushoff $N^+$ of $N$ (where $N^+$ is disjoint from $U$).
If $\alpha'_i$ are $1$-forms modeled on the $\Sigma'_i$, we have 
$\int_U\alpha'_1\wedge\alpha'_2=\int_U\alpha_2\wedge\alpha_1=-\int_{M\x\Delta}\alpha_1\wedge\alpha_2$
and $\int_{M\x\Delta\but U}\alpha'_1\wedge\alpha'_2=1$.
So if $\int_{M\x\Delta}\alpha_1\wedge\alpha_2=x$, then $x=1-x$, which implies $x=\frac12$.

(b) The general case reduces similarly to the proof of Lemma \ref{integration}(a) 
to the case $M=pt$, and the latter case can in turn be reduced to the case where
the central symmetry $\sigma\:E_3\to E_3$ sends $\alpha_1|_{E_3}=\alpha_2|_{E_3}$
to itself with sign reversed.
In this case the following argument applies.
Let $\Delta_1,\Delta_2\subset I^2$ be the triangles above and below the diagonal,
and let $h_i\:\Delta\to\Delta_i$ be the unique linear orientation preserving 
homeomorphism sending $E_3$ onto the diagonal.
This yields $1$-forms $\beta_i$ on $I^2$ such that $\alpha_i=h_j^*\beta_i$ for all $i$, $j$.
Then $\beta_1$ represents $1\in H^1(I^2,\,I\x\partial I)$ and $\beta_2$ represents 
$1\in H^1(I^2,\,\partial I\x I)$.
Hence $\int_{I^2}\beta_1\wedge\beta_2=1$, but this integral is the sum of the integrals 
over $\Delta_1$ and $\Delta_2$, each of them being equal to $\int_\Delta\alpha_1\wedge\alpha_2$.
\end{remark}

\subsection{Non-transverse triple points} \label{triple points}

Let $L=(K_1,K_2,K_3)$ be a link and let $U$, $D_i$ and $\Sigma_i$ be as in Proposition \ref{meridional surfaces}.
There may be non-transverse intersections between sheets of $\Sigma_i$ and $\Sigma_j$ along $D_k$
and non-transverse triple points between sheets of $\Sigma_1$, $\Sigma_2$ and $\Sigma_3$ at 
$\Sigma_i\cap\partial D_i$.
More precisely, if $B_i$ is a small closed $3$-ball neighborhood of $D_i$, then its preimage in $\Sigma_i$
is always one disk and its preimage in each $\Sigma_j$, $j\ne i$, consists of $|l_{ij}|$ disks $D_{jn}$.
Let $(i,j,k)$ be a cyclic shift of $(1,2,3)$.
Then each sheet $D_{jn}$ of $\Sigma_j$ meets each sheet $D_{km}$ of $\Sigma_k$ along $D_i$
(the two being tangent along $\partial D_i$), and both sheets meet $\Sigma_i$ in precisely one point,
namely, $x_i:=\Sigma_i\cap\partial D_i$.
To define the sign $\epsilon$ of this non-transverse triple point between the three sheets, let us push 
$D_{jn}$ and $D_{km}$ past each other, keeping their boundaries fixed, so that the resulting disks 
$D_{jn}'$ and $D_{km}'$ are transverse to each other and to $\Sigma_i$. 
Then $D_{jn}'\cap D_{km}'$ is a closed curve which is parallel to $\partial D_i$ and so meets $\Sigma_i$ 
in one point. 
Then $\epsilon$ is defined to be the sign of this transverse triple point between $D_{jn}'$, $D_{km}'$ 
and $\Sigma_i$.

\begin{remark} Let us note that a non-transverse triple point at $x_i$ can be traded to a non-transverse 
triple point of the opposite sign at $x_i$ along with a transverse triple point of the same sign near $x_i$.
Namely, let us push the annuli $A_{jn}:=\overline{D_{jn}\but D_i}$ and $A_{km}:=\overline{D_{km}\but D_i}$ 
past each other, keeping their boundaries fixed, like in Remark \ref{integration2}(a).
Thus the resulting annuli $A_{jn}'$ and $A_{km}'$ are still tangent along $\partial D_i$ but also intersect 
transversely along an additional closed curve parallel to $\partial D_i$.
This creates one transverse triple point between $A'_{jn}$, $A'_{km}$ and $\Sigma_i$ while also exchanging 
$D_{jn}$ with $D_{km}$ near $x_i$, which in turn results in the sign of the non-transverse triple point
being reversed. 
\end{remark}

\begin{remark} \label{non-transverse} (a) The sign of the non-transverse triple 
point between $D_{jn}$, $D_{km}$ and $\Sigma_i$, where $(i,j,k)$ is a cyclic shift of $(1,2,3)$,
is given by $-\delta\sgn(l_{ij}l_{ik})$, where $\delta=1$ if for a point $b_i\in K_i\but D_i$,
the cyclic order of $b_i$, $D_{jn}$ and $D_{km}$ along $K_i$ agrees with the orientation of $K_i$,
and otherwise $\delta=-1$.
Indeed, if $l_{ij}>0$ and $l_{ik}>0$, then the positive normal directions of $D_{jn}$ and $D_{km}$ agree 
with the orientation of $K_i$.
If moreover $D_{km}$ lies in the positive direction from $D_{jn}$ (in the sense of the orientation of $K_i$), 
then the positive normal vectors of $D_{jn}'$ and $D_{km}'$ (written in this order) can be seen to yield 
a negative tangent frame of $\Sigma_i$, as long as we follow the ``outward normal first'' convention 
(see Remark \ref{stokes}).
Hence the positive normal vectors of $D_{jn}'$, $D_{km}'$ and $\Sigma_i$ (in this order) yield 
a negative tangent frame of $S^3$.

(b) It follows from (a) that if at each $x_i$, when we start from $b_i$ and go along $K_i$
in the direction of the orientation of $K_i$ we first see all the sheets of $\Sigma_j$ and only
then see the first sheet of $\Sigma_k$, where $(i,j,k)$ is a cyclic shift of $(1,2,3)$, then
all the non-transverse triple points between $\Sigma_1$, $\Sigma_2$ and $\Sigma_3$
(which occur at $x_1$, $x_2$ and $x_3$) are of the sign $-\sgn(l_{ij}l_{ik})$.
In particular, the algebraic number $\nu$ of all these non-transverse triple points is given 
in this case by $-(l_{12}l_{13}+l_{23}l_{21}+l_{31}l_{32})$.

(c) In the general case we similarly have the relation 
\[\nu=l_{12}l_{13}(1-2\nu_1)+l_{23}l_{21}(1-2\nu_2)+l_{31}l_{32}(1-2\nu_3),\]
where $\nu_i$ is the probability
that for a random ordered pair of sheets $\Sigma_{jn}$ of $\Sigma_j$ and $\Sigma_{km}$ of $\Sigma_k$ at $D_i$, 
where $(i,j,k)$ is a cyclic shift of $(1,2,3)$, the cyclic order of the triple $(b_i,\Sigma_{jn},\Sigma_{km})$ 
along $K_i$ agrees with the orientation of $K_i$.
\end{remark}

\begin{proposition} \label{triple} Let $L=(K_1,K_2,K_3)$ be a link and let $U$, $D_i$ and $\Sigma_i$ be as in 
Proposition \ref{meridional surfaces}.
Let $\hat U_i$ and $\alpha_i$ be as in Proposition \ref{triple0}.

Then $\int_{S^3}\alpha_1\wedge\alpha_2\wedge\alpha_3=\mu+\frac12\nu$, where $\mu$ is the algebraic number 
of transverse triple points between $\Sigma_1$, $\Sigma_2$ and $\Sigma_3$ (which lie away from the $D_i$) 
and $\nu$ is the algebraic number of non-transverse triple points between $\Sigma_1$, $\Sigma_2$ and 
$\Sigma_3$ (which lie at $\Sigma_i\cap\partial D_i$).
\end{proposition}

\begin{proof} By Proposition \ref{triple0} it suffices to show that $\int_{\hat U_i}\alpha_1\wedge\alpha_2\wedge\alpha_3=\frac12\nu_i$, 
where $\nu_i$ is the algebraic number of non-transverse triple points at $x_i$.
It suffices to consider the case $i=3$.
If $\hat U_3$ is sufficiently small, then for each $j=1,2$ the preimage of $\hat U_3$ in $\Sigma_j$ consists 
of $|l_{3j}|$ connected components $\Sigma_{jn}$, and consequently $\alpha_j|_{\hat U_3}=\sum_n\alpha_{jn}$, 
where each $\alpha_{jn}$ has support in a neighborhood of $\Sigma_{jn}$.
Then $\int_{\hat U_3}\alpha_1\wedge\alpha_2\wedge\alpha_3=\sum_{n,m}\int_{\hat U_3}\alpha_{1n}\wedge\alpha_{2m}\wedge\alpha_3$.
Here each of the $|l_{31}l_{32}|$ summands corresponds to a pair of sheets $\Sigma_{1n}$ and $\Sigma_{2m}$ meeting
at $x_3$, and it suffices to consider just one such summand, as all of them are of the same type.
In order to do this we may confine our attention to the case where $|l_{31}|=|l_{32}|=1$, so that $\Sigma_j$ 
for each $j=1,2$ meets $\hat U_3$ in just one sheet $\Sigma_{j1}$.
In this case the above sum has just one summand which equals $\int_{\hat U_3}\alpha_1\wedge\alpha_2\wedge\alpha_3$.
If the orientations of $\Sigma_1$ and $\Sigma_2$ disagree at $D_3$, we may reverse the orientation of $\Sigma_2$
(along with that of $K_2$) which will change the sign of the triple point at $x_3$ and the sign of the 
integral (due to $\alpha_2$ becoming $-\alpha_2$).
So we may assume that the orientations of $\Sigma_1$ and $\Sigma_2$ agree at $D_3$, and then we have
$\alpha_1=\alpha_2$ on $U_3$.

Now in the notation of Lemma \ref{integration1}(a) one can find an embedding $\psi$ of $S^1\x\Delta$ onto
a small closed neighborhood of $\partial D_3$ such that $\psi(S^1\x E_3)\subset U_3$ and $\psi^{-1}(\Sigma_i)$ lies in 
$\Lambda_i:=\Delta\but(E_i\cup V_i)$ and represents $1\in H_2(S^1\x\Lambda_i,\,S^1\x\partial\Lambda_i)$ for $i=1,2$.
Then $\psi^*\alpha_i$ represents $1\in H^1_c(S^1\x\Lambda_i)$ for $i=1,2$ and $\psi^*\alpha_1=\psi^*\alpha_2$
on $S^1\x E_3$, hence by Lemma \ref{integration1}(a)
$\psi^*\alpha_1\wedge\psi^*\alpha_2$ represents $\frac12\in H^2_c(S^1\x\Int\Delta)$.
Thus $\int_{\psi(pt\x\Delta)}\alpha_1\wedge\alpha_2=\int_{pt\x\Delta}\psi^*\alpha_1\wedge\psi^*\alpha_2=\frac12$.
Finally, since $\Sigma_3$ meets $\partial D_3$ transversely, 
$\int_{\hat U_3}\alpha_1\wedge\alpha_2\wedge\alpha_3=\int_{\psi(S^1\x\Delta)}\alpha_1\wedge\alpha_2\wedge\alpha_3=\pm\frac12$,
where the sign is positive if and only if the orientations of $\psi(pt\x\Delta)$ and $\Sigma_3$ agree,
which is the case precisely when the non-transverse triple point at $x_3$ is positive.
\end{proof}

\subsection{Local/global decomposition}\label{local-global-section}

Let us describe a decomposition of $\Omega$ into a sum of two closed $2$-forms.
Let $L=(K_1,K_2,K_3)$ be a link and let $U$, $D_i$ and $\Sigma_i$ be as in Proposition \ref{meridional surfaces}.
Let $\hat U_i$ and $\alpha_i$ be as in Proposition \ref{triple0}.
Thus the support of $\alpha_j\wedge\alpha_k$ is disjoint from $\partial\hat U_i$ for pairwise distinct $i$, $j$ and $k$.

Suppose more generally that we are given a smooth manifold $M$, a codimension zero submanifold $N\subset M$ and
a $k$-form $\omega$ whose support is disjoint from $\Fr N$ (the topological frontier of $N$ in $M$, which coincides
with $\partial N$ only if $N$ is closed in $M$).
Then let $\omega\resext_N$ denote the $k$-form $\omega|_N$ regarded as a $k$-form on $M$.%
\footnote{For our present purposes it would be clear enough if $\omega\resext_N$ were denoted ``$\omega|_N$'' by an abuse 
of notation, but at some point we will systematically write things like $\omega\resext_N|_{N'}$ where the clarity is really necessary.}
More formally, it is the unique $k$-form $\omega'$ on $M$ such that $\omega'|_N=\omega|_N$ and $\omega'|_{M\but N}=0$.
If $V$ is a neighborhood of $\Fr N$ that is disjoint from the support of $\omega$, one also has $\omega\resext_N=f\omega$, 
where $f$ is a smooth function that equals $1$ on $N\but V$ and $0$ on $M\but (N\cup V)$.

In this notation we have $\Omega=\Lambda+\Gamma$, where
\[\Lambda:=l_{13}l_{23}\,\alpha_1\wedge\alpha_2\resext_{\hat U_3}+l_{21}l_{31}\,\alpha_2\wedge\alpha_3\resext_{\hat U_1}+l_{32}l_{12}\,\alpha_3\wedge\alpha_1\resext_{\hat U_2}\]
and
\[\Gamma:=l_{13}l_{23}\,\alpha_1\wedge\alpha_2\resext_{S^3\but\hat U_3}+l_{21}l_{31}\,\alpha_2\wedge\alpha_3\resext_{S^3\but\hat U_1}+l_{32}l_{12}\,\alpha_3\wedge\alpha_1\resext_{S^3\but\hat U_2}\]
(``local'' and ``global'') are closed $2$-forms.
Writing $\bar\alpha_i=l_{jk}\alpha_i$, where $(i,j,k)$ is a cyclic shift of $(1,2,3)$, we also have
$\Lambda=\Lambda_1+\Lambda_2+\Lambda_3$ and $\Gamma=\Gamma_1+\Gamma_2+\Gamma_3$, where
$\Lambda_i=\bar\alpha_j\wedge\bar\alpha_k\resext_{\hat U_i}$ and $\Gamma_i=\bar\alpha_j\wedge\bar\alpha_k\resext_{S^3\but\hat U_i}$.
Let us note that each $\Lambda_i$ is closed.

\begin{remark} \label{local-global}
Let $\beta$ and $\gamma$ be $1$-forms with $d\beta=\Lambda$ and $d\gamma=\Gamma$.
Then \[\int_{S^3}(\beta+\gamma)\wedge d(\beta+\gamma)=\int_{S^3}\beta\wedge\Lambda+2\int_{S^3}\beta\wedge\Gamma+\int_{S^3}\gamma\wedge\Gamma\]
since $\int_{S^3}\gamma\wedge d\beta=\int_{S^3}\beta\wedge d\gamma$ due to
$\int_{S^3}(\beta\wedge d\gamma-\gamma\wedge d\beta)=\int_{S^3} d(\beta\wedge\gamma)=0$.
\end{remark}

\begin{proposition} \label{lkLambdaGamma} Let $\beta$ be a $1$-form such that $d\beta=\Lambda$.
Let $\kappa_i$ be the probability for a random ordered triple comprising a sheet of $\Sigma_j$ and two sheets 
of $\Sigma_k$ at $D_i$, where $i$, $j$ and $k$ are pairwise distinct, to be of the sandwiched type 
(in the sense that the sheet of $\Sigma_j$ lies between the two sheets of $\Sigma_k$).
Then $\int_{S^3}\beta\wedge\Lambda=0$ and $\int_{S^3}\beta\wedge\Gamma=\frac16\lambda\kappa$, where $\kappa=(l_{31}l_{21})^2(1-3\kappa_1)+(l_{32}l_{12})^2(1-3\kappa_2)+(l_{13}l_{23})^2(1-3\kappa_3)$.
\end{proposition}

The idea of proof is to generalize the proof of Lemma \ref{integration1}(b).

\begin{proof} By Lemma \ref{beta-independence} $\int_{S^3}\beta\wedge\Gamma$ and 
$\int_{S^3}\beta\wedge\Lambda$ do not depend on the choice of $\beta$,
so we are free to select $\beta$ at our will.
In fact, it suffices to describe $1$-forms $\beta_i$ with $d\beta_i=\Lambda_i$ and compute the integrals
$\int_{S^3}\beta_i\wedge\Gamma$ and $\int_{S^3}\beta_i\wedge\Lambda$, for their respective sums over $i$ 
will then be the desired integrals.
Moreover, since $\Lambda_i$ is closed, by Lemma \ref{beta-independence} $\int_{S^3}\beta_i\wedge\Gamma$ 
and $\int_{S^3}\beta_i\wedge\Lambda$ already do not depend on the choice of $\beta_i$.
By symmetry it suffices to consider the case $i=3$.
If $l_{3j}=0$ for some $j$, then $\bar\alpha_k=0$, where $3$, $j$ and $k$ are pairwise distinct, and hence $\Lambda_3=0$.
Then we may choose $\beta_3=0$, and then also $\beta_3\wedge\Gamma=\beta_3\wedge\Lambda=0$.
So we may assume that $l_{13}\ne 0$ and $l_{23}\ne 0$.

The intersections $l_{23}\Sigma_1\cap\hat U_3$ and $l_{13}\Sigma_2\cap\hat U_3$ consist of sheets
$\Sigma_{11},\dots,\Sigma_{1r}$ and $\Sigma_{21},\dots,\Sigma_{2r}$, where $r=|l_{13}l_{23}|>0$.
We may assume that all these sheets%
\footnote{Some of the sheets $\Sigma_{1i}$ may coincide with each other, but some may be distinct.
To simplify matters we will treat them on equal footing, ignoring potential coincidences.}
lie in an open subset $V_3$ of the closed solid torus $\hat U_3$ that is homeomorphic to $D^2\x\Int I$. 
All these sheets are oriented coherently with each other, and we also endow $D_3$ with their common orientation.
The positive normal direction of $D_3$ will be referred to as ``the positive direction'' in the $1$-handle $V_3$.
Let us note that it coincides with the orientation of $K_3$ if and only if $l_{13}l_{23}>0$.

Corresponding to the sheets $\Sigma_{1i}$ and $\Sigma_{2j}$ there are decompositions
$\bar\alpha_1|_{\hat U_3}=\alpha_{11}+\dots+\alpha_{1r}$ and
$\bar\alpha_2|_{\hat U_3}=\alpha_{21}+\dots+\alpha_{2r}$, where the $\alpha_{ij}$ are closed forms on $\hat U_3$
which have support in $V_3$.
Each $\alpha_{ij}|_{U_3}=\eta_3$ (see Lemma \ref{meridional form}).

Since each $\alpha_{ij}$ is a closed $1$-form with support in $V_3$, there exist smooth functions
$f_i$ and $g_i$ on $V_3$ such that $\alpha_{1i}=df_i$ and $\alpha_{2i}=dg_i$.
Since $\eta_3$ represents $1\in H^1(U_3)$, each $\alpha_{ij}$ represents $1\in H^1(\hat U_3)$
and also $1\in H^1_c(V_3)$.
Hence we may assume that each $f_i$ and each $g_i$ increases from $0$ to $1$ in the positive direction.
Then $f_i|_{U_3}=g_j|_{U_3}$ for all $i$, $j$.
We will also need the functions $\tilde f_i:=f_i-1$ and $\tilde g_j:=g_j-1$ which increase from $-1$ to $0$
in the positive direction.

Let us note that by Lemma \ref{integration1}(a) $\alpha_{1i}\wedge\alpha_{2j}$ represents $\frac12\epsilon_{ij}\in H^2_c(R_3)$, 
where $R_3$ is the interior of $V_3\but U_3$ and $\epsilon_{ij}=1$ if $\Sigma_{1i}$ lies in the positive direction from 
$\Sigma_{2j}$ and $\epsilon_{ij}=-1$ otherwise.
Let us set $\beta_{ij}=f_idg_j$ if $\epsilon_{ij}=1$ and $\beta_{ij}=\tilde f_idg_j$ if $\epsilon_{ij}=-1$.
This tricky choice of $\beta_{ij}$ is invoked in order to ensure that $\beta_{ij}$ always has support in $\Int V_3$.
In each case we have $d\beta_{ij}=df_i\wedge dg_j=\alpha_{1i}\wedge\alpha_{2j}$.
Setting $\beta_3=\sum_{i,j}\beta_{ij}$, we get $d\beta_3=\bar\alpha_1\wedge\bar\alpha_2\resext_{\hat U_3}=\Lambda_3$.

By construction $\beta_3$ has support in $V_3\subset\hat U_3$.
Now we have $\Lambda|_{\hat U_3}=\bar\alpha_1\wedge\bar\alpha_2|_{\hat U_3}$ and 
$\Gamma|_{\hat U_3}=\bar\alpha_2\wedge\bar\alpha_3|_{\hat U_3}+\bar\alpha_3\wedge\bar\alpha_1|_{\hat U_3}
=\bar\alpha_3\wedge(\bar\alpha_1-\bar\alpha_2)|_{\hat U_3}$.
Hence $\beta_3\wedge\Lambda=\beta_3\wedge\bar\alpha_1\wedge\bar\alpha_2$ and $\beta_3\wedge\Gamma=\beta_3\wedge\bar\alpha_3\wedge(\bar\alpha_1-\bar\alpha_2)$.

\begin{lemma}\label{kappa-0} 
$\int_{S^3}\beta_3\wedge\bar\alpha_1\wedge\bar\alpha_2=0$.
\end{lemma}

\begin{proof} We have $\beta_3\wedge\bar\alpha_1\wedge\bar\alpha_2=\sum_{i,j,k,l}\beta_{ij}\wedge\alpha_{1k}\wedge\alpha_{2l}$.
Each $\beta_{ij}\wedge\alpha_{1k}\wedge\alpha_{2l}+\beta_{kj}\wedge\alpha_{1i}\wedge\alpha_{2l}$
\[=\begin{cases}
f_idg_j\wedge df_k\wedge dg_l+f_kdg_j\wedge df_i\wedge dg_l=-d(f_if_kdg_j\wedge dg_l)&\text{if $\epsilon_{ij}=\epsilon_{kj}=1$}\\
\tilde f_idg_j\wedge df_k\wedge dg_l+\tilde f_kdg_j\wedge df_i\wedge dg_l=-d(\tilde f_i\tilde f_kdg_j\wedge dg_l)&\text{if $\epsilon_{ij}=\epsilon_{kj}=-1$}\\
f_idg_j\wedge df_k\wedge dg_l+\tilde f_kdg_j\wedge df_i\wedge dg_l=-d(f_i\tilde f_kdg_j\wedge dg_l)&\text{if $\epsilon_{ij}=1$ and $\epsilon_{kj}=-1$.}
\end{cases}\]
Now for any function $f$, 
$\int_{R_3}d(fdg_j\wedge dg_l)=\int_{\Fr R_3}fdg_j\wedge dg_l=0$ since
$dg_j\wedge dg_l=\alpha_{2j}\wedge\alpha_{2l}$ vanishes on $\Fr R_3$.
\end{proof}

\begin{lemma}\label{kappa-1} 
$\int_{S^3}\beta_3\wedge\bar\alpha_3\wedge(-\bar\alpha_2)=-\frac12l_{12}\sgn(l_{13}l_{23})\kappa_{12}$,
where $\kappa_{12}$ is the number of triples $\Sigma_{1i},\Sigma_{2j},\Sigma_{2k}$ (the pair $\Sigma_{2j}$, $\Sigma_{2k}$ 
being unordered) such that $\Sigma_{1i}$ is sandwiched (spatially) between $\Sigma_{2j}$ and $\Sigma_{2k}$.
\end{lemma}

\begin{proof} Let us note that
\[\beta_{ij}\wedge dg_k+\beta_{ik}\wedge dg_j=
\begin{cases}
f_idg_j\wedge dg_k+f_idg_k\wedge dg_j=0\text{ \ \ \ \ if $\epsilon_{ij}=\epsilon_{ik}=1$ (possibly $j=k$)}\\
\tilde f_idg_j\wedge dg_k+\tilde f_idg_k\wedge dg_j=0\text{ \ \ \ \ if $\epsilon_{ij}=\epsilon_{ik}=-1$ (possibly $j=k$)}\\
f_idg_j\wedge dg_k+\tilde f_idg_k\wedge dg_j=dg_j\wedge dg_k\text{ \ \ \ \ if $\epsilon_{ij}=1$ and $\epsilon_{ik}=-1$.}
\end{cases}\]
In the latter case we have
$[dg_j\wedge dg_k]=-\frac12\in H^2_c(R_3)$ by Lemma \ref{integration1}(a) since $\Sigma_{2j}$ is in the negative direction 
from $\Sigma_{2k}$ (indeed, it is in the negative direction from $\Sigma_{1i}$ due to $\epsilon_{ij}=1$, which in turn is 
in the negative direction from $\Sigma_{2k}$ due to $\epsilon_{ik}=-1$).

Overall, we get that $[\beta_3\wedge(-\bar\alpha_2)]=\frac12\kappa_{12}\in H^2_c(R_3)$.
Here the generator of $H^2_c(R_3)$ is determined by the orientation of $\partial D_3$, which is in turn determined by
the co-orientation of $D_3$.
As noted above, the latter agrees with the orientation of $K_3$ if and only if $l_{13}l_{23}>0$.
Hence $\int_{S^3}\beta_3\wedge\bar\alpha_3\wedge(-\bar\alpha_2)=-l_{12}\int_{S^3}\beta_3\wedge(-\bar\alpha_2)\wedge\alpha_3
=-\frac12l_{12}\sgn(l_{23}l_{13})\kappa_{12}$.
\end{proof}

\begin{lemma}\label{kappa-2} 
$\int_{S^3}\beta_3\wedge\bar\alpha_3\wedge\bar\alpha_1=-\frac12l_{12}\sgn(l_{13}l_{23})\kappa_{21}+\frac16\lambda(l_{13}l_{23})^2$,
where $\kappa_{21}$ is the number of triples $\Sigma_{1i},\Sigma_{1j},\Sigma_{2k}$ (the pair $\Sigma_{1i}$, $\Sigma_{1j}$ 
being unordered) such that $\Sigma_{2k}$ is sandwiched (spatially) between $\Sigma_{1i}$ and $\Sigma_{1j}$.
\end{lemma}

\begin{proof} Let us note that $\beta_{ik}\wedge df_j+\beta_{jk}\wedge df_i$
\[=\begin{cases}
f_idg_k\wedge df_j+f_jdg_k\wedge df_i=-d(f_if_jdg_k)&\text{if $\epsilon_{ik}=\epsilon_{jk}=1$ (possibly $i=j$)}\\
\tilde f_idg_k\wedge df_j+\tilde f_jdg_k\wedge df_i=-d(\tilde f_i\tilde f_jdg_k)&\text{if $\epsilon_{ik}=\epsilon_{jk}=-1$ (possibly $i=j$)}\\
f_idg_k\wedge df_j+\tilde f_jdg_k\wedge df_i=df_i\wedge dg_k-d(f_if_jdg_k)&\text{if $\epsilon_{ik}=1$ and $\epsilon_{jk}=-1$.}
\end{cases}\]
In the latter case we have
$[df_i\wedge dg_k]=\frac12\in H^2_c(R_3)$ by Lemma \ref{integration1}(a) since $\Sigma_{1i}$ is 
in the positive direction from $\Sigma_{2k}$ due to $\epsilon_{ik}=1$.
Arguing as in the proof of Lemma \ref{kappa-1}, we get that the overall contribution of these terms $df_i\wedge dg_k$
to $\int_{S^3}\beta_3\wedge\bar\alpha_3\wedge\bar\alpha_1$ is $-\frac12l_{12}\sgn(l_{23}l_{13})\kappa_{21}$.

Next let us consider the summand $-d(f_if_jdg_k)$ which occurs in the first and the third cases.
By the Stokes theorem $[d(f_if_jdg_k)]\in H^2_c(R_3)$ is the image of $[f_if_jdg_k|_{\Fr R_3}]\in H^1(\Fr R_3)$ 
under the isomorphism $d^*\:H^1(\Fr R_3)\to H^2(\overline{R_3},\Fr R_3)\simeq H^2_c(R_3)$.
Since $\epsilon_{ik}=1$, the support of $f_idg_k=\beta_{ik}$ lies in $\Int V_3$, and hence so does 
the support of $f_if_jdg_k$.
Therefore $f_if_jdg_k|_{\Fr R_3}$ has support in $Q_3:=V_3\cap\partial U_3$.
Then $[f_if_jdg_k|_{\Fr R_3}]\in H^1(\Fr R_3)$ is the image of $[f_if_jdg_k|_{Q_3}]\in H^1_c(Q_3)$
under the isomorphism $d^*\:H^1_c(Q_3)\to H^1(\Fr R_3)$.
Since $f_i|_{U_3}=g_j|_{U_3}$ for all $i$, $j$, we have $f_if_jdg_k|_{Q_3}=f_i^2df_i|_{Q_3}$.
By Lemma \ref{integration}(b) $[f_i^2df_i|_{Q_3}]=\frac13\in H^1_c(Q_3)$.
Thus we get that $[-d(f_if_jdg_k)]=-\frac13\in H^2_c(R_3)$.

In the second case $\epsilon_{ik}=-1$, so the support of $\tilde f_idg_k=\beta_{ik}$ lies in $\Int V_3$, and 
hence so does the support of $\tilde f_i\tilde f_jdg_k$.
Also let us note that $\tilde f_i^2df_i=(f_i-1)^2df_i=f_i^2df_i-2f_idf_i+df_i$, so by Lemma \ref{integration} 
$[\tilde f_i^2df_i|_{Q_3}]=\frac13-2\cdot\frac12+1=\frac13\in H^1_c(Q_3)$.
Then the previous arguments apply to show that $[-d(\tilde f_i\tilde f_jdg_k)]=-\frac13\in H^2_c(R_3)$.

To summarize, leaving aside the contribution involving $\kappa_{21}$ which was already discussed,
each pair of terms $\beta_{ik}\wedge df_j+\beta_{jk}\wedge df_i$ gives a contribution of $-\frac13$ to
$[\beta_3\wedge\bar\alpha_1]\in H^2_c(R_3)$.
Let us note that when $i=j$, the two terms of the pair are identical, and so each contributes $-\frac16$.
In fact, we can say that whether $i=j$ or not, every term $\beta_{ik}\wedge df_j$ contributes $-\frac16$
{\it on average}.
Here $i$, $j$ and $k$ run over $1,\dots,r$ independently, and so the overall contribution to
$[\beta_3\wedge\bar\alpha_1]\in H^2_c(R_3)$ is $-\frac16r^3=-\frac16|l_{13}l_{23}|^3$.
Since the co-orientation of $D_3$ agrees with the orientation of $K_3$ if and only if $l_{13}l_{23}>0$,
the overall contribution to $\int_{S^3}\beta_3\wedge\bar\alpha_3\wedge\bar\alpha_1
=-l_{12}\int_{S^3}\beta_3\wedge\bar\alpha_1\wedge\alpha_3$ is $\frac16l_{12}\sgn(l_{13}l_{23})|l_{13}l_{23}|^3
=\frac16\lambda (l_{13}l_{23})^2$.
\end{proof}

Returning to the proof of Proposition \ref{lkLambdaGamma}, from Lemma \ref{kappa-0} we conclude that
$\int_{S^3}\beta_3\wedge\Lambda=\int_{S^3}\beta_3\wedge\bar\alpha_1\wedge\bar\alpha_2=0$
and from Lemmas \ref{kappa-1} and \ref{kappa-2} we conclude that
$\int_{S^3}\beta_3\wedge\Gamma=\beta_3\wedge\bar\alpha_3\wedge(\bar\alpha_1-\bar\alpha_2)=\frac16\lambda(l_{13}l_{23})^2
-\frac12l_{12}\sgn(l_{13}l_{23})(\kappa_{12}+\kappa_{21})$.
The latter expression can be rewritten as
$\frac12\lambda(l_{13}l_{23})^2\big(\frac13-\frac12(\bar\kappa_{12}+\bar\kappa_{21})\big)$, where $\bar\kappa_{ij}=\frac{2\kappa_{ij}}{|l_{13}l_{23}|^3}$ is the ratio of the number of sandwiched ordered
triples to all ordered triples involving one sheet of $\Sigma_i$ and two sheets of $\Sigma_j$.
But the arithmetic average $\kappa_3:=\frac12(\bar\kappa_{12}+\bar\kappa_{21})$ is the ratio of the number 
of sandwiched ordered triples to all ordered triples involving one sheet of either $\Sigma_1$ or $\Sigma_2$ 
and two sheets of the other one.
Thus for $\beta=\beta_1+\beta_2+\beta_3$ we obtain $\int_{S^3}\beta\wedge\Lambda=0$ and $\int_{S^3}\beta\wedge\Gamma=\frac16\lambda\kappa$,
where $\kappa=(l_{31}l_{21})^2(1-3\kappa_1)+(l_{32}l_{12})^2(1-3\kappa_2)+(l_{13}l_{23})^2(1-3\kappa_3)$.
\end{proof}

\subsection{Self-linking of non-transverse double points}

\begin{proposition} \label{self-linking3}
Let $\beta$ be a $1$-form on $S^3$ such that $d\beta=\Gamma$.
Let $\Sigma_i^+$ (resp.\ $\Sigma_i^-$) be a close pushoff of $\Sigma_i$ along its positive (resp.\ negative)
normal vector.
Thus $\Sigma_i^\pm$ intersects $U_j$, $j\ne i$, in $|l_{ij}|$ copies of a close pushoff $D_i^\pm$ of $D_i$.
Let $\Sigma_i'=\Sigma_i^+\cup\Sigma_i^-$ and $D_i'=D_i^+\cup D_i^-$.
Then $\int_{S^3}\beta\wedge d\beta=\frac14\lk(G,G')$, where $G$ and $G'$ are the $1$-cycles given by
\begin{alignat*}{5}
G&=l_{13}l_{23}\,(\Sigma_1\cap\Sigma_2)\but D_3&&+l_{21}l_{31}\,(\Sigma_2\cap\Sigma_3)\but D_1&&+l_{32}l_{12}\,(\Sigma_3\cap\Sigma_1)\but D_2,\\
G'&=l_{13}l_{23}\,(\Sigma_1'\cap\Sigma_2')\but D_3'&&+l_{21}l_{31}\,(\Sigma_2'\cap\Sigma_3')\but D_1'&&+l_{32}l_{12}\,(\Sigma_3'\cap\Sigma_1')\but D_2'.
\end{alignat*}
(Note that e.g.\ $l_{13}\,\Sigma_1\cap(\Sigma_2\cap U_1)=l_{13}l_{12}\,\Sigma_1\cap D_1$ cancels out with 
$l_{12}\,(\Sigma_3\cap U_1)\cap\Sigma_1=l_{12}l_{13}\,D_1\cap\Sigma_1$, where $D_1$ is co-oriented, and hence oriented, using 
the orientation of $K_1$.)
\end{proposition}

When we are lucky (as for instance in the proofs of Theorems \ref{sato-levine} and \ref{x-change}), $G'$
decomposes into a sum of four distinct cycles, $G^{++}$, $G^{+-}$, $G^{-+}$ and $G^{--}$.
However, Example \ref{moebius} shows that in general it need not decompose even into a sum of two distinct cycles.

\begin{proof} 
Let $\alpha_i^\pm$ be a $1$-form on $S^3$ modeled on $\Sigma_i^\pm$ and let $\alpha_i'=\frac12(\alpha_i^++\alpha_i^-)$.
Let $\Gamma'$ be defined similarly to $\Gamma$ but with $\alpha_i'$ in place of $\alpha_i$ (see \S\ref{local-global-section}
for the definition of $\Gamma$).
It is easy to see that $\int_{S^3}\beta\wedge\Gamma'=\lk(G,\frac14G')=\frac14\lk(G,G')$.

On the other hand, let $Z_i^\pm$ be a narrow ribbon bounded by $K_i^\pm\cup-K_i$, where $K_i^\pm=\partial\Sigma_i^\pm$. 
Let $\zeta_i^\pm$ be the corresponding $1$-form and let $\zeta_i'=\frac12(\zeta_i^++\zeta_i^-)$.
Let $M_i^\pm$ be the immersed $3$-manifold cobounded by $\Sigma_i\cup-\Sigma_i^\pm\cup Z_i^\pm$.
Let us note that the orientation of $M_i^+$ (resp.\ $M_i^-$) agrees (resp.\ disagrees) with that of $S^3$.
Let $f_i^\pm\:S^3\to\R$ be a smooth characteristic function of $M_i^\pm$, approximating the discontinuous step function 
that counts the algebraic number of point-inverses in $M_i^\pm$ (taking into account the local orientations).
Thus we may assume that $df_i^\pm=\alpha_i-\alpha_i^\pm+\zeta_i^\pm$.
Writing $f_i'=\frac12(f_i^++f_i^-)$, we have $df_i'=\alpha_i-\alpha_i'+\zeta_i'$.

Since $\Sigma_i\cap\Sigma_j$ is disjoint from $\partial\hat U_k$ for pairwise distinct $i$, $j$ and $k$
(see \S\ref{local-global-section}), we may assume that so are the supports of $f_i'\alpha_j$ and $f_i'\alpha_j'$.
Let $V_k=S^3\but\hat U_k$ and let $\gamma_{ij}=\frac12(f_i'\alpha_j-f_j'\alpha_i)\resext_{V_k}$ and 
$\delta_{ij}=\frac12(f_i'\alpha_j'-f_j'\alpha_i')\resext_{V_k}$ for pairwise distinct $i$, $j$ and $k$
(see \S\ref{local-global-section} concerning the notation).
Further let $\gamma=l_{13}l_{23}\gamma_{12}+l_{21}l_{31}\gamma_{23}+l_{32}l_{12}\gamma_{31}$ and
$\delta=l_{13}l_{23}\delta_{12}+l_{21}l_{31}\delta_{23}+l_{32}l_{12}\delta_{31}$.

\begin{lemma} \label{boundary}
(a) $\gamma|_U=0$ and $\delta|_U=0$.

(b) $d\gamma+d\delta=\Gamma-\Gamma'$.
\end{lemma}

\begin{proof}[Proof. (a)]
We have $l_{ki}\alpha_j|_{U_i}=l_{ij}l_{ki}\eta_i|_{U_i}=l_{ij}\alpha_k|_{U_i}$ (see Lemma \ref{meridional form}),
and for similar reasons $l_{ki}f_j'|_{U_i}=l_{ij}f_k'|_{U_i}$ for pairwise distinct $i$, $j$ and $k$.
Hence $l_{ki}\gamma_{ij}|_{U_i}=\frac12l_{ki}(f_i'\alpha_j-f_j'\alpha_i)|_{U_i}
=\frac12l_{ij}(f_i'\alpha_k-f_k'\alpha_i)|_{U_i}=-l_{ij}\gamma_{ki}|_{U_i}$ and it follows that $\gamma|_U=0$.
Similarly we have $l_{ik}\alpha_j'|_{U_i}=l_{ij}\alpha_k'|_{U_i}$, and it similarly follows that $\delta|_U=0$.
\end{proof}

\begin{proof}[(b)] Similarly to the proof of $\Omega|_U=0$ (see \S\ref{beginning}) we have $\Gamma|_U=0$ and $\Gamma'|_U=0$.
Hence by (a) it suffices to show that $d\gamma+d\delta|_W=\Gamma-\Gamma'|_W$, where $W=\overline{S^3\but U}$.
Since $\alpha_i|_W$ and $\alpha_i'|_W$ are closed, 
$d\gamma_{ij}|_W=\frac12(df_i'\wedge\alpha_j+\alpha_i\wedge df_j')\resext_{V_k}|_W$ and 
$d\delta_{ij}|_W=\frac12(df_i'\wedge\alpha_j'+\alpha_i'\wedge df_j')\resext_{V_k}|_W$ for pairwise distinct $i$, $j$ and $k$.
Since $\zeta_i^\pm|_W=0$, we have $d\gamma_{ij}|_W=\alpha_i\wedge\alpha_j-\frac12(\alpha_i'\wedge\alpha_j+\alpha_i\wedge\alpha_j')\resext_{V_k}|_W$
and $d\delta_{ij}|_W=\frac12(\alpha_i\wedge\alpha_j'+\alpha_i'\wedge\alpha_j)-\alpha_i'\wedge\alpha_j'\resext_{V_k}|_W$.
Thus $d\gamma_{ij}+d\delta_{ij}|_W=\alpha_i\wedge\alpha_j-\alpha_i'\wedge\alpha_j'\resext_{V_k}|_W$.
It follows that $d\gamma+d\delta|_W=\Gamma-\Gamma'|_W$.
\end{proof}

Since $d\beta=\Gamma$, from Lemma \ref{boundary}(b) we get that $d(\beta-\gamma-\delta)=\Gamma'$.
Therefore $\int_{S^3}(\beta-\gamma-\delta)\wedge\Gamma=\lk(\frac14G',G)=\frac14\lk(G,G')$.
To complete the proof it suffices to show that 
$\int_{S^3}(\beta-\gamma-\delta)\wedge\Gamma=\int_{S^3}\beta\wedge\Gamma$,
that is, $\int_{S^3}(\gamma+\delta)\wedge\Gamma=0$.

Since $\alpha_i\wedge\alpha_i=0$ for each $i$, we have $\gamma_{ij}\wedge\big(\alpha_i\wedge\alpha_j\resext_{V_k}\big)=0$ 
for pairwise distinct $i$, $j$ and $k$.
Writing $V_{ij}=S^3\but(\hat U_i\cup\hat U_j)$, for the same reason we have $\gamma_{ij}\wedge\big(\alpha_j\wedge\alpha_k\resext_{V_i}\big)
=-\frac12f_j'\alpha_i\wedge\alpha_j\wedge\alpha_k\resext_{V_{ik}}$
and $\gamma_{ij}\wedge\big(\alpha_k\wedge\alpha_i\resext_{V_j}\big)
=\frac12f_i'\alpha_j\wedge\alpha_k\wedge\alpha_i\resext_{V_{jk}}$.
Slightly rearranging, we obtain $\gamma_{ij}\wedge\Gamma=\frac12f_i'\alpha_i\wedge\alpha_j\wedge\alpha_k\resext_{V_{jk}}
-\frac12f_j'\alpha_j\wedge\alpha_k\wedge\alpha_i\resext_{V_{ik}}$.
Thus
\[\gamma\wedge\Gamma=\tfrac12\sum_{i=1}^3l_{jk}(l_{ki}-l_{ij})f_i'\alpha_i\wedge\alpha_j\wedge\alpha_k\resext_{V_{jk}}\]
where $(i,j,k)$ is a cyclic shift of $(1,2,3)$.

Next, $\Sigma_i$ may fail to be embedded --- and hence disjoint from $\Sigma_i'$ --- only within $\hat U_j\cup\hat U_k$, where
$i$, $j$ and $k$ are pairwise distinct.
Hence $\alpha_i\wedge\alpha_i'|_{V_{jk}}=0$.
Then we have, like with $\gamma_{ij}$ before,
$\delta_{ij}\wedge\big(\alpha_j\wedge\alpha_k\resext_{V_i}\big)
=-\frac12f_j'\alpha_i'\wedge\alpha_j\wedge\alpha_k\resext_{V_{ik}}$
and $\delta_{ij}\wedge\big(\alpha_k\wedge\alpha_i\resext_{V_j}\big)
=\frac12f_i'\alpha_j'\wedge\alpha_k\wedge\alpha_i\resext_{V_{jk}}$.
Since $\alpha_i\wedge\alpha_i'$ has support in $\hat U_j\cup\hat U_k$, we also get
$\delta_{ij}\wedge\big(\alpha_i\wedge\alpha_j\resext_{V_k}\big)=
\frac12f_i'\alpha_j'\wedge\alpha_i\wedge\alpha_j\resext_{\hat U_i}-
\frac12f_j'\alpha_i'\wedge\alpha_i\wedge\alpha_j\resext_{\hat U_j}$.
It follows that
\[\delta\wedge\Gamma=
\tfrac12\sum_{i=1}^3l_{jk}\Big(f_i'\alpha_i\wedge
(l_{ki}\,\alpha_j'\wedge\alpha_k-l_{ij}\,\alpha_j\wedge\alpha_k')\resext_{V_{jk}}\\
+f_i'\alpha_i\wedge(l_{ki}\alpha_j\wedge\alpha_j'-l_{ij}\alpha_k'\wedge\alpha_k)\resext_{\hat U_i}\Big)\]
where $(i,j,k)$ is a cyclic shift of $(1,2,3)$.

Let $N_i$ be a tubular neighborhood of $\Sigma_i^*:=\Sigma_i\cap V_{jk}$ in $V_{jk}$, 
disjoint from $\Sigma_i'$, and let $\partial^\pm N_i=\partial N_i\cap M_i^\pm$.
Thus there is an orientation preserving diffeomorphism $h_i\:N_i\to\Sigma_i^*\x [-1,1]$ sending $\Sigma_i^*$ onto $\Sigma_i^*\x\{0\}$
and $\partial^\pm N_i$ onto $\Sigma_i^*\x\{\pm 1\}$.
We may assume that the support of $\alpha_i|_{V_{jk}}$ lies in $N_i$ and 
the support of $\alpha_i'|_{V_{jk}}$ is disjoint from $N_i$.
Then $df^+_i|_{N_i}=(\alpha_i-\alpha^+_i)|_{N_i}=\alpha_i|_{N_i}$ and $f^+_i$ vanishes on $\partial^-N_i$.
Also $\alpha_i|_{N_i}$ represents $1\in H^1(N_i,\partial N_i)$.
Then by Lemma \ref{integration}(a) $f^+_i\alpha_i|_{N_i}$ represents $\frac12\in H^1(N_i,\partial N_i)$.
It similarly follows from Lemma \ref{integration}(a) that $f^-_i\alpha_i|_{N_i}$ represents 
$-\frac12\in H^1(N_i,\partial N_i)$, but let us reprove this in a different way in order to double check (and explain) the sign.
Since $d(f_i^+-f_i^-)=(\alpha_i-\alpha_i^+)-(\alpha_i-\alpha_i^-)=\alpha_i^--\alpha_i^+$ vanishes on $N_i$,
the function $f_i^+-f_i^-$ is constant on $N_i$.
Since $f_i^+-f_i^-|_{\partial^+N_i}=f_i^+|_{\partial^+N_i}=1$, we have $f_i^+-f_i^-|_{N_i}=1$.
Consequently $f^-_i\alpha_i|_{N_i}=(f_i^+-1)\alpha_i|_{N_i}$ represents $-\frac12\in H^1(N_i,\partial N_i)$.
Thus $f'_i\alpha_i|_{N_i}=(f_i^++f_i^-)\alpha_i|_{N_i}$ represents $0\in H^1(N_i,\partial N_i)$.
So $f'_i\alpha_i|_{V_{jk}}=f'_i\alpha_i|_{N_i}=d\phi_i$, where $\phi_i$ is 
a function on $V_{jk}$ with compact support in $N_i\but\partial N_i$.

We are now ready to compute $\int_{S^3}\gamma\wedge\Gamma$ and $\int_{S^3}\delta\wedge\Gamma$.
Since $\alpha_j|_{V_{jk}}$ and $\alpha_k|_{V_{jk}}$ are closed,
$f_i'\alpha_i\wedge\alpha_j\wedge\alpha_k|_{V_{jk}}=d\phi_i\wedge\alpha_j\wedge\alpha_k=d(\phi_i\alpha_j\wedge\alpha_k).$
Hence $\int_{S^3}f_i'\alpha_i\wedge\alpha_j\wedge\alpha_k\resext_{V_{jk}}=\int_{V_{jk}}d(\phi_i\alpha_j\wedge\alpha_k)
=\int_{\partial V_{jk}}\phi_i\alpha_j\wedge\alpha_k=0$ since $\alpha_j\wedge\alpha_k$ vanishes on 
$\partial V_{jk}=\partial\hat U_j\cup\partial\hat U_k$.
Thus $\int_{S^3}\gamma\wedge\Gamma=0$.
By similar arguments, using additionally that $\alpha_j'|_{V_{jk}}$ and $\alpha_k'|_{V_{jk}}$ are closed,
$\alpha_j'\wedge\alpha_k$ and $\alpha_j\wedge\alpha_k'$ vanish on $\partial V_{jk}$ and 
$\alpha_j\wedge\alpha_j'$ and $\alpha_k'\wedge\alpha_k$ vanish on $\partial\hat U_k$, we obtain that $\int_{S^3}\delta\wedge\Gamma=0$.
\end{proof}

\begin{example} \label{moebius}
Let $L=(K_1,K_2,K_3)$ have pairwise linking numbers $l_{ij}=1$, and let
$U$, $D_i$ and $\Sigma_i$ be as in Proposition \ref{meridional surfaces}.
Let $\Sigma=\Sigma_1\cup\Sigma_2\cup\Sigma_3\but(\Int D_1\cup\Int D_2\cup\Int D_3)$.
Then $\Sigma$ is homeomorphic (and after a smoothing, diffeomorphic) to an immersed surface bounded by
$K_1\cup K_2\cup K_3$ whose self-intersection curve is closed.

However, $\Sigma$ is non-orientable. 
In fact, it contains an immersed M\"obius band which self-intersects along its core curve, 
with the two sheets interchanged upon passing the full circle.

Indeed, let $x_i=D_i\cap\Sigma_i$ and let $C_{ij}$ be the non-closed component of $\Sigma_i\cap\Sigma_j$,
whose endpoints are $x_i$ and $x_j$.
Thus $C:=C_{12}\cup C_{23}\cup C_{31}$ is a closed component of the self-intersection curve of $\Sigma$.
Let us go along $C$ starting at a point $b$ in the interior of $C_{12}$ while staying on a sheet of $\Sigma_1$.
Then upon passing $x_2$ we transfer from $\Sigma_1$ to $-\Sigma_3$.
Next, upon passing $x_3$ we remain on $-\Sigma_3$.
Finally, upon passing $x_1$ we transfer from $-\Sigma_3$ to $\Sigma_2$.
Thus we came back to $b$ but switched to the other sheet!
Let us keep going for another round.
Passing $x_2$ again, we remain on $\Sigma_2$.
Then passing $x_3$, we transfer from $\Sigma_2$ to $-\Sigma_1$.
Finally, passing $x_1$, we remain on $-\Sigma_1$.
Thus we came back to the same sheet at $b$, but now we are on its opposite side!
\end{example}

\appendix
\section{Some remarks on the work of P. M. Akhmetiev}\label{app-err}

The purpose of this Appendix is two-fold: (i) to help the reader understand some of the most basic definitions
in P. M. Akhmetiev's series of papers on the subject \cite{A05}, \cite{A13}, \cite{A21}; 
and (ii) to note some errors (and discuss potential corrections) in the beginning of the most recent 
of these papers, \cite{A21}.
It was not my idea to spend a few days refereeing Akhmetiev's papers published long ago.
This Appendix appeared in response to intense inquiries by A. V. Malyutin (the editor of the present volume)
regarding my very cautious references to Akhmetiev's results in the companion paper \cite{pII}, some of which were in the style 
``According to P. M. Akhmetiev, ...'' and showed my complete lack of understanding of Akhmetiev's arguments.

Because of a large number of misprints and broken cross-references in the said papers (some instances of these 
will be encountered below), and because of an often ambiguous language combined with a careless style of writing in these papers
(also stably encountered below), it appears that the only safe approach to discuss these papers with the aim of getting 
at least some practical conclusions is by keeping a clean writeup of their constructions translated to a not 
so ambiguous language and comparing their content against this writeup.
For example, one big source of ambiguity in the said papers is Akhmetiev's use of multivalued functions;
we will get rid of them completely, due to our use of differential forms. 

Thus we start with a brief dictionary for translating between our and Akhmetiev's languages.

\subsection{The dictionary}

\begin{remark} \label{id1} 
It is not hard to see that all differential forms in the definition of our invariant $M_L$
can be chosen to vanish on a neighborhood of a fixed point $\infty\in S^3$.
Thus instead of forms on $S^3$ we could speak of compactly supported forms on $\R^3$.
\end{remark}

\begin{remark} \label{id2}
Let us recall basic identifications of vector calculus in $\R^3$. Firstly:
\[\boxed{\begin{CD}\text{0-forms}@>d>>\text{1-forms}@>d>>\text{2-forms}@>d>>\text{3-forms}\\
@VV\simeq V@VV\simeq V@VV\simeq V@VV\simeq V\\
\text{scalar fields}@>\text{grad}>>\text{vector fields}@>\text{curl}>>\text{pseudovector fields}@>\text{div}>>\text{pseudoscalar fields}
\end{CD}}\]

Here both $0$-forms and scalar fields are the same as functions, and ``pseudo'' can be ignored as long as the coordinate system is fixed or
undergoes only rotations and translations.
However, when it undergoes mirror transformations, pseudoscalars reverse their sign (unlike scalars, which remain unchanged)
and pseudovectors do not just get reflected (like vectors) but additionally reverse their sign.
The second vertical isomorphism is given by $dx_i\mapsto\frac{\partial}{\partial x_i}$, the third by
$dx_i\wedge dx_j\mapsto\frac{\partial}{\partial x_k}$ and the fourth by $dx_i\wedge dx_j\wedge dx_k\mapsto 1$,
where $(i,j,k)$ is a cyclic shift of $(1,2,3)$.
It should be noted that the latter two vertical isomorphisms reduce to the former two ones via the Hodge star operator.

Secondly:
\[\boxed{\begin{CD}\text{1-forms}\x\text{1-forms}@>\text{exterior product}>\wedge>\text{2-forms}\\
@VV\simeq V@VV\simeq V\\
\text{vector fields}\x\text{vector fields}@>\text{cross product}>\x>\text{pseudovector fields}
\end{CD}}\]

\[\boxed{\begin{CD}\text{1-forms}\x\text{2-forms}@>\text{exterior product}>\wedge>\text{3-forms}\\
@VV\simeq V@VV\simeq V\\
\text{vector fields}\x\text{pseudovector fields}@>\text{dot product}>(\cdot,\cdot)>\text{pseudoscalar fields}
\end{CD}}\]

\[\boxed{\begin{CD}\text{1-forms}\x\text{1-forms}\x\text{1-forms}@>\text{exterior product}>\wedge>\text{3-forms}\\
@VV\simeq V@VV\simeq V\\
\text{vector fields}\x\text{vector fields}\x\text{vector fields}@>\text{mixed product}>{\left<\cdot,\cdot,\cdot\right>}>\text{pseudoscalar fields}
\end{CD}}\]

Thirdly, it should not be overlooked that the identifications of $1$- and $2$-forms with vector fields lead us out of (differential)
topology.
The identification of vector fields with $1$-forms already depends on the Euclidean (or Riemannian) metric.
Most importantly for our purposes, the set of closed $2$-forms belongs to topology (it is invariant under diffeomorphisms), 
but the set of divergence free vector fields (which correspond to closed $2$-forms under the above identifications) 
does not belong to it (it is invariant under volume-preserving diffeomorphisms only).
\end{remark}

\begin{remark} \label{id3}
Let us also recall how the identification $H^1(M,\Z)\simeq[M,S^1]$ works in the language of differential forms.
Its description can be handy in understanding multi-valued functions in \cite{A05}, \cite{A13} and \cite{A21}.

If $M$ is a smooth manifold, then every smooth map $\phi\:M\to S^1$ yields a closed $1$-form $\phi^*dx$ on $M$.
Moreover, if $\gamma\:S^1\to M$ is a closed smooth loop in $M$, then $\int_{\gamma(S^1)}\phi^*dx=
\int_{S^1}\gamma^*\phi^*dx=\deg(\phi\gamma)\in\Z$.

Conversely, given a closed $1$-form $\alpha$ on a connected smooth manifold $M$ such that $\int_{\gamma(S^1)}\alpha\in\Z$ 
for every closed smooth loop $\gamma\:S^1\to M$, let $p^*\alpha$ be its pullback to the universal cover, $p\:\tilde M\to M$.
Since $\tilde M$ is simply-connected, $p^*\alpha=df$ for some function $f\:\tilde M\to\R$.
If $h\:\tilde M\to\tilde M$ is a covering transformation (i.e.\ a diffeomorphism with $ph=p$),
then $d(fh)=d(h^*f)=h^*df=h^*p^*\alpha=p^*\alpha=df$.
Hence $d(fh-f)=0$, so since $\tilde M$ is connected, $fh-f=c_h$ for some $c_h\in\R$.
Let $\ell\:I\to\tilde M$ be a smooth path such that $\ell(1)=h\big(\ell(0)\big)$ and
$d\ell(1)=dh\circ d\ell(0)$.
Then $\int_{\ell(I)}df=f\big(\ell(1)\big)-f\big(\ell(0)\big)=c_h$.
On the other hand, $\int_{\ell(I)}df=\int_{p\ell(I)}\alpha\in\Z$ by the hypothesis.
Hence $c_h\in\Z$ for every covering transformation $h$, and it follows that the composition 
$\tilde M\xr{f}\R\xr{\text{projection}}\R/\Z\cong S^1$ factors through a map $\phi\:M\to S^1$.
Moreover, since $f=\id_Rf=f^*\id_\R$, we have $df=f^*dx$ and consequently $\alpha=\phi^*dx$.
\end{remark}

\subsection{The translation}

\begin{remark} \label{last-definition}
(a) The identifications of Remarks \ref{id1}, \ref{id2} and \ref{id3} make it clear 
that our invariant $M_L$ is really the same quantity as $-M$ of \cite{A21'}*{\S4.1} (which is also mentioned 
in \cite{A21}*{Corollary 4}), just recast in a different language.%
\footnote{It must be noted that the initial setup in \cite{A21} and in \cite{A21'} involves the hypothesis that the given divergence-free vector fields with support in the solid tori $U_i$ are ``tangent'' to 
$\partial U_i$.
In reality they must be zero on $\partial U_i$, otherwise they are not defined outside $U_i$ and so it does not 
make sense to speak of their ``vector potentials''.
This hypothesis was not present in the earlier papers \cite{A05}, \cite{A13}, \cite{A14} and 
should be treated as a misprint.}

(b) Likewise, the content of \cite{A21'}*{\S4.2} can be seen to be a reformulation of our proof of 
Proposition \ref{alpha-independence} except that it omits some steps and contains two errors (in the notation of our 
proof, the term $\lambda l^2_{23}(c_3-c_2)^2$ is lost twice).
\end{remark}

\begin{remark} \label{generalized-integral}
In order to prepare for the discussion of the ``$M$-integral'' of \cite{A21}*{\S2}, let us define
a generalized version of $M_L$, with the $1$-forms $\alpha_i$ no longer required to satisfy the condition of 
Lemma \ref{meridional form}.

Like in our definition of $M_L$, let $L=(K_1,K_2,K_3)$ be a smooth link in $S^3$, let $U=(U_1,U_2,U_3)$ be its closed 
tubular neighborhood and let $l_{ij}=\lk(K_i,K_j)$.
Let $\omega_i$ be a closed $2$-form on $U_i$ vanishing on a neighborhood of $\partial U_i$ and representing $1\in H^2(U_i,\partial U_i)$,
and let $\eta_i$ be a closed $1$-form on $U_i$ representing $1\in H^1(U_i)$.

Let $\alpha_i$ be an arbitrary $1$-form on $S^3$ such that $d\alpha_i=\omega_i$.
Then for $j\ne i$ we have $\alpha_j|_{U_i}=l_{ij}\eta_i+df_{ij}$ for some function $f_{ij}$ on $U_i$.
The choice of each $f_{ij}$ (which is defined up to an additive constant) is irrelevant for the purposes 
of the present remark, but will be important in \S\ref{errors} below as it is
a source of much discussion in \cite{A21}.
Let $\bar\omega_i=l_{jk}\omega_i$, $\bar\alpha_i=l_{jk}\alpha_i$ and $\bar f_{ij}=l_{ik} f_{ij}$, 
where $i$, $j$ and $k$ are pairwise distinct.
Further let $\phi_i=\bar f_{ij}-\bar f_{ik}$, where $(i,j,k)$ is a cyclic shift of $(1,2,3)$.
Then $\bar\alpha_j-\bar\alpha_k|_{U_i}=d\bar f_{ij}-d\bar f_{ik}=d\phi_i$ and 
$\bar\alpha_j\wedge\bar\alpha_k|_{U_i}=d\zeta_i$ for some $1$-form $\zeta_i$ on $U_i$, where $(i,j,k)$ is 
a cyclic shift of $(1,2,3)$.
Let
\[\Omega'=\bar\alpha_1\wedge\bar\alpha_2+\bar\alpha_2\wedge\bar\alpha_3+\bar\alpha_3\wedge\bar\alpha_1
-\phi_1\bar\omega_1-\phi_2\bar\omega_2-\phi_3\bar\omega_3.\]
Then $\bar\alpha_i\wedge\bar\alpha_j+\bar\alpha_k\wedge\bar\alpha_i-\phi_i\bar\omega_i|_{U_i}=
\bar\alpha_i\wedge d\phi_i-\phi_id\bar\alpha_i=-d(\phi_i\bar\alpha_i)$ where $(i,j,k)$ is a cyclic shift of $(1,2,3)$.
Hence $\Omega'|_{U_i}=d(\zeta_i-\phi_i\bar\alpha_i)$, and in particular $d\Omega'|_U=0$.
On the other hand, since each $d\alpha_i=\omega_i$ has support in $U$, we also have $d\Omega'|_{\overline{S^3\but U}}=0$.
Thus $d\Omega'=0$.
Let $\beta'$ be a compactly supported $1$-form on $\R^3$ such that $d\beta'=\Omega'$.

Let $I=\int_{S^3}\alpha_1\wedge\alpha_2\wedge\alpha_3$ and $\lambda=l_{12}l_{23}l_{31}$ like before.
Next let $N_{ji}=\int_{U_i}\phi_i^2\bar\alpha_j\wedge\bar\omega_i$ and $N=N_{11}+N_{22}+N_{33}-N_{12}-N_{23}-N_{31}$.
Also let $\Delta_i=-\int_{U_i}f_{ij}df_{ik}\wedge\omega_i$, where $(i,j,k)$ is a cyclic shift of $(1,2,3)$,
and let $\Delta=\Delta_1+\Delta_2+\Delta_3$.
Further let $c_i=\int_{U_i}\phi_i\eta_i\wedge\omega_i$ and $c=c_1+c_2+c_3$.
Finally let \[M'_L=\lambda(I+\Delta-c)^2+N-\int_{S^3}\beta'\wedge d\beta'.\]

It appears that $M'_L$ is a well-defined invariant of $L$ up to ambient isotopy, but we will not need
this assertion and so leave its verification to the interested reader.
\end{remark}

\begin{remark} \label{specialization} Let us verify that $M'_L=M_L$ in two special cases.

(a) If we choose the $1$-forms $\alpha_i$ in accordance with Lemma \ref{meridional form}, with respect to 
the chosen $1$-forms $\eta_i$ (that is, so that $\alpha_j|_{U_i}=l_{ij}\eta_i$ for $j\ne i$), then
each $df_{ij}=0$.
If we additionally choose $f_{ij}=0$, then it is easy to see that we get back the definition of $M_L$.
Indeed, each $\Delta_i=0$ (so $\Delta=0$); also each $\phi_i=0$, and hence each $N_{ij}=0$ (so $N=0$)
and each $c_i=0$ (so $c=0$) and $\Omega'=\Omega$; thus $M'_L=M_L$.

(b) Let us show more generally that if we just choose the $1$-forms $\alpha_i$ in accordance 
with Lemma \ref{meridional form}, that is, so that $\alpha_j|_{U_i}=l_{ij}\eta'_i$ for $j\ne i$, 
where each $\eta'_i$ is some closed $1$-form on $U_i$ representing $1\in H^1(U_i)$, then we still get back 
the definition of $M_L$.

Indeed, since $f_{ij}df_{ik}+f_{ik}df_{ij}=d(f_{ij}f_{ik})$, we have
$\Delta_i=\frac12\int_{U_i}(f_{ik}df_{ij}-f_{ij}df_{ik})\wedge\omega_i$, where $(i,j,k)$ is a cyclic shift of $(1,2,3)$.
On the other hand, $l_{ij}\eta_i+df_{ij}=\alpha_j|_{U_i}=l_{ij}\eta'_i$, so
$df_{ij}=l_{ij}(\eta'_i-\eta_i)$ for $j\ne i$.
Hence $f_{ik}df_{ij}-f_{ij}df_{ik}=(\bar f_{ik}-\bar f_{ij})(\eta'_i-\eta_i)=-\phi_i(\eta'_i-\eta_i)$.
Now $d\phi_i=\bar\alpha_j-\bar\alpha_k|_{U_i}=0$, so $\phi_i$ is a constant.
Then $\Delta_i=\frac12\int_{U_i}\phi_i(\eta'_i-\eta_i)\wedge\omega_i=\frac12\phi_i\big(\int_{U_i}\eta'_i\wedge\omega_i-
\int_{U_i}\eta_i\wedge\omega_i\big)=\frac12\phi_i(1-1)=0$.
Thus $\Delta=0$.

Also $N_{ji}=\phi_i^2\int_{U_i}\bar\alpha_j\wedge\bar\omega_i$, so we get $N_{ji}=\phi_i^2\lambda$ if $j\ne i$ 
and $N_{ii}=\phi_i^2l_{jk}^2l_{ii}$, where $l_{ii}=\int_{S^3}\alpha_j\wedge d\alpha_j$ and $i$, $j$ and $k$
are pairwise distinct.
We may set $\beta'=\beta+\gamma$, where $\beta$ is a $1$-form such that $d\beta=\Omega$ and
$\gamma=-\phi_1\bar\alpha_1-\phi_2\bar\alpha_2-\phi_3\bar\alpha_3$.
Then $\beta'\wedge d\beta'=\beta\wedge d\beta+\gamma\wedge d\beta+\beta\wedge d\gamma+\gamma\wedge d\gamma$.
Let us note that $d(\beta\wedge\gamma)=\gamma\wedge d\beta-\beta\wedge d\gamma$.
Hence $\int_{S^3}\beta'\wedge d\beta'=\int_{S^3}\beta\wedge d\beta+\int_{S^3}\gamma\wedge d\gamma+2\int_{S^3}\gamma\wedge d\beta$.
But clearly $\int_{S^3}\gamma\wedge\Omega=-\phi\lambda I$, where $\phi=\phi_1+\phi_2+\phi_3$.
Also writing $L_{ij}=\int_{S^3}\phi_i\bar\alpha_i\wedge\phi_j\bar\omega_j$, we have
$L_{ij}=\phi_i\phi_j\lambda$ if $j\ne i$ and $L_{ii}=\phi_i^2l_{jk}^2l_{ii}=N_{ii}$.
Hence $\int_{S^3}\gamma\wedge d\gamma=N_{11}+N_{22}+N_{33}+2(\phi_1\phi_2+\phi_2\phi_3+\phi_3\phi_1)\lambda$.
Thus \[M'_L=\lambda(I-c)^2+2\phi\lambda I-\phi^2\lambda-\int_{S^3}\beta\wedge d\beta.\]
Finally, from $d\phi_i=0$ we get $c_i=\phi_i\int_{U_i}\eta_i\wedge\omega_i=\phi_i$, whence $c=\phi$ and so $M'_L=M_L$.
\end{remark}

\subsection{Errors and gaps}\label{errors}

\begin{remark} \label{M-integral} Let $M_L''$ be obtained from $M_L'$ by omitting the first summand:
\[M''_L=N-\int_{S^3}\beta'\wedge d\beta'.\]
Let $c$ be replaced with $C:=C_1+C_2+C_3$, where $C_i=\int_{U_i}\phi_i\, d\vol$, and let us fix a specific
choice of $\eta_i$, namely, $\eta_i=\pi_i^*dx$, where $\pi_i\:U_i\cong S^1\x D^2\to S^1=\R/\Z$ is the projection.

The ``$M$-integral'' of \cite{A21}, which we will denote $M_1$, is, in our notation, the above expression for $-M_L''$
where the $\eta_i$ are chosen as just specified and the $f_{ij}$ are chosen so that $C=I+\Delta$.
Theorem 1(a) of \cite{A21} asserts that $M_1$ is well-defined.

There are several issues with this assertion.

\begin{itemize}
\item[{\bf (a)}] {\it In some cases $M_1$ is not defined at all, because the $f_{ij}$ cannot be chosen so that $C=I+\Delta$.}
\end{itemize}

Indeed, let us consider the case where each $l_{ij}=0$ and $L$ has nonzero Milnor's triple 
$\bar\mu$-invariant $\bar\mu_{123}(L)$.
For example, if $L$ is the Borromean rings (see for instance \S\ref{delta-moves}), then these
conditions are satisfied (see \cite{Mi1}).
For such an $L$ let us further consider the case where the $1$-forms $\alpha_i$
are modeled on transverse Seifert surfaces $\Sigma_i$ such that $\Sigma_i\cap K_j=\emptyset$ 
for $i\ne j$ (see \S\ref{modeling} for the details of what this means).
Then $\alpha_j|_{U_i}=0$ for $i\ne j$.
Hence each $df_{ij}=0$, and therefore each $\Delta_i=0$, and so $\Delta=0$.
Also, since the pairwise linking numbers vanish, each $\bar f_{ij}=l_{ik}f_{ij}=0$ and 
consequently each $\phi_i=\bar f_{ij}-\bar f_{ik}=0$.
Then each $C_i=0$, and so $C=0$.
On the other hand, we have $I=1$ since $I$ is the algebraic number of triple points between 
the Seifert surfaces $\Sigma_i$ (see Proposition \ref{triple0}), which in turn equals $\bar\mu_{123}(L)$ 
(see \cite{Co2}*{\S5}, \cite{MM}).
Thus the equation $C=I+\Delta$ becomes $0=1+0$, which is a contradiction.

\begin{itemize}
\item[{\bf (b)}] {\it In the case where $M_1$ is defined, it depends on the volumes $V_i$ of the $U_i$.
Moreover, $M_1\to\infty$ in some cases and $M_1\to-\infty$ in some other cases as $V_1,V_2,V_3\to 0$.}
\end{itemize}

Indeed, let us consider the case where the $1$-forms $\alpha_i$ are modeled on immersed surfaces $\Sigma_i$ 
bounded by the $K_i$, chosen in accordance with Proposition \ref{meridional surfaces}.
In particular, the $\alpha_i$ are chosen in accordance with Lemma \ref{meridional form}, that is, so that 
$\alpha_j|_{U_i}=l_{ij}\eta'_i$ for $j\ne i$, where each $\eta'_i$ is some closed $1$-form on $U_i$ 
representing $1\in H^1(U_i)$ (namely, $\eta'_i$ is modeled on the disk $D_i$ from Proposition 
\ref{meridional surfaces}).
Then the argument of Remark \ref{specialization}(b) applies, and from this argument we get that $\Delta=0$ 
and each $\phi_i$ is a constant.
From the latter we get $C_i=\phi_iV_i$, where $V_i=\int_{U_i}d\vol$ is the volume of $U_i$.
Let us consider the case where the volumes $V_i$ happen to be the same, and let us denote them $V$.
Then $C=\phi V$ (where $\phi=\phi_1+\phi_2+\phi_3$ as before).
From the equation $C=I+\Delta$ we get $C=I$ and hence $\phi=V^{-1}I$.
On the other hand, arguing as in Remark \ref{specialization}(b), we also get that 
$M_L''-M_L=(C^2-\phi^2)\lambda-2(C-\phi)\lambda I$.
Hence $M_L''-M_L=(1-V^{-2})\lambda I^2-2(1-V^{-1})\lambda I^2=-(1-V^{-1})^2\lambda I^2$.
This proves the first assertion.

By Proposition \ref{triple} $I=\mu+\frac12\nu$, where $\mu$ is the algebraic number of transverse 
triple points between the $\Sigma_i$ (which lie away from the $D_i$) and $\nu$ is the algebraic 
number of non-transverse triple points between the $\Sigma_i$ (which lie at $\Sigma_i\cap\partial D_i$).
Thus $I$ does not depend on $V$ and on the choice of $\omega_i$ and $\eta'_i$, it depends only on the $\Sigma_i$.
Let us consider a smooth pseudo-isotopy shrinking the tubes $U_i$ onto their cores $K_i$, that is, 
a smooth homotopy $h_t\:S^3\to S^3$ such that $h_1(U_i)=K_i$ and $h_t$ is a diffeomorphism for each $t<1$.
We may also assume that $h_t$ keeps the $K_i$ fixed.
If we use the tubes $h_t(U_i)$ and the surfaces $h_t(\Sigma_i)$ for each $t<1$, then $I$ remains constant 
as $t\to 1$ (and so as each $V_i\to 0$).
Since $-M_L''=-M_L+(1-V^{-1})^2\lambda I^2$, where $M_L$ is a link invariant (see Theorem \ref{invariance}), 
we have $-M_L''\to\infty$ if $\lambda>0$ and $-M_L''\to-\infty$ if $\lambda<0$.

\begin{itemize}
\item[{\bf (c)}] {\it In the case where $M_1$ is defined, it is not well-defined.}
\end{itemize}

Indeed, let $\Sigma_i$, $D_i$, $\alpha_i$ and $V$ be as in (b).
Thus the argument of (b) applies to show that $M_L''-M_L=-(1-V^{-1})^2\lambda I^2$.
We will consider two cases.
\medskip

{\bf Case 1.} {\it The author does not assume that the $U_i$ are of volume $1$.}
\smallskip

Analytically, it is clear from the proof of Proposition \ref{alpha-independence} that $I$ is not well-defined as a link invariant,
as it does depend on the choice of the $1$-forms $\alpha_i$, which in turn depend of the surfaces $\Sigma_i$.
Geometrically, we may create new triple points between the $\Sigma_i$ by attaching to a Seifert surface of $K_i$ 
a finger going around $K_j$, and then Proposition \ref{triple} implies that $I$ will change.
Since $M_L$ is well-defined, it follows that $-M_L''=-M_L+(1-V^{-1})^2\lambda I^2$ is not well-defined.
\medskip

{\bf Case 2.} {\it The author assumes that the $U_i$ are of volume $1$.}
\smallskip

Since we are now assuming that $V=1$, we get $M_L''=M_L$.
Also from the argument of Remark \ref{specialization}(b) we have that $\Delta=0$ and each $\phi_i$ is constant.

Let us modify $U_1$ by adding a small $3$-ball $B'$ and removing a $3$-ball $B$ of the same volume, disjoint from
the support of $\omega_1$, so that the resulting tubular neighborhood $U_1'$ of $K_1$ still has volume $1$.
We may assume that $B$ and $B'$ are far away from each $\Sigma_i$.
We may also assume that $\eta_1$ and the corresponding $1$-form $\tilde\eta_1$ on $U_1'$ are equal on $U_1\cap U_1'$.
This amendment of $U_1$ obviously does not affect $I$ and the proof that $\Delta=0$, however the functions $f_{12}$, $f_{13}$ and $\phi_1$
on $U_1$ must now get replaced by some functions $f'_{12}$, $f'_{13}$ and $\phi'_1$ on $U_1'$ leading to a new constant $C_1'$.
Since $\eta_1$ and $\tilde\eta_1$ are equal on $U_1\cap U_1'$, so are $df_{1j}$ and $df_{1j}'$.
Then by choosing $f'_{1j}$ to equal $f_{1j}$ in one point of $U_1\cap U_1'$, we obtain that they are equal on all of $U_1\cap U_1'$.
Then the constants $\phi_1'$ and $\phi_1$ are just equal.
Since $B$ and $B'$ have equal volumes, $\int_B\phi_1\,d\vol=\int_{B'}\phi_1'\,d\vol$.
Hence $C_1'=C_1$, so the equation $C=I+\Delta$ remains valid for $U_1'$, $f_{12}'$ and $f_{13}'$.
Let us note that absolutely nothing in the expression for $M_L''$ is affected by switching from $(U_1,f_{1j})$ to
$(U_1',f_{1j}')$. 

On the other hand, let us modify $\Sigma_2$ by pushing a finger out of it so that the resulting immersed surface $\Sigma_2'$
meets $U_1'$ not only in $\Sigma_2\cap U_1=\Sigma_2\cap U_1'=l_{12}D_1$ but also in a small $2$-disk $D$ which is disjoint 
from $U_1$.
Thus the corresponding $1$-form $\alpha_2'$ is of the form $\alpha_2+\gamma$, where the support of $\gamma$ is disjoint from $U_1$.
Since $\alpha_2$ and $\alpha_2'$ are equal on $U_1$, the amendment of $\Sigma_2$ alone (keeping $U_1$ unchanged) does not affect 
the functions $f_{1j}$.
Also this amendment does not affect $I$, as long as the finger is chosen far away from the triple points between the three surfaces,
and it does not affect the proof that $\Delta=0$.
Hence the equation $C=I+\Delta$ remains valid for $(U_1,\alpha_2',f_{1j})$.
Also, absolutely nothing in the expression for $M_L''$ is affected by switching from $(U_1,\Sigma_2,f_{1j})$ to
$(U_1,\Sigma_2',f_{1j})$ as long as the finger is chosen far away from the double point curves between the three surfaces.

On the other hand, writing $\bar\alpha_2'=l_{13}\alpha_2'$, we have $\bar\alpha_2'-\bar\alpha_2|_{U_1'}=l_{13}\gamma=dg$ 
for some function $g$ on $U_1'$ such that $g=0$ on $U_1'\cap U_1$.
Depending on the orientation of $D$ we have $g\ge 0$ or $g\le 0$, and in both cases $\int_{B'} g\,d\vol\ne 0$.
Let $f''_{12}=f_{12}'+g$ and $f_{13}''=f_{13}'$.
Writing $\bar f''_{1j}=l_{1k}f''_{1j}$ where $1$, $j$ and $k$ are pairwise distinct, let $\phi_1''=\bar f''_{12}-\bar f''_{13}$
and $C_1''=\int_{U_1'}\phi_1''\,d\vol$.
Let us note that $C_1''-C_1'=\int_{B'} g\,d\vol\ne 0$.

Let us now consider the following transformation: switching from $(U_1,\alpha_2',f_{1j})$ to
$(U_1',\alpha_2',f_{1j}'')$ (note that $\Sigma_2'$ is used in both cases).
Absolutely nothing in the expression for $M_L''$ is affected by this transformation, because $f_{1j}$, $f_{1j}'$ and $f_{1j}''$ are all equal 
(and defined) on the support of $\omega_1$.
Also this transformation does not affect $I$ and the proof that $\Delta=0$.
On the other hand, $C_1$ gets replaced with $C_1''$, and we have seen that $d:=C_1''-C_1=C_1''-C_1'\ne 0$.
Thus the equation $C=I+\Delta$ is not satisfied for $(U_1',\alpha_2',f_{1j}'')$.
Actually it is satisfied in the modified form $C-d=I+\Delta$, with $d\ne 0$.
Then according to \cite{A21}*{Lemma 5}, when we write the $M$-integral for $(U_1',\alpha_2')$ (using functions $f_{1j}'''$ 
for which the equation $C=I+\Delta$ is satisfied), we will get $-M_L''-\lambda d^2$.
But if $M_L''$ were well-defined, we would still get $-M_L''$.

\begin{itemize}
\item[{\bf (d)}] {\it So, does the author assume that the $U_i$ are of volume $1$ in \cite{A21}*{\S2}? 
It seems likely that he got confused about it himself.}
\end{itemize}

The first paragraph in \S2 appears to say that initially (presumably, throughout \S2) the $U_i$ are assumed to be 
of volume $1$ but later (presumably, in \S3) this assumption will be dropped.
This interpretation agrees with the formula $\int_{U_i}C_i\,d\vol=C_i$ on the next line after (7) and
with the lack of the $V_i^{-1}$ factor not only in the definition of $C_i$ but also in other integrals of the type 
$\int_{U_i}\ \dots\ d\vol$ (for instance, in the formula immediately prior to the statement of Lemma 3 and in 
the second formula in the statement of Lemma 5).
But this interpretation is at odds with several references in \S2 to the formula (1), which explicitly
mentions non-unit volumes of the $U_i$; but it can be argued that this might be a sort of a systematic misprint, 
and by mentioning ``condition (1)'' the author actually meant to refer not to this condition, but to the paragraph 
preceding it.
Also this interpretation is at odds with the fact that the beginning of \S3 speaks of the limit of $M_1$
as $V_1,V_2,V_3\to 0$ (which is not a side remark but arguably the most important step in the whole paper), 
but such a limit does not make any sense if $M_1$ was only defined under the hypothesis that all $V_i=1$.

The alternative interpretation would be that when the author refers to ``condition (1)'', which explicitly 
mentions non-unit volumes of the $U_i$, then he does mean that their volumes can be arbitrary.
In this case it can be argued that the formula $\int_{U_i}C_i\,d\vol=C_i$ may contain a misprint and should 
instead be read as $\int_{U_i}\phi_i\,d\vol=C_i$ (which would not conflict with anything).
One can also suppose that the words in the beginning of \S2 apparently saying that the $U_i$ are initially
assumed to be of volume $1$ inadvertently crept in from a previous version and were supposed to be deleted.
But when one encounters the phrase ``(the average is defined using the condition (1))'' in the line preceding 
formula (27), which seems to address precisely the lack of the $\frac{1}{2\pi}$ factors in formula (27), 
it becomes hard not to suspect that by mentioning ``condition (1)'' the author actually does refer not to 
this condition, but to the paragraph preceding it, which would indeed help to explain the lack of this factor.
\end{remark}

\begin{remark}\label{modified}
There is an alternative definition of the $M$-integral in \cite{A21}*{Theorem~6},%
\footnote{There is a non-obvious misprint in the statement of \cite{A21}*{Theorem 6}: $\tilde\phi_i$ must read as $\phi_i$.
This is clear from the statement of \cite{A21}*{Lemma 5} and from thinking about how it differs from \cite{A21}*{Theorem 1}.}
which we will denote $M_2$; it is supposed to correct an older definition in \cite{A13}*{Theorem~2}, which we will denote $M_2'$.%
\footnote{According to the line preceding the statement of \cite{A21}*{Theorem 6}, it 
``corrects terms (25)--(28) in'' \cite{A15}. 
Also, \cite{A21'}*{formula (29)} is claimed to correct formulas (25)--(28) of \cite{A14}.
But in reality there exist no formulas (25)--(28) in either \cite{A14} or \cite{A15}.
Such formulas exist in \cite{A13} and form a part of the statement of \cite{A13}*{Theorem 2},
and it is clear from the context that it is these formulas that are meant in both cases.}

$M_2$ is, in our notation, $-M''_L-\lambda(I+\Delta)^2$, where the $f_{ij}$ 
are chosen so that each $C_i=0$ and also the $\eta_i$ are chosen as in Remark \ref{M-integral}.
It is not hard to see that this time, the $f_{ij}$ can indeed be always chosen so that each $C_i=0$.
However:

\begin{itemize}
\item[{\bf (a)}] {\it $M_2$ also fails to be well-defined.}
\end{itemize}

Indeed, $M_2$ equals $M_1$ when both are defined (according to \cite{A21}*{Theorem 6}), so the issues with $M_1$ 
raised in Remark \ref{M-integral}(b,c) persist for $M_2$.

\begin{itemize}
\item[{\bf (b)}] {\it It appears that $M_2$ becomes well-defined when corrected by replacing
$\int_{U_i}\phi_i\,d\vol$ with $\int_{U_i}\phi_i\eta_i\wedge\omega_i$.}
\end{itemize}

We will not need this assertion and so leave its verification to the interested reader.
Let us note that this is a special case of the conjecture at the end of Remark \ref{generalized-integral}.

\begin{itemize} 
\item[{\bf (c)}] {\it \cite{A13}*{Lemma 4 (1)} is false. This error seems to be the source of
the problem in the definition of $M_2$.}
\end{itemize}

The same argument as in Remark \ref{M-integral}(c) shows that \cite{A13}*{Lemma 4 (1)} is false.
In the proof of \cite{A13}*{Lemma 4 (1)} the author thinks that the magnetic field $B_i$ with
support in $U_i$ consists of vectors of the same length in all points of $U_i$ and in particular
has nonzero restriction to $\partial U_i$, contrary to the hypothesis that it is defined on $\R^3$
(which is necessary for it to have a vector potential).
\end{remark}

\begin{remark} \label{tildeM} In order to prove that $M_1$ is a finite type invariant, yet another
version $\tilde M$ of $M_1$ is introduced in \cite{A21}.
The problem with $\tilde M$ is that it is defined in terms of $M(\theta_1,\theta_2,\theta_3)$,
which is not really defined.
There is only a hint at its definition (``This gauge defines the integral $M(\theta_1,\theta_2,\theta_3)$'') 
and this hint is ambiguous, depending on whether it is supposed to be applied in the context of 
$M_1$ or in the context of $M_2$.
Thus we have two potential definitions of $M(\theta_1,\theta_2,\theta_3)$:
\begin{enumerate}
\item $M_1(\theta_1,\theta_2,\theta_3)$, defined as $-M''_L$, where the $f_{ij}$ are chosen so that $\int_{S_i}\phi_i\,d\vol=0$ for each $i$;
\item $M_2(\theta_1,\theta_2,\theta_3)$, defined as $-M''_L-\lambda(I+\Delta)^2$, where the $f_{ij}$ are chosen so that $\int_{S_i}\phi_i\,d\vol=0$ for each $i$,
\end{enumerate}
and where $S_i$ is the preimage of $\theta_i$ under the composition $U_i\xr{\cong} S^1\x D^2\xr{\text{projection}}S^1$.
This in turn leads to $\tilde M_1$ and $\tilde M_2$, where each $\tilde M_i$ is the ``average'' of $M_i(\theta_1,\theta_2,\theta_3)$
over all possible values of $\theta_1,\theta_2,\theta_3\in[0,2\pi]$.%
\footnote{In \cite{A21}, $\tilde M$ is also defined more precisely as the triple integral of $M(\theta_1,\theta_2,\theta_3)$ over $[0,2\pi]$, 
but the factor $(2\pi)^{-3}$ is not included, presumably because the author uses a non-standard measure on $[0,2\pi]$.
The previous version of this definition in \cite{A13}*{Lemma 3} does include the factor $(2\pi)^{-3}$.}

The following should be noted about $\tilde M_1$ and $\tilde M_2$.

\begin{itemize}
\item[{\bf (a)}] {\it The definition of $\tilde M_2$ closely resembles a non-ambiguous definition in the older paper \cite{A13}, 
which we will refer to as $\tilde M_2'$.}
\end{itemize}

Indeed, it is clear from the context%
\footnote{Namely, from the phrase ``take $\phi_i$ with the gauge (8)'' and from the phrase ``Because $-(1,2)(2,3)(3,1)(\int_U\phi\, dx)^2$ 
coincides with the term (24)''}
that the integral denoted $M$ in the proof of \cite{A21}*{Lemma 7} is $M_1$ and that its meaning does not change in the course of the proof.
Thus $M=-M''_L$, where the $f_{ij}$ are chosen so that $C=I+\Delta$.
Given this, $M$ can be equivalently defined (according to \cite{A21}*{Theorem 6}) as $-M''_L-\lambda(I+\Delta)^2$,
where the $f_{ij}$ are chosen so that $\int_{U_i}\phi_i\,d\vol=0$ for each $i$.
With this in mind, it becomes clear that the pair consisting of what is denoted $M$ in the proof of \cite{A21}*{Lemma 7} and 
$M_2(\theta_1,\theta_2,\theta_3)$ closely resembles the pair consisting of what is denoted $M$ and 
$M(\theta_1,\theta_2,\theta_3)$ in the statement of \cite{A13}*{Lemma 3}.

\begin{itemize}
\item[{\bf (b)}] {\it Nevertheless, it is $\tilde M_1$ that appears to be denoted $\tilde M$ in \cite{A21}.}
\end{itemize}

Indeed, suppose that the $f_{ij}$ are chosen so that $C=I+\Delta$, so that $M=-M''_L$ in the notation of (a).
Let $d_i=\int_{S_i}\phi_i\,d\vol$ and $\delta=d_1+d_2+d_3$.
Given some functions $\tilde f_{ij}$ on $U_i$, let $\tilde\phi_i$ denote $l_{ik}\tilde f_{ij}-l_{ij}\tilde f_{ik}$ where $(i,j,k)$ 
is a cyclic shift of $(1,2,3)$, and suppose that the $\tilde f_{ij}$ are chosen so that $\tilde\phi_i=\phi_i-d_i$.%
\footnote{Note that the original definition of $\tilde\phi_i(\theta_i)$ contains a sign error as it differs from 
the definition of $\tilde\phi_i(\theta_i)$ in the statement of \cite{A21}*{Lemma 7}.}
Upon applying \cite{A21}*{Lemma 5} we get that $M=-\tilde M''_L-\lambda\delta^2$, where
$\tilde M''_L$ denotes $M''_L$ with all instances of $f_{ij}$ and $\phi_i$ replaced
by $\tilde f_{ij}$ and $\tilde\phi_i$ respectively.
Then $\int_{S_i}\tilde\phi_i\,d\vol=\int_{S_i}\phi_i\,d\vol-d_i=0$ for each $i$.
This is the condition in the definition of $M_i(\theta_1,\theta_2,\theta_3)$, so we have 
$M_1(\theta_1,\theta_2,\theta_3)=-\tilde M''_L$.
Then $M-M_1(\theta_1,\theta_2,\theta_3)=-\lambda\delta^2$.
This agrees with the assertion ``$M-M(\theta_1,\theta_2,\theta_3)$ equals to the term (20)''
in the proof of \cite{A21}*{Lemma 7}.

On the other hand, by the same reasoning $M_2(\theta_1,\theta_2,\theta_3)=-\tilde M''_L-\lambda(I+\Delta)^2$.
Then $M-M_2(\theta_1,\theta_2,\theta_3)=-\lambda\delta^2+\lambda(I+\Delta)^2$.
This does not agree with the assertion ``$M-M(\theta_1,\theta_2,\theta_3)$ equals to the term (20)''
in the proof of \cite{A21}*{Lemma 7}.

\begin{itemize}
\item[{\bf (c)}] {\it The assertion of \cite{A21}*{Theorem 8} that $\tilde M$ has a finite limit as the thickness of 
the tubes $U_i$ tends to zero is false for both $\tilde M=\tilde M_1$ and $\tilde M=\tilde M_2$.}
\end{itemize}

Indeed, let us assume that the $l_{ij}$ are nonzero (in order to guarantee that $M_1$ is defined).
Let us consider the case where the $1$-forms $\alpha_i$ are chosen in accordance with 
Lemma \ref{meridional form}, that is, so that $\alpha_j|_{U_i}=l_{ij}\eta'_i$ for $j\ne i$, where each $\eta'_i$ 
is some closed $1$-form on $U_i$ representing $1\in H^1(U_i)$.
Arguing as in Remark \ref{specialization}(b), we get that $\Delta=0$ and each $\phi_i$ is a constant.
In the notation of Remark \ref{tildeM}(b) we then get that each $d_i=\phi_i$.
Hence $\tilde\phi_i=\phi_i-d_i=0$.

In the case of $\tilde M_2$ we have $M_2(\theta_1,\theta_2,\theta_3)=-\tilde M''_L-\lambda(I+\Delta)^2=M_2$, because 
for constant $\tilde\phi_i$ the condition $\int_{U_i}\tilde\phi_i\,d\vol=0$ also implies $\tilde\phi_i=0$.
Therefore $\tilde M_2=M_2$.
On the other hand $M_2=M_1$ according to \cite{A21}*{Theorem 6}.
Now the assertion on $\tilde M_2$ follows from Remark \ref{M-integral}(b).

In the case of $\tilde M_1$ we have $M_1(\theta_1,\theta_2,\theta_3)=-\tilde M''_L=M_2+\lambda(I+\Delta)^2$
(using the previous case).
Thus $\tilde M_1=M_2+\lambda(I+\Delta)^2=M_2+\lambda I^2$ since $\Delta=0$.
Again we have $M_2=M_1$ according to \cite{A21}*{Theorem 6}.
Thus $\tilde M_1=M_1+\lambda I^2$.
Now the assertion on $\tilde M_1$ follows similarly to the proof of Remark \ref{M-integral}(b).
\end{remark}

\begin{remark} \label{tildeM'}
\cite{A21}*{Lemma 7}, which is supposed to correct \cite{A13}*{Lemma 3},%
\footnote{According to the line preceding the statement of \cite{A21}*{Lemma 7}, it 
``corrects a mistake in Lemma 3'' of \cite{A15}, but in reality there is no Lemma 3 in \cite{A15}.
It is clear from the context that it is Lemma 3 of \cite{A13} which is meant to be corrected.}
has serious issues itself.

\begin{itemize}
\item[{\bf (a)}] {\it The statement of \cite{A21}*{Lemma 7} contradicts its own proof. Even when corrected 
to agree with its proof, it is at odds with an assertion from \cite{A21}*{Example 11}.}
\end{itemize}

The term $-\lambda(I+\Delta)^2$ is clearly lost in the last step of the proof of \cite{A21}*{Lemma 7}.

The first line of \cite{A21}*{Example 11} speaks of a term ``from Lemma 7'' of \cite{A21},
which in reality is absent in the statement of \cite{A21}*{Lemma 7}.
Worse yet, this term does not seem to fully appear in the statement of \cite{A21}*{Lemma 7} even when it 
is corrected so as to account for the loss of the summand $-\lambda(I+\Delta)^2$ in the last step of the proof.

{\it (In (b), (c) below we assume, as suggested by the analysis of Remark \ref{tildeM}, that $\tilde M$ in 
the statement of \cite{A21}*{Lemma 7} is meant to be $\tilde M_1$).}

\begin{itemize}
\item[{\bf (b)}] {\it The statement of \cite{A21}*{Lemma 7} is false.}
\end{itemize}

Indeed, let us consider the case where the $1$-forms $\alpha_i$ are chosen in accordance with 
Lemma \ref{meridional form}, that is, so that $\alpha_j|_{U_i}=l_{ij}\eta'_i$ for $j\ne i$, where each $\eta'_i$ 
is some closed $1$-form on $U_i$ representing $1\in H^1(U_i)$.
Arguing as in Remark \ref{specialization}(b), we get that $\Delta=0$ and each $\phi_i$ is a constant.
In the notation of Remark \ref{tildeM}(b)
we then get that each $d_i=\phi_i$.
Hence $\delta=\phi=I+\Delta=I$.
Therefore $M-M_1(\theta_1,\theta_2,\theta_3)=-\lambda\delta^2=-\lambda I^2$.
Then also $M-\tilde M_1=-\lambda I^2$.
This can certainly be nonzero (see e.g.\ Remark \ref{M-integral}(a)).
On the other hand, $\tilde\phi_i=\phi_i-d_i=0$, but the expression for $M-\tilde M$ in
\cite{A21}*{Lemma 7} is clearly zero when each $\tilde\phi_i(\theta_i)=0$.

\begin{itemize}
\item[{\bf (c)}] {\it The task of correcting \cite{A13}*{Lemma 3} does not seem to be properly addressed by
\cite{A21}*{Lemma 7}.}
\end{itemize}

Indeed, \cite{A13}*{Lemma 3} asserts that $M_2'=\tilde M_2'$.
As $M_2'$ was supposed to be corrected by $M_2$ in \cite{A21}*{Theorem 6} (it still needs to be corrected further, 
as we know from Remark \ref{modified}(a)), it would seem logical for a presumed correction of 
the assertion $M_2'=\tilde M_2'$ to be the assertion $M_2=\tilde M_2$, or at least a formula for
$M_2-\tilde M_2$.
Instead, \cite{A21}*{Lemma 7} gives a certain formula (wrong, as we know from (a)) for $M_1-\tilde M_1$, 
and we are never told how this formula is supposed to help in correcting the application of \cite{A13}*{Lemma 3} 
in the proof of \cite{A13}*{Theorem 6}.
\end{remark}

\begin{remark} \label{gaps} Let us also note two gaps.

\begin{itemize}
\item[{\bf (a)}] {\it The proof of \cite{A21}*{Theorem 9} (which asserts that $M_1$ is a finite type invariant of links)
is missing several steps.}
\end{itemize}

According to \cite{A13}*{Theorem 6}, a certain configuration space integral $M_3'$ is a finite type invariant.
In \cite{A13}*{proof of Theorem 5}, $\tilde M_2'$ is claimed to converge to $M_3'$ as the thickness of the tubes $U_i$ 
tends to $0$. 
Note that $\tilde M_2'$ has been corrected to $\tilde M_2$ (see Remark \ref{modified}), which in turn still needs to be corrected 
(as explained in Remark \ref{modified}(b)),
and $M_3'$ has been corrected to $M_3$
\cite{A21}*{the line preceding the statement of Theorem 8}.
Assuming that $\tilde M_2$ is corrected, it would still be a long way to go from this to a proof that $M_1$ is a finite type 
invariant of links.
The fact that $\tilde M$, whether defined as $\tilde M_1$ or $\tilde M_2$, in reality does not converge to $M_3$ as 
the thickness of the tubes $U_i$ tends to zero (see Remark \ref{tildeM}(c)) calls one's attention to the issue that 
no proof whatsoever of the claim that $\tilde M$ converges to $M_3$ was ever written down, in the first place.
In particular, it was never explained where the angles $\theta_1$, $\theta_2$ and $\theta_3$ come from, and how they could possibly matter for the convergence.

\begin{itemize}
\item[{\bf (b)}] {\it The proof of \cite{A21}*{Theorem 14 (2)} (which asserts that $M_1$ is cableable) actually proves
far less than is claimed.}
\end{itemize}

The use of magic occurs in the first sentence of the proof, where \cite{A21}*{Corollary 4} is claimed to imply something
very close to the original statement that $M_1$ is cableable.
To prove this statement, one has no choice but to do the very same construction (translated to whatever language) that is needed 
to prove the original statement (see the proof of Theorem \ref{satellitability}), and it is quite clear that this argument cannot 
be simplified.
Namely, one first needs an analogue of Lemma \ref{meridional form} (or Proposition \ref{meridional surfaces})
for vector potentials, which is not even stated by the author. 
Secondly, this lemma must be applied twice in each tube $U_i$: one time for $A_i$ and another time for $A_j$ (and similarly for $A_k$), 
where $i$, $j$ and $k$ are pairwise distinct.
Both applications differ significantly from the more straightforward application of the same lemma in the proof that $M_L$ is well-defined 
(where it is also omitted, but easier to reconstruct).
Thirdly, there are actually some things to be checked about this construction.
But even if the third step is omitted as ``routine'', the construction of the first two steps certainly does not qualify as
something so trivial as to be hidden entirely within the words ``By Corollary 4''.
I suspect that the author omitted it because he saw only a part of this construction, and thus thought that it is simpler 
than it actually is.
\end{remark}

\subsection{Index of integrals}

For the reader's convenience we include a list of integrals in P. M. Akhmetiev's series of papers \cite{A05}, \cite{A13}, \cite{A21} 
in the following table.
It should be noted that additional versions of these integrals can be found in other papers by him (but they seem to be of interest 
primarily as invariants of magnetic fields and not as link invariants).

\begin{table}[H]
\centering
\caption{Index of integrals in \cite{A05}, \cite{A13} and \cite{A21}}
\label{iceberg}
\begin{tabular}{|c|m{2.6cm}|m{11.25cm}|} 
\hline
\!\parbox[c]{1cm}{Nick-\\[-0.7ex]name}\!\! & \multicolumn{1}{c|}{Appears in} & \multicolumn{1}{c|}{Comments} \\ [0.5ex] 
\hline
$M_L$ & \cite{A21}*{Corollary 4}\! \newline \cite{A21'}*{\S4} & Well-defined (see Theorem \ref{invariance}). Amazing invariant! \\ 
\hline
$M_1$ & \cite{A21}*{Theorem 2} & Not well-defined, not always defined (see Remark \ref{M-integral}(a,c)) \\
\hline
$M_2$ & \cite{A21}*{Theorem 6} & Not well-defined (see Remark \ref{modified}(a)) \\
\hline
$\tilde M$ & \cite{A21}*{Lemma 7} & Defined ambiguously, so in reality there are $\tilde M_1$, $\tilde M_2$ which are defined using 
$M_1$, $M_2$ respectively (see Remark \ref{tildeM}(a,b)) \\
\hline
$M_3$ & \cite{A13}*{Theorem 5} \newline \cite{A21}*{Theorem 8} & A configuration space integral which seems to involve no choices in its construction. 
Precise relation to $M_L$ remains unclear (see Remark \ref{gaps}(a) and \cite{pII}*{Remark 1.9}) \\ 
\hline
\multicolumn{3}{c}{Previous versions}\\
\hline
$M_1'$ & \cite{A13}*{Lemma 1} & Not always defined (similarly to $M_1$, see Remark \ref{M-integral}(a)).\newline
Might be well-defined when it is defined \\
\hline
$M_1''$ & \cite{A05} & Well-defined according to \cite{A05}. The definition is quite long \\
\hline
$M_2'$ & \cite{A13}*{Theorem 2} & Not well-defined. Was supposed to be corrected by $M_2$ \\
\hline
$\tilde M'$ & \cite{A13}*{Lemma 3} & Defined using $M_2'$. Was supposed to be corrected by $\tilde M$ \\ 
\hline
$M_3'$ & \cite{A13}*{Theorem 2} & Was supposed to be corrected by $M_3$ \\
\hline
\end{tabular}
\end{table}

Let us note that the integral $M_L'$ of Remark \ref{generalized-integral} is expected to fit as a correction and an improvement of both $M_1$ and $M_2$ (and of their previous versions $M_1'$, $M_1''$ and $M_2'$) in the notation of Table \ref{iceberg} but a clean proof that it is well-defined has yet to be written down.

\section*{Acknowledgements}

I would like to thank P. M. Akhmetiev for stimulating discussions over the years: not always easy-going, but illuminating.
Obviously his many talks on the integrals in Table~\ref{iceberg} which I attended over the years may have influenced the present paper, 
even though every time I failed to slow him down enough to grasp the basic definitions.
It is however not him, but A. V. Malyutin (the editor 
of the present volume) who is primarily responsible for the appearance of the present
paper --- writing it was the only way that I could find to address his concerns about the introduction of the companion paper \cite{pII}.

The use of AI in writing the present paper was limited to (a) finding misprints in the final text with the aid of Google's and DeepSeek's free AIs;
(b) outsourcing Lemma~\ref{sum-min} to Google's free AI; (c) 3 prompts addressed by A.~ V.~ Malyutin to his subscription model, which were concerned exclusively with understanding the content 
of the papers \cite{A21}, \cite{A13} by P. M. Akhmetiev.
I'm very grateful to A. V. Malyutin for these prompts, which were on his own initiative,
as they contained, in particular, the first ever translation of the definitions of Akhmetiev's integrals to a language that I was able to understand.
The proof of Theorem \ref{invariance} and about a half of all remarks in the Appendix were partly based on the insights
from the AI.
The proofs of Theorems A, B and C did not involve any insights from the AI --- apart from Theorem \ref{invariance} 
on whose shoulders they of course stand.


\begin{thebibliography}{00}

\bib{A05}{article}{
   author={Akhmetiev, P. M.},
   title={On a new integral formula for an invariant of 3-component oriented links},
   journal={J. Geom. Phys.},
   volume={53},
   date={2005},
   pages={180--196},   
}

\bib{A13}{article}{
   author={Akhmet'ev, P. M.},
   title={On a higher integral invariant for closed magnetic lines},
   journal={J. Geom. Phys.},
   volume={74},
   date={2013},
   pages={381--391},
}

\bib{A14}{article}{
   author={Akhmet'ev, P. M.},
   title={On combinatorial properties of a higher asymptotic ergodic invariant of magnetic lines},
   journal={J. Phys.: Conf. Ser.},
   volume={544},
   date={2014},
   pages={Paper No. 012015, 11pp.},
}

\bib{A15}{article}{
   author={Akhmet'ev, P. M.},
   title={On Arnold's problem on higher analogs of the asymptotic Hopf invariant},
   journal={Problemy mat. analiza (mezhvuzovskij sbornik)},
   volume={79},
   date={2015},
   number={1},
   pages={25--34},
   language={Russian},
   translation={
     journal={J. Math. Sci. (N.Y.)},
     volume={208},
     date={2015},
     pages={24--35},
     }
}

\bib{A21}{article}{
   author={Akhmet'ev, P. M.},
   title={On a higher integral invariant for closed magnetic lines, revisited},
   journal={J. Geom. Phys.},
   volume={170},
   date={2021},
   pages={Paper No. 104379, 15pp.},
}

\bib{A21'}{article}{
   author={Akhmet'ev, P. M.},
   title={Topological meaning of the slope of the Kolmogorov spectrum of magnetic turbulence},
   journal={Teoret. Mat. Fiz.},
   volume={209},
   date={2021},
   number={2},
   pages={351--366},
   translation={
      journal={Theoret. and Math. Phys.},
      volume={209},
      date={2021},
      pages={1620--1632},
   },
}

\bib{AR1}{article}{
   author={Ruzmaikin, A.},
   author={Akhmetiev, P.},
   title={Topological invariants of magnetic fields, and the effect of reconnections},
   journal={Phys. Plasmas},
   volume={1},
   date={1994},
   pages={331--336},
}

\bib{AR2}{article}{
   author={Akhmetiev, P.},
   author={Ruzmaikin, A.},
   title={A fourth-order topological invariant of magnetic or vortex lines},
   journal={J. Geom. Phys.},
   volume={15},
   date={1995},
   pages={95--101},
}

\bib{Ar1}{article}{
   author={Arnol'd, V. I.},
   title={The asymptotic Hopf invariant and its applications},
   pages={Proc. All-Union School in Differential Equations with Infinite Number of Variables and in Dynamical Systems
   with Infinite Number of Degrees of Freedom, Dilhan 1973, Acad. Sci. Armenian SSR, 1974, pp.\ 229--256;
   Reprinted in: Izbrannoe-60, Fazis, Moscow, 1997, pp. 215--236}   
   translation={
    journal={Selecta Math. Soviet.},
    volume={5},
    date={1986},
    pages={327--345},
    note={\href{https://www.maths.ed.ac.uk/~v1ranick/papers/arnoldhopf.pdf}{A. Ranicki's archive}}
    }
}

\bib{ArKh}{book}{
   author={Arnold, V. I.},
   author={Khesin, B. A.},
   title={Topological Methods in Hydrodynamics},
   series={Appl. Math. Sci.},
   volume={125},
   publisher={Springer-Verlag},
   address={New York},
   date={1998},
   note={Revised Russian edition, MCCME, Moscow, 2007}
}

\bib{Co2}{article}{
   author={Cochran, T. D.},
   title={Concordance invariance of coefficients of Conway's link polynomial},
   journal={Invent. Math.},
   volume={82},
   date={1985},
   pages={527--541}
   note={\href{https://eudml.org/doc/143298}{EuDML}},
}

\bib{GM}{article}{
   author={Guillou, L.},
   author={Marin, A.},
   title={Une extension d'un th\'eor\`eme de Rohlin sur la signature},
   language={French},
   conference={
      title={\`A{} la recherche de la topologie perdue},
   },
   book={
      editor={Guillou, L.},
      editor={Marin, A.},
      series={Progr. Math.},
      volume={62},
      publisher={Birkh\"auser Boston, Boston, MA},
   },
   date={1986},
   pages={97--118},
   note={Russian transl., V poiskah utrachennoj topologii, O. Ya. Viro (ed.),
   Mir, Moscow, 1989, pp. 110--133},
}

\bib{Kr}{article}{
   author={Krushkal, V. S.},
   title={Additivity properties of Milnor's $\bar\mu$-invariants},
   journal={J. Knot Theory Ram.},
   volume={7},
   date={1998},
   pages={625--637},
}

\bib{M24-1}{article}{
   author    = {S. A. Melikhov},
   title     = {Topological isotopy and finite type invariants},
   note={\arxiv{2406.09331v2}},
}

\bib{pII}{article}{
   author    = {S. A. Melikhov},
   title     = {Satellites and invariants of links},   
   journal={Zapiski Nauchn. Semin. POMI},
   status={to appear},
   note={\arxiv{2609.33309v4}},
}

\bib{MM}{article}{
   author={Mellor, B.},
   author={Melvin, P.},
   title={A geometric interpretation of Milnor's triple linking numbers},
   journal={Algebr. Geom. Topol.},
   volume={3},
   date={2003},
   pages={557--568},
   note={\arxiv{math/0110001}}
}

\bib{Mi1}{article}{
   author={Milnor, J.},
   title={Link groups},
   journal={Ann. of Math. (2)},
   volume={59},
   date={1954},
   pages={177--195},
}


\end{thebibliography}
\end{document}